\documentclass[12pt]{amsart}
\usepackage{indentfirst,amsmath,amssymb,amsthm,mathrsfs}
\usepackage[colorlinks,linkcolor=blue,citecolor=red]{hyperref}

\numberwithin{equation}{section}
\theoremstyle{plain}
\newtheorem{theorem}{Theorem}[section]
\newtheorem*{thmDZ}{Theorem DZ}
\newtheorem{lemma}{Lemma}[section]
\newtheorem{corollary}{Corollary}[section]
\newtheorem{proposition}{Proposition}[section]
\theoremstyle{definition}
\newtheorem{definition}{Definition}[section]
\newtheorem{example}{Example}[section]

\theoremstyle{remark}
\newtheorem{remark}{Remark}[section]
\newtheorem*{remark*}{Remark}

\providecommand{\Iref}[2]{#2}
\providecommand{\IIref}[2]{#2}

\begin{document}
\date{}%
\title[Rigidity of Steady Sasaki--Ricci Solitons]{Rigidity of Volume
Noncollapsed Gradient Steady Sasaki--Ricci Solitons}
\author{$^\ast$Shu-Cheng Chang}
\address{$^\ast$Shanghai Institute for Mathematics and Interdisciplinary Sciences,
Shanghai 200433, China}
\email{scchang@math.ntu.edu.tw}
\author{$^{\ast\ast}$Hongbing Qiu}
\address{$^{\ast\ast}$School of Mathematics and Statistics, Wuhan University, Wuhan
430072, China}
\email{hbqiu@whu.edu.cn}
\author{$^{\dag \ast}$Jingzhi Tie}
\address{$^{\dag \ast}$Department of Mathematics, University of Georgia, Athens, GA
30602-7403, U.S.A.}
\email{jtie@uga.edu}
\author{$^{\ast \dag}$Jiuru Zhou}
\address{$^{\ast \dag}$School of Mathematics, Yangzhou University, Yangzhou 225002, China}
\email{zhoujiuru@yzu.edu.cn}
\thanks{S.-C. Chang was supported in part by the Startup Foundation for
Advanced Talents of the Shanghai Institute for Mathematics and
Interdisciplinary Sciences (No.~2302-SRFP-2024-0049). H. Qiu was partially
supported by the NSFC (No.~12471050). J. Zhou was partially supported by the
NSFC (No.~12171417).}

\begin{abstract}
We study complete gradient steady Sasaki--Ricci solitons with nonnegative
transverse holomorphic bisectional curvature. We first prove a transverse
Ricci monotonicity identity. In the case of positive transverse Ricci
curvature, it implies that every forward gradient trajectory has finite
length and converges to a point of an equilibrium leaf. Integrating the flat
transverse Ricci kernel, we show that the lifted Reeb flow on the universal
cover is a free proper $\mathbb{R}$-action whose quotient is a complete
simply connected steady K\"{a}hler--Ricci soliton. We next extend the
rigidity argument of Deng and Zhu for steady K\"{a}hler--Ricci solitons to
compact abelian groups of holomorphic isometries preserving the potential,
with noncollapsing imposed on saturated metric balls. A lattice quotient and
a volume identity transfer the Sasakian hypothesis to this setting.
Consequently, every volume $\kappa $-noncollapsed soliton in this class is
transversely flat, for every type of Reeb foliation, and its universal cover
is the Heisenberg group.
\end{abstract}

\maketitle
\tableofcontents

\section{Introduction}

\label{sec:intro}

The purpose of this paper is to establish a rigidity theorem for complete
gradient steady Sasaki--Ricci solitons with nonnegative transverse holomorphic
bisectional curvature. We prove that intrinsic volume noncollapsing forces
transverse flatness, with no restriction on the Reeb foliation. The simply
connected Sasakian model is then the standard Heisenberg group. A geometric
result needed for the proof is of independent interest: in every dimension,
the lifted Reeb flow on the universal cover is a free proper
$\mathbb{R}$-action, and its quotient is a complete simply connected steady
K\"ahler--Ricci soliton. This development theorem requires no noncollapsing
or curvature-decay assumption.

Noncollapsing at the curvature scale is central to the study of Ricci flow
and its singularity models. We use the spatial form of Perelman's
$\kappa$-noncollapsing condition \cite{P,KL}. Let $\kappa>0$ and $%
r_{0}\in(0,\infty]$. A Riemannian manifold $(X,h)$ is \emph{$\kappa$%
-noncollapsed below the scale $r_{0}$} if for every $x\in X$ and every $%
r\in(0,r_{0})$ such that $|\mathrm{Rm}|\leq r^{-2}$ on the metric ball $%
B_{r}(x)$, one has 
\begin{equation*}
\operatorname{vol}(B_{r}(x))\geq\kappa\,r^{\dim X}.
\end{equation*}
We say that $(X,h)$ is \emph{$\kappa$-noncollapsed} if this holds with $%
r_{0}=\infty$, i.e., at all scales.

A gradient steady K\"ahler--Ricci soliton is a complete K\"ahler
manifold $(Z^{n},g,J)$ (complex dimension $n$) with a smooth function $f$
such that 
\begin{equation*}
\mathrm{Ric}+\operatorname{Hess}f=0.
\end{equation*}
In this setting, Deng and Zhu established the following rigidity theorem.

\begin{thmDZ}[\protect\cite{DZ20}; see also \protect\cite{DZ18}]
Every $\kappa$-noncollapsed complete gradient steady K\"ahler--Ricci
soliton with nonnegative holomorphic bisectional curvature is flat. In
particular, there is no $\kappa $-noncollapsed steady K\"ahler--Ricci
soliton with nonnegative bisectional curvature and positive Ricci curvature.
\end{thmDZ}

The Sasakian problem has two additional geometric features. First, the local
transverse K\"ahler charts need not fit together into a global smooth
quotient. Second, the intrinsic volume hypothesis concerns tubes saturated by Reeb orbit
closures, whereas Theorem~DZ concerns ordinary metric balls. When the orbit
diameters are unbounded, a lower bound for saturated volumes need not give
ordinary noncollapsing. Our proof therefore combines a global development
of the transverse geometry with a rigidity theorem for saturated balls under
compact abelian groups of holomorphic isometries preserving the potential.
These two parts are connected by an exact volume identity on a suitable
lattice quotient.

A complete Sasakian manifold $(M^{2n+1},\xi,\eta,\Phi,g)$ carries the Reeb foliation $\mathcal{F}_{\xi}$ by the orbits of the unit Killing field $\xi$, and a
transverse K\"ahler structure of complex dimension $n$ (Section~\ref%
{sec:sasaki}). The Sasaki--Ricci flow, introduced in \cite{SWZ} and studied
in \cite{He13,Co13}, evolves this transverse metric by its Ricci tensor.
It is the transverse counterpart of the K\"ahler--Ricci flow
\cite{Cao85,CT06,TZ07}. In the compact setting, He's estimates and curvature
results \cite{He13} form part of the analytic background for the Sasakian
Frankel theorems of He and Sun \cite{HS15,HS16}, which extend the
K\"ahler classification of Mori \cite{Mo79} and Siu--Yau \cite{SY80}.
Here we study the complete steady case. A gradient steady Sasaki--Ricci
soliton (Definition~\ref{def:soliton}) has a basic potential $f$ satisfying
\begin{equation*}
\mathrm{Ric}^{T}+\operatorname{Hess}^{T}f=0.
\end{equation*}

The global structure of such a soliton depends on the Reeb dynamics.
Let $\psi_s$ be the Reeb flow and let $H$ be its closure in
$\operatorname{Isom}(M,g)$. Lemma~\ref{lem:reeb} gives two alternatives: $H$ is a
compact torus, or the Reeb flow is a closed subgroup isomorphic to
$\mathbb{R}$ acting freely and properly. We call these \emph{torus type}
and \emph{proper type}, respectively, following the dichotomy of
\cite[Section~2.3 and Lemma~\Iref{lem:reeb}{3.2}]{CLQ1}. Within torus type, the structure is
\emph{quasi-regular} precisely when $H$ is a circle. The Reeb flow then has
a minimal common period $L$ and defines a locally free circle action; it is
\emph{regular} when this action is free. The remaining torus case,
$\dim H\geq2$, is \emph{irregular}. In that case generic orbit closures
have dimension at least two and the leaf space is not Hausdorff. For regular
and proper structures, however, the leaf space is a smooth complete
K\"ahler manifold and the quotient map is a principal bundle
(Lemma~\ref{lem:regular}).

Our noncollapsing condition is modeled on the transverse noncollapsing of
shrinking solitons in \cite[Definition~\Iref{def:controlled}{5.1} and
Section~6.2]{CLQ1}. There volumes are measured on a smooth leaf space, which
is part of the setting (S) of \cite{CLQ1}. Solitons of torus type need not
have such a quotient, and we measure instead the $(2n+1)$-dimensional volume
of tubes saturated by Reeb orbit closures, as in
\cite[Lemma~\IIref{lem:transverse-CY}{B.2}]{CLQ2}. For a soliton of torus
type, let $P_x=H\cdot x$ be the compact closure of the Reeb orbit through
$x$.

\begin{definition}
\label{def:noncollapsed} Let $(M^{2n+1},\xi,\eta,\Phi,g)$ be a complete
Sasakian manifold.

\begin{enumerate}
\item In the torus case, the \emph{saturated transverse tube}, or simply 
\emph{saturated tube}, of radius $r$ about $x$ and its measure are 
\begin{equation*}
\mathcal{T}(x,r):=\{y\in M:\ d_{g}(y,P_{x})<r\}\qquad \text{and}\qquad \mu%
\big(\mathcal{T}(x,r)\big):=\operatorname{vol}_{g}\big(\mathcal{T}(x,r)\big).
\end{equation*}

\item In the proper case, 
\begin{equation*}
\mathcal{T}(x,r):=\pi^{-1}\big(B_{Z}(\pi(x),r)\big)\qquad \text{and}\qquad
\mu(\mathcal{T}(x,r)):=\operatorname{vol}_{g_{Z}}\big(B_{Z}(\pi(x),r)\big),
\end{equation*}
where $\pi\colon M\rightarrow Z=M/\mathbb{R}$ is the projection onto the
leaf space.
\end{enumerate}

We say that $M$ is \emph{volume $\kappa $-noncollapsed} if 
\begin{equation}
\mu \big(\mathcal{T}(x,r)\big)\ \geq \ \kappa \,r^{2n}
\label{eq:noncollapsed}
\end{equation}%
for all $x\in M$ and all $r>0$ such that $|\mathrm{Rm}^{T}|\leq r^{-2}$ on $%
\mathcal{T}(x,r)$. We say that $M$ is \emph{volume noncollapsed} if it is
volume $\kappa $-noncollapsed for some $\kappa >0$. More generally, for $%
r_{0}\in (0,\infty ]$ we say that $M$ is \emph{volume $\kappa $-noncollapsed
below the scale $r_{0}$} if \eqref{eq:noncollapsed} holds for all $x\in M$
and all $r\in (0,r_{0})$ such that $|\mathrm{Rm}^{T}|\leq r^{-2}$ on $%
\mathcal{T}(x,r)$.
\end{definition}

\begin{definition}
\label{def:weaknc} Let $(M^{2n+1},\xi,\eta,\Phi,g)$ be a complete
Sasakian manifold, with $\mathcal{T}(x,r)$ and $\mu $ as in Definition~\ref%
{def:noncollapsed}.

\begin{enumerate}
\item $M$ is \emph{volume noncollapsed at large scales}, condition \textup{%
(WSN)}, if there are $\kappa >0$ and $s_{\ast }\geq 0$ such that 
\begin{equation*}
\mu (\mathcal{T}(x,r))\geq \kappa \,r^{2n}
\end{equation*}%
for all $x\in M$ and all $r>0$ with $r\geq s_{\ast }$ and $|\mathrm{Rm}%
^{T}|\leq r^{-2}$ on $\mathcal{T}(x,r)$.

\item $M$ is \emph{volume noncollapsed at a fixed scale}, condition \textup{%
(LNC)}, if there are $r_{1}>0$ and $v_{1}>0$ such that 
\begin{equation*}
\mu (\mathcal{T}(x,r_{1}))\geq v_{1}
\end{equation*}%
for all $x\in M$.
\end{enumerate}
\end{definition}

\begin{remark}[On Definition~\protect\ref{def:noncollapsed}]
\label{rem:defvol}

\begin{enumerate}
\item In the torus case, $\mathcal{T}(x,r)$ is $H$-invariant, and it is the
set of points whose Reeb orbit has distance less than $r$ from the orbit of $%
x$, since orbits are dense in their closures \cite[Definitions~2.6 and~2.7,
Proposition~2.1]{Co13}. As a set, $\mathcal{T}(x,r)$ is therefore the
transverse ball $B^{T}(x,r)$ of \cite[Definition~\Iref{def:controlled}{5.1}]{CLQ1};
only the measure differs (item~(5) below).

\item If the structure is regular, with period $L$, then Lemma~\ref%
{lem:regular}(4) gives 
\begin{equation*}
\mu(\mathcal{T}(x,r))=L\,\operatorname{vol}_{g_Z}(B_Z(\pi(x),r)).
\end{equation*}
Thus $M$ is volume $\kappa $-noncollapsed if and only if its leaf space is $%
\kappa /L$-noncollapsed at all scales in the sense stated at the beginning
of the Introduction. In the proper case the two notions coincide by
definition. The same comparison holds for noncollapsing below a scale $r_{0}$%
.

\item For a quasi-regular structure with minimal common period $L$, division of $%
\mu $ by $L$ recovers the orbifold volume of balls in the leaf orbifold
\cite[Definition~\Iref{def:controlled}{5.1}]{CLQ1}, \cite{BG}. For an irregular foliation, there is no
finite leaf length to divide by.

\item In the torus case, $\mu $ is a $(2n+1)$-dimensional volume, so
$\kappa $ scales like a length in the Reeb direction. The transverse
$D$-homotheties $g\mapsto g_{\tau }=\tau g^{T}+\tau ^{2}\eta \otimes \eta $,
$\tau >0$, of \cite[Remark~\Iref{rem:Dhom}{2.1},
(\Iref{eq:pre-Dhom}{2.13})]{CLQ1} multiply the best constant $\kappa $ by
$\tau $. Here one uses that distances to saturated sets are realized by
horizontal geodesics, whose lengths are multiplied by $\sqrt{\tau }$, that
$|\mathrm{Rm}^{T}|$ is multiplied by $\tau ^{-1}$, and that
$\operatorname{vol}_{g_{\tau }}=\tau ^{n+1}\operatorname{vol}_{g}$. This
differs from scaling only the transverse metric while keeping the Reeb
direction fixed. In the proper case $\mu $ is the $2n$-dimensional volume of
a ball in the leaf space, and the best constant $\kappa $ is invariant under
transverse $D$-homotheties.

\item The transverse noncollapsing of \cite[Definition~\Iref{def:controlled}{5.1}]{CLQ1}
uses the same sets with the $2n$-dimensional volume of a smooth quotient
chosen in setting (S). Like that quotient noncollapsing,
\eqref{eq:noncollapsed} bounds the volume of saturated tubes from below; it
is not by itself an injectivity radius bound on $M$. In the regular and
proper cases it is, by item~(2), ordinary volume noncollapsing of the smooth
leaf space $Z$, so together with the curvature condition it bounds the
injectivity radius of $Z$ from below at the curvature scale \cite{CGT}; on
$M$ such a bound requires in addition control of the lengths of the Reeb
orbits, as in Theorem~\ref{thm:qrcompact}. For irregular structures there is
no smooth quotient, and saturated volume bounds give no injectivity radius
bound on $M$ (Example~\ref{thm:unboundedcounter}). If $\dim P_{x}=d\geq 2$,
then $\mu (\mathcal{T}(x,r))$ is of order $r^{2n+1-d}$ as $r\rightarrow 0$.

\item For normalized gradient \emph{shrinking} Sasaki--Ricci solitons with
bounded transverse curvature in setting (S), the quotient version of this
noncollapsing holds automatically along the associated ancient flow
\cite[Theorem~\Iref{thm:kappa}{6.4} and
Corollary~\Iref{cor:controlled}{6.1}]{CLQ1}. For the steady solitons
considered here, \eqref{eq:noncollapsed} is an explicit hypothesis.

\item The exponent $2n$ in \eqref{eq:noncollapsed} is the exponent of
Collins' noncollapsing estimate for transverse tubes along the Sasaki--Ricci
flow \cite[Proposition~7.2]{Co13}. As observed after that proposition, the
exponent $2n+1-\dim P_{x}$ suggested by the volume expansion of tubes \cite[%
Theorem~2.1]{Co13} cannot replace $2n$ in that estimate unless
$\dim P_x=1$: the normalized flow preserves total volume, and that
exponent is incompatible with transverse rescaling.
\end{enumerate}
\end{remark}

\begin{example}
\label{rem:examples}

\begin{enumerate}
\item The Heisenberg group $\mathbb{H}_{n}$ with its standard Sasakian
structure has leaf space $\mathbb{C}^{n}$ with the flat metric, so %
\eqref{eq:noncollapsed} holds with $\kappa =\omega _{2n}$, the volume of the
Euclidean unit ball. It also holds, with $\kappa =c\,\omega _{2n}$ for the
quotients $\mathbb{H}_{n}/\langle e^{c\xi }\rangle $, $c>0$, by the
central subgroup generated by the time-$c$ map of the Reeb flow, which have
the same leaf space.

\item Hamilton's cigar \cite{Ha88} (see also \cite{BM}) $\Sigma =\big(%
\mathbb{R}^{2},(dx^{2}+dy^{2})/(1+x^{2}+y^{2})\big)$, which is Cao's soliton
in complex dimension one, has $R=4/\cosh ^{2}\rho $ and $\mathrm{area}%
(B_{\rho }(o))=2\pi \log \cosh \rho $, where $\rho $ is the distance to the
tip $o$. If $d(x,o)=\rho $ and $s=\rho /2$, then $|\mathrm{Rm}|\leq s^{-2}$
on $B_{s}(x)$ for $\rho $ large, while 
\begin{equation*}
\mathrm{area}(B_{s}(x))\leq 2\pi \big(\log \cosh \tfrac{3\rho }{2}-\log
\cosh \tfrac{\rho }{2}\big)\leq 2\pi \rho +C,
\end{equation*}%
so that $\mathrm{area}(B_{s}(x))/s^{2}\rightarrow 0$. Hence the cigar is not 
$\kappa $-noncollapsed for any $\kappa >0$. Since $\Sigma \cong \mathbb{R}%
^{2}$, its K\"ahler form is exact, and $M=\Sigma \times \mathbb{R}$ with $%
\eta =du+\pi ^{\ast }\alpha $, $d\alpha =2\omega _{\Sigma }$, is a Sasakian
manifold of proper type with leaf space $\Sigma $.

\item Cao's $U(k)$-invariant steady soliton on $\mathbb{C}^{k}$, $k\geq 2$ 
\cite[Theorem~1 and Remark~2]{Cao96}, is smooth and complete, has bounded
curvature and positive bisectional curvature, and its scalar curvature is
maximal at the origin. With $r$ denoting distance from the origin, its scalar
curvature is of order $(1+r)^{-1}$ and its ball volumes are of order $r^k$
as $r\to\infty$. Thus its volume-growth exponent is half the Euclidean
exponent $2k$. Theorem~DZ implies that it is not $\kappa$-noncollapsed for
any $\kappa>0$.
\end{enumerate}
\end{example}

Our first main result supplies the global transverse geometry before any
volume hypothesis is imposed.

\begin{theorem}
\label{TA}Let $(M^{2n+1},\xi,\eta,\Phi,g,f)$ be a complete gradient
steady Sasaki--Ricci soliton with $B^{T}\geq 0$.

\begin{enumerate}
\item If $\mathrm{Ric}^{T}$ is positive definite at one point, equivalently
everywhere, then for every $p\in M$ the forward trajectory $t\mapsto \phi
_{t}(p)$, $t\geq 0$, of $\nabla f$ has length at most $|\nabla
^{T}f(p)|/\lambda _{p}$, where $\lambda _{p}=\lambda _{\min }(\mathrm{Ric}%
_{p}^{T})>0$, and it converges to a critical point of $f$.

\item For arbitrary transverse Ricci rank, the lifted Reeb flow on the
universal cover is a free proper $\mathbb{R}$-action. Consequently the
universal cover has a complete simply connected K\"ahler leaf space,
which carries the induced steady K\"ahler--Ricci soliton.
\end{enumerate}
\end{theorem}

The mechanism behind part (1) is the transverse Ricci identity
\begin{equation*}
(\nabla_{\nabla f}^{T}\mathrm{Ric}^{T})(X,X)
=B^{T}(X,\nabla^{T}f),\qquad X\in D.
\end{equation*}
Thus the smallest transverse Ricci eigenvalue is nondecreasing along each
forward gradient trajectory. A positive initial eigenvalue gives exponential
decay of its speed, and completeness gives the limiting critical point
(Theorem~\ref{thm:equilexist}). This argument takes place in transverse
charts and does not presuppose a global leaf space.

Part (2), proved in Theorem~\ref{thm:simplyconn}, combines this equilibrium
argument with integration of the flat transverse Ricci kernel. In the
positive-Ricci case, a soliton of torus type has fundamental group
$\mathbb{Z}$, so a simply connected soliton must be of proper type. In the
degenerate case, the complementary Sasakian leaf is complete and simply
connected, and properness reduces to the positive-Ricci case. The flat case
is supplied by Tanno's theorem. The resulting identification
$\widehat M\cong\mathbb{R}\times\widehat Z$ is a trivialization of the
principal $\mathbb{R}$-bundle, with contact form
$du+\hat\pi^{*}A$ and $dA=2\hat\omega$.

We next state the rigidity results in the cases with a smooth or orbifold
leaf space. For a regular or proper Reeb foliation, the intrinsic volume
condition becomes ordinary noncollapsing on the K\"ahler quotient.

\begin{theorem}
\label{thm:main} Let $(M^{2n+1},\xi,\eta,\Phi,g,f)$ be a complete noncompact
gradient steady Sasaki--Ricci soliton with regular or proper Reeb foliation
and nonnegative transverse holomorphic bisectional curvature $B^{T}\geq0$. If $M$ is
volume $\kappa$-noncollapsed for some $\kappa>0$, then 
\begin{equation}
R^{T}\equiv0,\qquad \mathrm{Rm}^{T}\equiv0,\qquad \operatorname{Hess}^{T}f\equiv0.
\label{eq:main}
\end{equation}
The leaf space is $\mathbb{C}^{n}$ with the flat metric, $f$ is the
pull-back of an affine function on $\mathbb{C}^{n}$, and $(M,\xi,\eta,\Phi,g)
$ is isomorphic as a Sasakian manifold either to $\mathbb{H}_{n}$ with
its standard structure (if the leaves are lines) or to
$\mathbb{H}_{n}/\langle e^{L\xi}\rangle$ for some $L>0$ (if the leaves are
circles of length $L$). In particular the universal cover of $(M,g)$ is isometric
to $\mathbb{H}_{n}$.
\end{theorem}

\begin{corollary}
\label{cor:main} Let $(M^{2n+1},\xi,\eta,\Phi,g,f)$ be a complete noncompact
gradient steady Sasaki--Ricci soliton with regular or proper Reeb foliation, 
$B^{T}\geq0$ and $R^{T}\not \equiv 0$ (equivalently, by Corollary~\ref%
{cor:hopf}, $R^{T}>0$ everywhere). Then $M$ is not volume $\kappa$%
-noncollapsed for any $\kappa>0$.
\end{corollary}

For a quasi-regular structure with minimal common period $L$, let $c_{\xi}\in\pi
_{1}(M)$ be the class of the loop $s\mapsto\psi_{s}(x)$, $0\leq s\leq L$. It
is central and independent of $x$ (Lemma~\ref{lem:reeb}), and we call it the 
\emph{Reeb class}. In the coordinates $(u,z)$ of Proposition~\ref{prop:flat}
we write, as for the Gaussian suspensions of
\cite[(\IIref{eq:suspension}{5.1})]{CLQ2},
\begin{equation*}
\sigma_{A,s}(u,z)=(u+s,Az),\qquad M_{A,s}=\mathbb{H}_{n}/\langle
\sigma_{A,s}\rangle ,\qquad A\in U(n),\ s>0;
\end{equation*}
in the notation of Proposition~\ref{prop:flat}, $\sigma_{A,s}=\lambda_{A,0,s}$.

For quasi-regular foliations, finite transverse monodromy accounts for the
possible orbifold singularities.

\begin{theorem}
\label{thm:qr} Let $(M^{2n+1},\xi,\eta,\Phi,g,f)$ be a complete noncompact
quasi-regular gradient steady Sasaki--Ricci soliton with $B^{T}\geq0$ and
minimal common period $L$. If $M$ is volume $\kappa$-noncollapsed for some $\kappa
>0$, then $M$ is transversely flat, its Reeb class $c_{\xi}$ has infinite
order, and 
\begin{equation*}
(M,\xi,\eta,\Phi,g)\cong M_{A_{0},\ell_{0}}=\mathbb{H}_{n}/\langle
\sigma_{A_{0},\ell_{0}}\rangle ,
\end{equation*}
where $A_{0}\in U(n)$ has finite order $m$ and $\ell_{0}=L/m$. Moreover, the lift of $f$ to $\mathbb{H}_{n}$ is
$\operatorname{Re}\langle a,z\rangle+b$ with $A_{0}a=a$ and $b\in\mathbb{R}$. The
leaf orbifold is $\mathbb{C}^{n}/\langle A_{0}\rangle$, and $M$ is regular
if and only if $A_{0}=I$. Conversely, every such quotient is quasi-regular
and volume $\ell_{0}\omega_{2n}$-noncollapsed. In particular, no
quasi-regular soliton as above with $R^{T}\not \equiv 0$ is volume
noncollapsed. The Reeb class of every complete quasi-regular gradient steady
Sasaki--Ricci soliton with $B^{T}\geq0$ has infinite order (Remark~\ref%
{rem:finiteorder}).
\end{theorem}

Section~\ref{sec:proof} gives direct proofs of Theorems~\ref{thm:main} and~%
\ref{thm:qr}: the former applies Theorem~DZ on the leaf space, and the
latter uses Theorem~\ref{thm:simplyconn} and Proposition~\ref{prop:qrinf} to
apply Theorem~DZ on a regular covering.

For irregular foliations, the quotient geometry carries additional
symmetries and the volume comparison requires more care. The identity
component of the group of lifts of the Reeb closure to $\widehat M$ is
a connected abelian group
\begin{equation*}
\mathfrak L_0\cong\mathbb{R}^{c}\times T^{d},\qquad c\geq1,
\end{equation*}
of Sasakian automorphisms. Quotienting the noncompact directions transverse
to the lifted Reeb flow by a lattice produces a complete steady
K\"ahler--Ricci soliton $Z'$ with a holomorphic isometric torus action
$G'$. If $M_1$ is the corresponding covering of $M$, an unfolding argument
gives the exact identity
\begin{equation*}
\mu(\mathcal T(x_1,r))
=\theta\,\operatorname{vol}_{Z'}(G'\cdot B(z',r)),\qquad \theta>0,
\end{equation*}
where $\theta$ is a ratio of lattice covolumes
(Lemma~\ref{lem:latticequot}). The covering inherits the volume lower
bound from $M$, and the curvature bounds agree under this correspondence.
Consequently, the Sasakian hypothesis becomes saturated noncollapsing on
$Z'$. The required K\"ahler result is the following.

\begin{theorem}[Saturated Deng--Zhu rigidity]
\label{thm:introsatDZ} Let $(Z,h,J,f)$ be a complete gradient steady K\"a%
hler--Ricci soliton of complex dimension $m$ with $B\geq 0$, and let $G$ be
a compact abelian group of holomorphic isometries preserving $f$. If 
\begin{equation*}
\operatorname{vol}(G\cdot B(z,r))\geq \kappa r^{2m}
\end{equation*}%
for some $\kappa>0$ and every $z\in Z$ and $r>0$ satisfying $|\mathrm{Rm}%
|\leq r^{-2}$ on $B(z,r)$, then $Z$ is flat.
\end{theorem}

Theorem~\ref{thm:satDZ} proves a stronger version, under the same
assumptions on the group, with a large-scale condition and a separate
fixed-scale lower bound. Because the group acts isometrically, the curvature bound on $B(z,r)$ is equivalent to the
same bound on its saturation $G\cdot B(z,r)$.

The proof adapts the coordinate-axis and dimension-reduction strategy of
Deng--Zhu \cite{DZ20}. At an equilibrium point, equivariant holomorphic
coordinates provide axes along which the symmetry orbits have uniformly
bounded diameter. Ordinary smooth compactness is used along these axes
(Proposition~\ref{prop:axislimit}). A separate transfer estimate carries
the saturated volume hypotheses to the positive-Ricci factor of the limit
(Lemma~\ref{lem:transfer}), allowing induction on the complex dimension.
Splitting on the universal cover handles the case in which the original
potential has no critical point. For the trivial group these arguments
recover the conclusion of Theorem~DZ.

Combining the development theorem, saturated K\"ahler rigidity and the
lattice-volume identity gives the main rigidity result for every Reeb type.

\begin{theorem}
\label{TB}Let $(M^{2n+1},\xi,\eta,\Phi,g,f)$ be a complete gradient
steady Sasaki--Ricci soliton with $B^{T}\geq 0$ which is volume $\kappa $%
-noncollapsed for some $\kappa >0$. Then $M$ is transversely flat and 
\begin{equation*}
\mathrm{Rm}^{T}\equiv 0,\qquad \operatorname{Hess}^{T}f\equiv 0.
\end{equation*}%
Its universal cover is the standard Heisenberg group $\mathbb{H}_{n}$.
The potential lifts to an affine function on the transverse Euclidean space $%
\mathbb{C}^{n}$ and is constant if it has a critical point.
\end{theorem}

The proof is completed in Theorem~\ref{thm:finalreduction}. It uses the
noncollapsing hypothesis only through conditions \textup{(WSN)} and
\textup{(LNC)} of Definition~\ref{def:weaknc}; hence the conclusions of
Theorem~\ref{TB} remain valid for solitons in the stated class which satisfy
these two weaker conditions (see the end of the proof of
Theorem~\ref{thm:proper}). The following
quotient description records a consequence of Theorem~\ref{TB} and
Proposition~\ref{prop:flat}.

\begin{theorem}
\label{thmB} Under the hypotheses of Theorem~\ref{TB}, 
\begin{equation*}
M\cong \mathbb{H}_{n}/\Lambda ,
\end{equation*}%
where $\Lambda $ is a discrete freely acting group of Sasakian
automorphisms. The potential lifts to $\operatorname{Re}\langle a,z\rangle +b$ on
the transverse Euclidean space $\mathbb{C}^{n}$, and this affine function is
invariant under $\Lambda $. In particular, the potential is constant if it
has a critical point.
\end{theorem}

Theorem~\ref{TB} also has a consequence for the large-scale volume of
saturated tubes. If 
$B^{T}\geq 0$, then $r^{-2n}\mu (\mathcal{T}(x,r))$ is nonincreasing in $r$.
This transverse Bishop--Gromov inequality (Lemma~\ref{lem:volcomp}) involves
only the transverse Ricci tensor, and the limit $\nu _{T}$ of the ratio as $%
r\rightarrow \infty $ does not depend on $x$. If $\nu _{T}>0$, then $M$ is
volume $\nu _{T}$-noncollapsed, so that Theorem~\ref{TB} applies. Thus every
complete gradient steady Sasaki--Ricci soliton with $B^{T}\geq 0$ which is
not transversely flat satisfies $\mu (\mathcal{T}(x,r))=o(r^{2n})$ as $%
r\rightarrow \infty $, for every Reeb type (Corollary~\ref{cor:avr}). In the
K\"ahler setting, compare Ni's theorem on the asymptotic volume ratio of
ancient solutions of the K\"ahler--Ricci flow with nonnegative bisectional
curvature \cite{Ni05}.

\begin{remark}
\label{rem:dzuse} The logical roles of the development and rigidity
arguments are as follows.

\begin{enumerate}
\item Theorem~\ref{TA} is proved before applying noncollapsing. Its
equilibrium and local splitting arguments use transverse charts; the global
development uses completeness of the total space. No limiting compactness
argument is needed for this theorem.

\item The proof of Theorem~\ref{TB} through Theorems~\ref{thm:satDZ}
and~\ref{thm:proper} does not invoke Theorem~DZ, although its
analytic strategy follows \cite{DZ20}. The shorter direct proofs of
Theorem~\ref{thm:main} and Proposition~\ref{prop:qrinf} in
Section~\ref{sec:proof} do invoke Theorem~DZ. The general proof therefore
also supplies an alternative route to the regular and quasi-regular
conclusions.
\end{enumerate}
\end{remark}

The companion paper \cite{CTZ} studies the classification of complete
gradient steady Sasaki--Ricci solitons. The two papers share the transverse
Ricci monotonicity, equilibrium and positive-Ricci development arguments.
Their proofs are included here, and our rigidity argument does not
depend on any classification theorem of that paper. The additional
steps here are integration of the Ricci kernel in arbitrary dimension,
saturated K\"ahler rigidity, and the lattice-volume normalization. The
complete development of Theorem~\ref{thm:simplyconn} connects these rigidity
results to the companion's classification problem. Notation and conventions
follow the papers \cite{CLQ1,CLQ2} on gradient shrinking Sasaki--Ricci
solitons of dimension five; see Section~\ref{sec:sasaki}.

Section~\ref{sec:sasaki} fixes the Sasakian conventions and proves the
Reeb-action alternatives, the quotient formulas, the local soliton
identities, and transverse volume comparison. Section~\ref{sec:equilibrium}
proves Ricci monotonicity, existence of an equilibrium leaf, and development
in the positive-Ricci case. Section~\ref{sec:compact} treats compactness and
local transverse convergence, while Section~\ref{sec:split} describes the
transverse Ricci kernel and its Heisenberg realization. Section~\ref%
{sec:proof} proves the explicit classifications in the regular, proper and
quasi-regular cases. Section~\ref{sec:open} proves global integration of the
kernel, properness of the lifted Reeb flow, saturated K\"ahler rigidity,
and the lattice-volume identity, completing the proof of Theorem~\ref{TB}.

\section{Preliminaries}

\label{sec:sasaki}

\subsection{Sasakian Manifolds and Reeb Foliations}

We recall the basic definitions and identities; see \cite{Bl,BG} for
Sasakian geometry, \cite{FOW09} for its transverse K\"ahler geometry, \cite%
{Mo} for Riemannian foliations, and \cite{CTZ} for the companion
classification results. Our conventions are those of \cite[Section~2]{CLQ1}
and \cite[Section~2]{CLQ2}.

\begin{definition}[\protect\cite{Bl,BG}]
\label{def:sasaki} A $(2n+1)$-dimensional Riemannian manifold $(M^{2n+1},g)$
is called a Sasakian manifold if its metric cone 
\begin{equation*}
(C(M),\overline{g},J)=(M\times \mathbb{R}^{+},r^{2}g+dr^{2},J)
\end{equation*}%
is K\"ahler. Note that $\{r=1\}=M\times\{1\}\subset C(M)$. A \emph{%
Sasakian structure} on $M^{2n+1}$ is a quadruple $(\xi ,\eta ,\Phi ,g)$,
where $\xi $ is a vector field, $\eta $ a $1$-form, $\Phi $ a
$(1,1)$-tensor and $g$ a Riemannian metric, such that 
\begin{gather}
\eta (\xi )=1,\qquad \Phi ^{2}=-\mathrm{id}+\xi \otimes \eta ,\qquad g(\Phi
X,\Phi Y)=g(X,Y)-\eta (X)\eta (Y),  \label{eq:acm} \\
d\eta (X,Y)=2g(\Phi X,Y),  \label{eq:contact}
\end{gather}
where the induced cone structure $(\overline g,J)$ is K\"ahler, with
$J(X)=\Phi X-\eta(X)\,r\partial_r$ for $X\in TM$ and
$J(r\partial_r)=\xi$.
\end{definition}

We write $(M,\xi,\eta,\Phi,g)$ for a Sasakian manifold, and
$(M,\xi,\eta,\Phi,g,f)$ when a potential $f$ is given. For a Sasakian
structure, $\xi $ is a unit Killing field with $\nabla _{X}\xi =\Phi X$, its
orbits are
geodesics, and $\eta =g(\xi ,\cdot )$. Let $D=\ker \eta $. The \emph{%
transverse metric} $g^{T}=g|_{D}$, the transverse complex structure $%
J^{T}=\Phi |_{D}$ and the transverse K\"ahler form $\omega ^{T}=\frac{1}{2%
}d\eta $ define a K\"ahler structure on the normal bundle $TM/\mathbb{R}%
\xi \cong D$ of the Reeb foliation, with transverse Levi-Civita connection $%
\nabla ^{T}$; its curvature $\mathrm{Rm}^{T}$, Ricci tensor $\mathrm{Ric}^{T}
$, scalar curvature $R^{T}$ and bisectional curvature $B^{T}$ are basic,
i.e., invariant under the Reeb flow. For $X,Y\in D$ and $W\in TM$ one has 
\cite{BG} 
\begin{equation}
\mathrm{Ric}_{g}(X,Y)=\mathrm{Ric}^{T}(X,Y)-2g(X,Y),\qquad
\mathrm{Ric}_{g}(W,\xi)=2n\,\eta(W),  \label{eq:riccirel}
\end{equation}%
so the full scalar curvature satisfies $R_g=R^T-2n$. For a unit vector
$X\in D$ the $\Phi $-sectional curvature \cite[%
Theorem~7.3]{Bl} is 
\begin{equation*}
K(X,\Phi X)=K^{T}(X,\Phi X)-3.
\end{equation*}%
A function $u$ is \emph{basic} if $\xi u=0$; for such $u$ we write
$\Delta _{B}u=\operatorname{tr}_{g^{T}}\operatorname{Hess}^{T}u$ for the basic
Laplacian, and $\Delta _{B}u=\Delta _{g}u$ because the Reeb orbits are
geodesics \cite[(\Iref{eq:pre-Lf}{2.4})]{CLQ1}. Throughout, manifolds are
connected and $n\geq 1$; we call $n$, the complex dimension of the
transverse K\"ahler structure, the \emph{transverse dimension} of $%
M^{2n+1} $. We use real Riemannian scalar curvature, traces, norms and
Laplacians unless a complex-coordinate normalization is stated explicitly.
On $M$, $\nabla=\nabla^g$ and $\mathrm{Ric}_g$ refer to the ambient metric.
On a transverse K\"ahler chart or a K\"ahler quotient, undecorated symbols
$\nabla$, $\mathrm{Ric}$, $R$ and $\Delta$ refer to its K\"ahler metric.
We use that metric to identify symmetric two-tensors with self-adjoint
endomorphisms and to identify $1$-forms with their dual vector fields.
Our K\"ahler-form convention is $\omega ^{T}(X,Y)=g(J^{T}X,Y)=g(\Phi X,Y)$;
thus the cone form is $\frac{1}{2}d(r^{2}\eta )$. This fixes the sign of
the complex structure in the contact models below. A Reeb orbit is called 
\emph{periodic} if it is compact; the word \textquotedblleft
closed\textquotedblright\ is used only in its topological sense, so that a
properly embedded noncompact Reeb orbit is closed in $M$ but not periodic.
For a compact group, \textquotedblleft bounded orbits\textquotedblright\
always means a \emph{uniform} bound on their diameters over the entire
manifold; individual orbits are compact automatically. Likewise,
\textquotedblleft unbounded orbits\textquotedblright\ below means that these
diameters have no uniform bound.

In particular $\Phi =\nabla \xi $, as in \cite[Section~2.1]{CLQ1} and
\cite[Section~2.1]{CLQ2}, and the cone complex structure, the transverse
complex structure $J^{T}=\Phi |_{D}$, the transverse metric $g^{T}$, the
transverse K\"ahler form $\omega ^{T}=\frac{1}{2}d\eta $ and the transverse
Levi-Civita connection $\nabla ^{T}$ coincide with those of
\cite{CLQ1,CLQ2}, and so do the transverse sectional, Ricci, scalar and
bisectional curvatures. The curvature tensor $\mathrm{Rm}$ of
Subsection~\ref{subsec:riccimono} is related to the four-tensor $R$ of
\cite[(\Iref{eqn-SR1}{2.1})]{CLQ1} by $\mathrm{Rm}(X,Y,Z,W)=R(W,Z,X,Y)$. The
steady case $\lambda =0$ of the soliton equation
$\mathrm{Ric}^{T}+\operatorname{Hess}^{T}f=\lambda g^{T}$ of
\cite{CLQ1,CLQ2} is \eqref{eq:soliton} below, and the transverse
$D$-homotheties of Section~\ref{sec:compact} are the $D$-homothetic
deformations of \cite[Remark~\Iref{rem:Dhom}{2.1},
(\Iref{eq:pre-Dhom}{2.13})]{CLQ1}, with parameter $\tau >0$. As in
\cite[Remark~\Iref{rem:flow-normal}{1.2}]{CLQ1}, the letter $\tau $ is also
used for an auxiliary time parameter and, in
Theorem~\ref{thm:develop} and Proposition~\ref{prop:orbitclass}, for a deck
transformation; these uses never occur in the same argument as a
$D$-homothety.

\begin{definition}
\label{def:regular} The Sasakian structure is \emph{regular} if its Reeb
flow is periodic and induces a free action of a circle
$G=\mathbb{R}/L\mathbb{Z}$, $L>0$, and it is \emph{of proper type}, or simply \emph{proper}%
, if its Reeb flow induces a free and proper action of $G=\mathbb{R}$. In
both cases the flow of $\xi $ induces a free and proper action of the
one-dimensional Lie group $G$. Regular structures are precisely the
quasi-regular structures with free Reeb circle action.
\end{definition}

\begin{lemma}[{compare \protect\cite[Section~2.3 and Lemma~\Iref{lem:reeb}{3.2}]{CLQ1}}]
\label{lem:reeb} Let $(M,\xi,\eta,\Phi,g)$ be a complete Sasakian
manifold, $\psi _{s}$ its Reeb flow and $H$ the closure of $\{\psi _{s}\}$
in $\operatorname{Isom}(M,g)$.

\begin{enumerate}
\item Either $H$ is a compact torus, or $\{\psi _{s}\}$ is closed in $\operatorname{%
Isom}(M,g)$, isomorphic to $\mathbb{R}$, and acts freely and properly. In
the second case $Z=M/\mathbb{R}$ is a smooth complete K\"ahler manifold
and $\pi \colon M\rightarrow Z$ is a principal $\mathbb{R}$-bundle.

\item All Reeb orbits are periodic if and only if $H$ is a circle. Then the
Reeb flow is periodic with a minimal common period $L>0$, all isotropy
groups $\{s\in \mathbb{R}/L\mathbb{Z}:\psi _{s}(x)=x\}$ are finite cyclic,
and the class $c_{\xi }\in \pi _{1}(M,x)$ of the loop $s\mapsto \psi _{s}(x)$%
, $0\leq s\leq L$, is central. Along a path from $x$ to $x^{\prime }$ the
corresponding loops are freely homotopic.
\end{enumerate}
\end{lemma}

\begin{proof}
The Reeb field is bounded and the metric is complete, so its flow is defined
for all real times. The isometry group is a Lie group acting properly on $M$ 
\cite{MS}, and $H$ is a connected abelian Lie group; write $H\cong\mathbb{R}%
^{a}\times T^{b}$. If the projection of the Reeb one-parameter subgroup to $%
\mathbb{R}^{a}$ is nonzero, convergence of a sequence of its elements forces
convergence of the corresponding time parameters. The subgroup is therefore
closed and isomorphic to $\mathbb{R}$. Its stabilizers are compact, hence
trivial, so its action is free and proper. The quotient assertions follow
from Lemma~\ref{lem:regular}. If that projection is zero, density of the
Reeb subgroup in $H $ implies that $H$ is a compact torus.

Suppose now that every Reeb orbit is periodic. The proper alternative is
then impossible, so $H$ is a compact torus, and every $H$-orbit is a circle.
The principal orbit theorem \cite{Bre} for a compact torus action shows that
the principal stabilizer is the same subgroup on the open dense principal
stratum, since $H$ is abelian. This subgroup fixes a dense set and is
therefore trivial, because the action is effective. Thus the principal orbit
has dimension $\dim H=1$, so $H$ is a circle. Conversely, if $H$ is a
circle, the nonzero field $\xi$ has a minimal common period $L>0$ and finite
cyclic stabilizers. For any path $\alpha$ in $M$, the map $%
(s,t)\mapsto\psi_s(\alpha(t))$, $0\leq s\leq L$, gives the free homotopy
between the corresponding orbit loops. When $\alpha$ is a loop, this map
fills their commutator, proving that the Reeb class is central.
\end{proof}

\begin{lemma}[{compare \protect\cite[Section~2.3,
(\Iref{eq:pre-BW}{2.17})]{CLQ1}}]
\label{lem:regular} Let $(M,\xi,\eta,\Phi,g)$ be a regular or proper
Sasakian manifold, with $G$ as in Definition~\ref{def:regular}. Then:

\begin{enumerate}
\item $Z=M/G$ is a smooth $2n$-manifold, $\pi \colon M\rightarrow Z$ is a
principal $G$-bundle with connection form $\eta $, and there is a unique K%
\"ahler structure $(g_{Z},J_{Z},\omega _{Z})$ on $Z$ with $g^{T}=\pi
^{\ast }g_{Z}$, $d\pi \circ \Phi =J_{Z}\circ d\pi $ on $D$, and $d\eta
=2\pi ^{\ast }\omega _{Z}$;

\item basic tensors on $D$ are exactly pull-backs of tensors on $Z$; in
particular $\mathrm{Rm}^{T}=\pi ^{\ast }\mathrm{Rm}_{g_{Z}}$, $\mathrm{Ric}%
^{T}=\pi ^{\ast }\mathrm{Ric}_{g_{Z}}$, a basic function is $u=u_{Z}\circ
\pi $, and $\operatorname{Hess}^{T}u=\pi ^{\ast }\operatorname{Hess}_{g_{Z}}u_{Z}$;

\item $\pi \colon (M,g)\rightarrow (Z,g_{Z})$ is a Riemannian submersion
with totally geodesic fibers, so $\Delta _{g}(u_{Z}\circ \pi )=(\Delta
_{g_{Z}}u_{Z})\circ \pi $; if $M$ is complete then so is $Z$, and $\pi
_{1}(Z)$ is a quotient of $\pi _{1}(M)$;

\item if $G=\mathbb{R}/L\mathbb{Z}$, then for $x\in M$ and $r>0$ the
saturated tube of Definition~\ref{def:noncollapsed} is $\mathcal{T}(x,r)=\pi
^{-1}(B_{Z}(\pi (x),r))$, and $\mu (\mathcal{T}(x,r))=L\,\operatorname{vol}%
_{g_{Z}}(B_{Z}(\pi (x),r))$.
\end{enumerate}
\end{lemma}

\begin{proof}
In both cases $G$ acts freely and properly by Sasakian automorphisms. The
quotient is therefore a smooth manifold and $\pi$ is a principal $G$-bundle.
The identities $\eta(\xi)=1$ and $\mathcal{L}_\xi\eta=0$ make $\eta$ a
connection form. The basic tensors $g^T$ and $J^T$ descend to $g_Z$ and $J_Z$%
; the local transverse K\"ahler structures agree on overlaps, so these
tensors define a K\"ahler structure on $Z$. The identity $%
d\eta=2\pi^*\omega_Z$ follows from the definition of $\omega^T$. This proves
(1). Invariance along the connected fibers gives the pull-back
characterization of basic tensors, and the transverse Levi-Civita connection
is the pull-back of that on $Z$. Its curvature and the Hessian of a basic
function consequently descend as in (2).

The fibers are geodesics because $\nabla_\xi\xi=0$. The submersion formula
for the Laplacian therefore has no mean-curvature term, giving the identity
in (3). If $M$ is complete, a horizontal lift of a unit-speed geodesic in $Z$
extends for every finite time: its speed is one, so completeness prevents
escape in finite time. Thus $Z$ is complete. The homotopy sequence of the
principal bundle, whose fiber $G$ is connected, shows that $%
\pi_1(M)\to\pi_1(Z)$ is surjective. Finally, distance from a fiber equals
distance from its image in the quotient, by projection and horizontal
lifting. In the circle case every fiber has length $L$. Integrating the
submersion volume form over the fibers gives (4).
\end{proof}

\begin{lemma}
\label{lem:tubecover} Let $q\colon M^{\prime }\rightarrow M$ be a Riemannian
covering of complete Sasakian manifolds which intertwines the Sasakian
structures, and assume that all Reeb orbits of $M$ and $M^{\prime }$ are
periodic. Then $q(\mathcal{T}(x^{\prime },r))=\mathcal{T}(q(x^{\prime }),r)$
for all $x^{\prime }\in M^{\prime }$ and $r>0$. Consequently $\mu (\mathcal{T%
}(q(x^{\prime }),r))\leq \mu (\mathcal{T}(x^{\prime },r))$, and $\sup_{%
\mathcal{T}(q(x^{\prime }),r)}|\mathrm{Rm}^{T}|=\sup_{\mathcal{T}(x^{\prime
},r)}|\mathrm{Rm}^{T}|$.
\end{lemma}

\begin{proof}
Write $x=q(x^{\prime })$ and let $\gamma ^{\prime },\gamma $ be the periodic
Reeb orbits through $x^{\prime },x$. Intertwining the flows gives $q(\gamma
^{\prime })=\gamma $. The $1$-Lipschitz property gives $q(\mathcal{T}%
(x^{\prime },r))\subset \mathcal{T}(x,r)$. Conversely, join a point $a\in
\gamma $ to $y\in \mathcal{T}(x,r)$ by a curve of length less than $r$.
Choose $a^{\prime }\in \gamma ^{\prime }$ with $q(a^{\prime })=a$ and lift
this curve starting at $a^{\prime }$. Its endpoint is in $\mathcal{T}%
(x^{\prime },r)$ and projects to $y$. Thus the tubes map onto one another.
The area formula for a local isometry gives the volume inequality, and the
curvature norms agree under the covering, giving equality of the suprema. No
normality of the covering is required.
\end{proof}

\begin{lemma}
\label{lem:count} Let $\Gamma $ be an infinite group acting properly
discontinuously by isometries on $\mathbb{C}^{n}$, let $F$ be a Dirichlet
fundamental domain centered at a point with trivial stabilizer, and for $%
z\in \mathbb{C}^{n}$ let $N_{z}(r)$ be the number of $\gamma \in \Gamma $
with $|\gamma z-z|<r$. Then $N_{z}(r)\rightarrow \infty $ as $r\rightarrow
\infty $, and 
\begin{equation*}
\operatorname{vol}\big(F\cap \Gamma \cdot B(z,r)\big)\leq \omega
_{2n}(2r)^{2n}/N_{z}(r).
\end{equation*}
\end{lemma}

\begin{proof}
Each $N_{z}(r)$ is finite by proper discontinuity, and $N_{z}(r)\rightarrow
\infty $ since $\Gamma $ is infinite. Points of $F$ with nontrivial
stabilizer, or on $\partial F$, form a null set. For any other $y\in F\cap
\Gamma B(z,r)$ choose $\gamma _{y}$ with $\gamma _{y}y\in B(z,r)$. If $%
|\gamma z-z|<r$, then $|\gamma \gamma _{y}y-z|\leq |\gamma _{y}y-z|+|\gamma
z-z|<2r$, and distinct pairs $(\gamma ,y)$ give distinct points $\gamma
\gamma _{y}y$, since each orbit meets the interior of $F$ at most once and $%
y $ has trivial stabilizer. As the maps $y\mapsto \gamma \gamma _{y}y$ are
isometries on the measurable pieces where $\gamma _{y}$ is constant, $%
N_{z}(r)\operatorname{vol}(F\cap \Gamma B(z,r))\leq \operatorname{vol}B(z,2r)$.
\end{proof}

\begin{theorem}[\protect\cite{Ta}]
\label{thm:tanno} A complete simply connected Sasakian manifold of constant $%
\Phi $-sectional curvature $-3$, equivalently a complete simply connected
transversely flat Sasakian manifold, is isomorphic to the Heisenberg group $%
\mathbb{H}_{n}=\mathbb{R}^{2n+1}$ with its standard structure 
\begin{equation*}
\eta =\frac{1}{2}\big(dt-\sum_{i}y_{i}\,dx_{i}\big),\qquad \xi =2\partial
_{t},\qquad g=\frac{1}{4}\sum_{i}(dx_{i}^{2}+dy_{i}^{2})+\eta \otimes \eta .
\end{equation*}
\end{theorem}

\begin{proposition}[Transversely flat structures]
\label{prop:flat} Let $(M,\xi,\eta,\Phi,g)$ be a complete transversely
flat Sasakian manifold. Let $\mathbb{H}_{n}=\mathbb{R}\times \mathbb{C}%
^{n}$, with coordinates $(u,z)$, 
\begin{equation*}
\eta _{H}=du+\textstyle\sum_{j}(x_{j}\,dy_{j}-y_{j}\,dx_{j}),\qquad \xi
_{H}=\partial _{u},\qquad g_{H}=\sum_{j}(dx_{j}^{2}+dy_{j}^{2})+\eta
_{H}\otimes \eta _{H},
\end{equation*}%
and with $\Phi _{H}$ the horizontal lift of the standard complex structure
of $\mathbb{C}^{n}$, i.e., of multiplication by $\sqrt{-1}$; by a linear change of coordinates and a gauge change $%
u\mapsto u+\beta (z)$ this is the structure of Theorem~\ref{thm:tanno}.

\begin{enumerate}
\item The universal cover of $M$ is isomorphic to $\mathbb{H}_{n}$,
and $M\cong \mathbb{H}_{n}/\Lambda $, where $\Lambda \cong \pi _{1}(M)$
is a discrete group of Sasakian automorphisms acting freely. Every
Sasakian automorphism of $\mathbb{H}_{n}$ is of the form 
\begin{equation*}
\lambda _{A,b,s}(u,z)=\big(u+s-\operatorname{Im}\langle b,Az\rangle ,\ Az+b\big)%
,\qquad A\in U(n),\ b\in \mathbb{C}^{n},\ s\in \mathbb{R},
\end{equation*}%
where $\langle w,z\rangle =\sum_{j}\bar{w}_{j}z_{j}$. It covers the
holomorphic isometry $\bar{\lambda}(z)=Az+b$ of the leaf space $\mathbb{C}%
^{n}$. We write $\sigma _{A,s}=\lambda _{A,0,s}$, i.e.,
$\sigma _{A,s}(u,z)=(u+s,Az)$.

\item In the proper case, if $M$ is volume $\kappa $-noncollapsed, then $%
\Lambda =\{1\}$ and $M\cong \mathbb{H}_{n}$.

\item In the quasi-regular case with minimal common period $L$, $\Lambda $ contains 
$\sigma _{I,L}=\lambda _{I,0,L}$, which represents $c_{\xi }$, so $c_{\xi }$ has
infinite order, and the image $\bar{\Lambda}$ of $\Lambda $ in $\operatorname{Isom}(%
\mathbb{C}^{n})$ is discrete. If moreover $M$ is volume $\kappa $%
-noncollapsed, then, after conjugation by a translation of $\mathbb{C}^{n}$, 
$\Lambda =\langle \sigma _{A_{0},\ell _{0}}\rangle $, where $A_{0}\in
U(n) $ has finite order $m$ and $m\ell _{0}=L$. Conversely,
$M_{A_{0},\ell _{0}}=\mathbb{H}_{n}/\langle \sigma _{A_{0},\ell _{0}}\rangle $
is quasi-regular and volume $\ell _{0}\omega _{2n}$-noncollapsed.
\end{enumerate}

In particular, a transversely flat structure which is volume $\kappa$%
-noncollapsed is isomorphic to $\mathbb{H}_{n}$ if it is proper, and to $%
\mathbb{H}_{n}/\langle \sigma _{I,L}\rangle =\mathbb{H}_{n}/\langle
e^{L\xi }\rangle $ if it is regular.
\end{proposition}

\begin{proof}
(1) The universal cover with the lifted structure is complete, simply
connected and transversely flat, i.e., of constant $\Phi $-sectional
curvature $-3$; by Theorem~\ref{thm:tanno} it is isomorphic to $\mathbb{H}_{n}$, and the deck group $\Lambda $ acts freely and properly
discontinuously by Sasakian automorphisms. A Sasakian automorphism commutes
with the Reeb
flow and therefore covers a holomorphic isometry $z\mapsto Az+b$ of $\mathbb{%
C}^{n}$. Since $\sum_{j}(x_{j}dy_{j}-y_{j}dx_{j})=\operatorname{Im}\langle
z,dz\rangle $ and $\operatorname{Im}\langle Az+b,d(Az+b)\rangle =\operatorname{Im}%
\langle z,dz\rangle +d\,\operatorname{Im}\langle b,Az\rangle $, the lifts
preserving $\eta _{H}$ are exactly the maps $\lambda _{A,b,s}$. (2) Let $%
q\colon \mathbb{H}_{n}\rightarrow M=\mathbb{H}_{n}/\Lambda $ be the
covering map and $\pi \colon M\rightarrow Z=M/\mathbb{R}$ the quotient by
the free proper Reeb action. No nontrivial element of $\Lambda $ is a Reeb
translation, since such an element would give a periodic Reeb orbit in $M$.
Thus the projection $\Lambda \rightarrow \bar{\Lambda}$ is an isomorphism.
We first verify that $\bar{\Lambda}$ acts freely and properly
discontinuously on $\mathbb{C}^{n}$. If $\bar{\lambda}z=z$, write $\lambda
(0,z)=(t,z)$. Since $q\circ \lambda =q$ and $q$ intertwines the Reeb flows, $%
\psi _{t}(q(0,z))=q(0,z)$. Freeness of the Reeb action gives $t=0$, and
freeness of the deck action then gives $\lambda =1$. For proper
discontinuity, fix a compact set $K\subset \mathbb{C}^{n}$ and put $%
C=q(\{0\}\times K)$. Whenever $\bar{\lambda}K\cap K\neq \varnothing $,
choose $z,w\in K$ such that $\bar{\lambda}z=w$, and write $\lambda
(0,z)=(t,w)$. Then 
\begin{equation*}
q(0,z)=q(t,w)=\psi _{t}(q(0,w)).
\end{equation*}%
The properness of the Reeb action implies that $\{t\in \mathbb{R}:\psi
_{t}(C)\cap C\neq \varnothing \}$ is compact: it is the time-coordinate
projection of the inverse image of $C\times C$ under the proper action map $%
(t,x)\mapsto (x,\psi _{t}(x))$. Thus $|t|\leq T_{K}$ for a constant
depending only on $K$. Consequently $\lambda (\{0\}\times K)$ meets the
compact set $[-T_{K},T_{K}]\times K$. Proper discontinuity of the deck
action allows only finitely many such $\lambda $, and hence only finitely
many such $\bar{\lambda}$. The map $\bar{q}\colon \mathbb{C}^{n}\rightarrow
Z $ defined by $\bar{q}(z)=\pi (q(0,z))$ is surjective and has precisely the 
$\bar{\Lambda}$-orbits as its fibers. Indeed, two points have the same image
exactly when their lifts to $\mathbb{H}_{n}$ differ by a deck
transformation and a Reeb translation. Since $q$ preserves the Sasakian
structures, the transverse metrics on the two Reeb quotients make $\bar{q}$
a local isometry by Lemma~\ref{lem:regular}(1). It therefore induces a
Riemannian isometry $\mathbb{C}^{n}/\bar{\Lambda}\cong Z$. A nontrivial
finite group of Euclidean isometries fixes the barycenter of an orbit, so
freeness implies that $\bar{\Lambda}\neq \{1\}$ would be infinite. For a
Dirichlet fundamental domain $F$, the quotient metric and volume give 
\begin{equation*}
\operatorname{vol}B_{Z}(\bar{q}(z),r)=\operatorname{vol}\bigl(F\cap \bar{\Lambda}\cdot
B(z,r)\bigr),
\end{equation*}%
with fundamental-domain boundaries disregarded as null sets. The right-hand
side is $o(r^{2n})$ by Lemma~\ref{lem:count}. Since $Z$ is flat, the
curvature condition holds for every $r$, and this contradicts noncollapsing
at large scales. Hence $\Lambda =\{1\}$. (3) Since $\psi _{L}=\mathrm{id}$
on $M$, the lift $\sigma _{I,L}=\lambda _{I,0,L}$ of $\psi _{L}$ is a deck
transformation; it is the one represented by $c_{\xi }$, and it has infinite
order. By minimality of $L$, the Reeb translations in $\Lambda $ form
$\langle \sigma _{I,L}\rangle $. If $\lambda _{k}=\lambda _{A_{k},b_{k},s_{k}}\in
\Lambda $ with $(A_{k},b_{k})\rightarrow (I,0)$, then after multiplication
by powers of $\sigma _{I,L}$ we may assume $s_{k}\in \lbrack 0,L)$, so a
subsequence converges in the automorphism group; $\Lambda $ being discrete, $%
\lambda _{k}$ is eventually constant. Hence $\bar{\Lambda}=\Lambda /\langle
\sigma _{I,L}\rangle $ is discrete and acts properly discontinuously on $\mathbb{C}%
^{n}$, and $M_{1}=\mathbb{H}_{n}/\langle \sigma _{I,L}\rangle =(\mathbb{R}/L%
\mathbb{Z})\times \mathbb{C}^{n}$ is a covering of $M$ by a regular
structure, with deck group $\bar{\Lambda}$. Assume that $M$ is volume
noncollapsed at large scales, and let $F$ be a Dirichlet domain for $\bar{%
\Lambda}$. If $x\in M$ and $z$ is the leaf of a point of $M_{1}$ over $x$,
the preimage of $\mathcal{T}(x,r)$ in $M_{1}$ is $p_{1}^{-1}(\bar{\Lambda}%
\cdot B(z,r))$ by Lemmas~\ref{lem:tubecover} and~\ref{lem:regular}(4), where 
$p_{1}\colon M_{1}\rightarrow \mathbb{C}^{n}$ is the projection, and $%
p_{1}^{-1}(F)$ is a fundamental domain for $\bar{\Lambda}$ up to a null set;
hence 
\begin{equation}
\mu \big(\mathcal{T}(x,r)\big)=L\,\operatorname{vol}\big(F\cap \bar{\Lambda}\cdot
B(z,r)\big).  \label{eq:flatvolume}
\end{equation}%
If $\bar{\Lambda}$ were infinite, Lemma~\ref{lem:count} would give $\mu (%
\mathcal{T}(x,r))=o(r^{2n})$, contradicting noncollapsing at large scales,
since $\mathrm{Rm}^{T}=0$, the curvature condition holds at every radius. So 
$\bar{\Lambda}$ is finite; it fixes the barycenter of an orbit, and after
conjugation by a translation $\bar{\Lambda}\subset U(n)$, so that every
element of $\Lambda $ is of the form $\lambda _{A,0,s}$. If $\lambda
_{A,0,0}\in \Lambda $, then $A=I$, because $\lambda _{A,0,0}$ fixes the
points $(u,0)$ and $\Lambda $ acts freely. Hence the homomorphism $\lambda
_{A,0,s}\mapsto s$ is injective on $\Lambda $. Its image contains $L\mathbb{Z%
}$, the image of $\langle \sigma _{I,L}\rangle $, with index at most $|\bar{\Lambda%
}|<\infty $, so it is a discrete subgroup of $\mathbb{R}$. Thus $\Lambda $
is infinite cyclic, generated by one element $\sigma _{A_{0},\ell _{0}}$
with $\ell _{0}>0$. Its powers which are Reeb translations are those with $%
A_{0}^{j}=I$, so $\sigma _{I,L}=\sigma _{A_{0},\ell _{0}}^{m}$ with $m$ the
order of $A_{0}$, and $m\ell _{0}=L$. Conversely, if $A_{0}$ has order $m$,
then $\sigma _{A_{0},\ell _{0}}^{m}$ is the Reeb
translation by $L=m\ell _{0}$, so all Reeb orbits are periodic, and %
\eqref{eq:flatvolume} holds with $\bar{\Lambda}=\langle A_{0}\rangle $.
Since $\operatorname{vol}(F\cap \bar{\Lambda}B(z,r))=\frac{1}{m}\operatorname{vol}(\bar{%
\Lambda}B(z,r))\geq \frac{1}{m}\omega _{2n}r^{2n}$, we get $\mu (\mathcal{T}%
(x,r))\geq \ell _{0}\omega _{2n}r^{2n}$. The final assertion follows from
(2), and from (3) with $A_{0}=I$.
\end{proof}

\subsection{Transverse Connection along the Reeb Flow and Transverse Volume
Comparison}

\label{subsec:fullconn}

We record two facts on Sasakian manifolds of arbitrary Reeb type. The first
describes the transverse Levi-Civita connection in the direction of the Reeb
field. It justifies the passage from the local and horizontal information of
Lemma~\ref{lem:smp} to global parallel sections on simply connected
manifolds in Propositions~\ref{prop:heis} and~\ref{prop:globalsplit}; for
the transverse Ricci kernel of a shrinking soliton of transverse dimension
two the same verification is carried out in the proof of
\cite[Theorem~\IIref{thm:nonneg-op}{6.3}]{CLQ2}. The second is a transverse
Bishop--Gromov inequality for saturated tubes; for $n=2$ and structures of
torus type it is \cite[Lemma~\IIref{lem:transverse-CY}{B.2}]{CLQ2}.
The Bishop--Gromov inequality for $g$ itself is not available, since $%
\mathrm{Ric}_{g}|_{D}=\mathrm{Ric}^{T}-2g^{T}$ by \eqref{eq:riccirel}; only the
transverse Ricci tensor enters.

We regard $\nabla^{T}$ as a connection on the vector bundle $D\to M$ in all
directions: for a vector field $W$ on $M$ and a section $Y$ of $D$ we put 
\begin{equation}  \label{eq:fullconn}
\nabla^{T}_{W}Y=\pi_{D}\big(\nabla_{W-\eta(W)\xi }Y\big)+\eta(W)\,[\xi,Y].
\end{equation}
Here $[\xi,Y]$ is a section of $D$, because $\mathcal{L}_{\xi}\eta=0$ gives $%
\eta([\xi,Y])=\xi(\eta(Y))=0$. The right-hand side of \eqref{eq:fullconn} is 
$C^{\infty}(M)$-linear in $W$ and satisfies the Leibniz rule in $Y$. Under
the identification $D\cong TM/\mathbb{R}\xi$ it is the connection of
\cite[(\Iref{eq:pre-nablaT}{2.3})]{CLQ1}, and along the leaves it is the Bott connection. A section $s$
of $D$, or a subbundle of $D$, is called \emph{basic} if it is invariant
under the Reeb flow $\psi_{\tau}$; for a section this means $[\xi,s]=0$. We
write $R^{\nabla^{T}}(W_{1},W_{2})=\nabla^{T}_{W_{1}}\nabla^{T}_{W_{2}}-%
\nabla^{T}_{W_{2}}\nabla^{T}_{W_{1}}-\nabla^{T}_{[W_{1},W_{2}]}$ for the
curvature of \eqref{eq:fullconn}. Foliated charts $\pi _{U}\colon
U\rightarrow V$, the curvature $R^{h}$ of the local quotient metric $h$ and
formula \eqref{eq:transcov} are recalled at the beginning of Subsection~\ref%
{subsec:riccimono}; they do not depend on the results of this subsection.

\begin{lemma}[The transverse connection along the Reeb flow]
\label{lem:fullconn} Let $(M,\xi,\eta,\Phi,g)$ be a Sasakian manifold, not
necessarily complete.

\begin{enumerate}
\item $\nabla^{T}$ is a metric connection on $(D,g^{T})$, and $%
\nabla^{T}\Phi|_{D}=0$. Its curvature satisfies $\iota_{\xi}R^{\nabla^{T}}=0$%
, and for $X_{1},X_{2}\in D_{x}$ the endomorphism $R^{%
\nabla^{T}}(X_{1},X_{2})$ of $D_{x}$ is the transverse curvature operator $%
\mathrm{Rm}^{T}(X_{1},X_{2})$: for every foliated chart $\pi_{U}\colon U\to
V $ as in Subsection~\ref{subsec:riccimono}, every $x\in U$ and every $Y\in
D_{x}$, 
\begin{equation*}
d\pi_{U}\big(R^{\nabla^{T}}(X_{1},X_{2})Y\big)=R^{h}\big(d\pi_{U}X_{1},d%
\pi_{U}X_{2}\big)\,d\pi_{U}Y .
\end{equation*}

\item Let $x\in M$ and $W\in D_{x}$. Along every arc $\tau\mapsto\psi_{\tau
}(x)$ of the Reeb orbit, the $\nabla^{T}$-parallel transport of $W$ is $%
d\psi_{\tau}(W)$. Consequently a subbundle $E\subset D$ is basic if and only
if $\nabla^{T}_{\xi}$ maps sections of $E$ to sections of $E$. A subbundle
which is $\nabla^{T}$-parallel in all directions is basic, and if $M$ is
complete it is invariant under the closure $H$ of $\{\psi_{\tau}\}$ in $%
\operatorname{Isom}(M,g)$.

\item Let $E\subset D$ be a basic subbundle such that $\nabla^{T}_{X}Y$ is a
section of $E$ for every $X\in D$ and every section $Y$ of $E$, and such
that $\mathrm{Rm}^{T}(X_{1},X_{2})Y=0$ for $X_{1},X_{2}\in D$ and $Y\in E$.
Then $\nabla^{T}$ maps sections of $E$ to sections of $E$ in all directions,
and its restriction $\nabla^{E}$ is a flat metric connection on $E$: all
curvature components of $\nabla^{E}$ vanish, including those with an
argument $\xi$.

\item In the situation of \textup{(3)}, assume that $M$ is connected and
simply connected. Then for every $x\in M$ and $v\in E_{x}$ there is a unique
section $s$ of $E$ with $\nabla^{T}s=0$ and $s(x)=v$. It is basic, and $%
g^{T}(s,s^{\prime})$ is constant for any two such sections. In particular $E$
is trivialized by global orthonormal $\nabla^{T}$-parallel basic sections.
\end{enumerate}
\end{lemma}

\begin{proof}
(1) In horizontal directions $\nabla^T$ is the Levi-Civita connection of the
local K\"ahler quotients, by \eqref{eq:transcov}; it is metric and preserves 
$J^T=\Phi|_D$. In the Reeb direction, $\xi\big(g(Y,Z)\big)%
=g([\xi,Y],Z)+g(Y,[\xi,Z])$ because $\xi$ is a Killing field, and $[\xi,\Phi
Y]=\Phi[\xi,Y]$, because the flow of $\xi$ preserves $g$ and $\xi$, hence
$\Phi=\nabla\xi$. Let $\pi_U\colon U\to V$ be a foliated chart. For a vector
field $\bar Y$ on $V$ let $\bar Y^h$ be its horizontal lift, the section of $%
D|_U$ with $d\pi_U(\bar Y^h)=\bar Y$. The fields $\xi$ and $\bar Y^h$ are $%
\pi_U$-related to $0$ and to $\bar Y$, so $[\xi,\bar Y^h]$ is $\pi_U$%
-related to $0$, i.e., it is a multiple of $\xi$; it is also a section of $D$%
. Hence 
\begin{equation}  \label{eq:liftbasic}
[\xi,\bar Y^h]=0,\qquad\text{that is,}\qquad\nabla^T_\xi\bar Y^h=0 .
\end{equation}
By \eqref{eq:transcov}, $\nabla^T_{\bar X^h}\bar Y^h=(\nabla^h_{\bar X}\bar
Y)^h$. Moreover $[\bar X^h,\bar Z^h]-[\bar X,\bar Z]^h$ is $\pi_U$-related
to $0$, hence equal to $c\,\xi$ for a function $c$, and $\nabla^T_{c\xi}\bar
Y^h=c\,[\xi,\bar Y^h]=0$. Since $R^{\nabla^T}$ is a tensor and the
horizontal lifts of a local frame of $TV$ form a local frame of $D|_U$, it
suffices to evaluate $R^{\nabla^T}$ on such lifts, and \eqref{eq:liftbasic}
gives 
\begin{gather*}
R^{\nabla^T}(\xi,\bar X^h)\bar Y^h=\nabla^T_\xi(\nabla^h_{\bar X}\bar
Y)^h-\nabla^T_{\bar X^h}\nabla^T_\xi\bar Y^h -\nabla^T_{[\xi,\bar X^h]}\bar
Y^h=0, \\
R^{\nabla^T}(\bar X^h,\bar Z^h)\bar Y^h=\big(\nabla^h_{\bar X}\nabla^h_{\bar
Z}\bar Y-\nabla^h_{\bar Z}\nabla^h_{\bar X}\bar Y -\nabla^h_{[\bar X,\bar
Z]}\bar Y\big)^h=\big(R^h(\bar X,\bar Z)\bar Y\big)^h .
\end{gather*}
Together with $R^{\nabla^T}(\xi,\xi)=0$ this proves (1). (2) Let $S$ be a
small hypersurface through $x$ transversal to $\xi$, let $W_{S}$ be a
section of $D|_S$ with $W_{S}(x)=W$, and let $\varepsilon>0$ be so
small that $(\tau,y)\mapsto\psi_\tau(y)$ is a diffeomorphism of $%
(-\varepsilon,\varepsilon)\times S$ onto an open set $O$. Since $\psi_\tau$
preserves $\eta$, it preserves $D$, and $Y(\psi_\tau(y))=d\psi_\tau\big(%
W_{S}(y)\big)$ defines a section $Y$ of $D|_O$ with $%
(\psi_\sigma)_*Y=Y$ wherever both sides are defined. Hence $\nabla^T_\xi
Y=[\xi,Y]=0$, and $\tau\mapsto Y(\psi_\tau(x))=d\psi_\tau(W)$ is parallel
for $|\tau|<\varepsilon$. Applying this at the points of a longer arc, and
using $d\psi_{\tau+\sigma}=d\psi_\sigma\circ d\psi_\tau$, gives the first
assertion. If $E$ is basic and $Y$ is a section of $E$, then $[\xi,Y](x)=%
\frac{d}{d\tau}\big|_{\tau=0}\,d\psi_{-\tau}\big(Y(\psi_\tau(x))\big)$ is
the derivative of a curve in $E_x$, so $\nabla^T_\xi Y=[\xi,Y]$ is a section
of $E$. Conversely, if $\nabla^T_\xi$ maps sections of $E$ to sections of $E$%
, then parallel transport along Reeb orbits maps $E$ into $E$, by uniqueness
for the linear equation of parallel transport, and therefore $%
d\psi_\tau(E_x)=E_{\psi_\tau(x)}$. A subbundle which is $\nabla^T$-parallel
in all directions satisfies this condition. Finally let $M$ be complete and $%
h\in H$, and choose $\tau_j$ with $\psi_{\tau_j}\to h$ in $\operatorname{Isom}(M,g)$%
. Then $d\psi_{\tau_j}\to dh$, because $\operatorname{Isom}(M,g)$ is a Lie group
acting smoothly on $M$ \cite{MS}, and $dh(E_x)=\lim_jd\psi_{\tau_j}(E_x)=%
\lim_jE_{\psi_{\tau_j}(x)}=E_{h(x)}$ by continuity of $E$. (3) By (2), $%
\nabla^T_\xi$ maps sections of $E$ to sections of $E$, and by hypothesis so
does $\nabla^T_X$ for $X\in D$. Thus $\nabla^T$ restricts to a metric
connection $\nabla^E$ on $E$, whose curvature is the restriction of $%
R^{\nabla^T}$ to $E$. By (1) and the hypothesis this restriction vanishes on
pairs of horizontal vectors, and by (1) it vanishes on pairs containing $\xi$%
. (4) The restricted holonomy group of the flat connection $\nabla^E$ is
trivial by the Ambrose--Singer theorem \cite[Chapter~II]{KN1}, and it is the
full holonomy group because $M$ is simply connected. Hence the parallel
transport of $v$ along a path from $x$ to $y$ does not depend on the path,
and it defines a section $s$ of $E$ with $s(x)=v$. Near every point, $s$ is
a constant linear combination of the local parallel frame obtained by
parallel transport along radial paths in a ball, so $s$ is smooth and $%
\nabla^Ts=0$. Uniqueness holds because a parallel section is determined
along every path by its value at the initial point. Finally $%
[\xi,s]=\nabla^T_\xi s=0$, so $s$ is basic, and $g^{T}(s,s^{\prime })$ is
constant because $\nabla^T$ is metric.
\end{proof}

\begin{lemma}[Transverse volume comparison]
\label{lem:volcomp} Let $(M^{2n+1},\xi,\eta,\Phi,g)$ be a complete Sasakian
manifold with $\mathrm{Ric}^{T}\ge0$, and for $x\in M$ and $r>0$ put $%
V_{x}(r)=\mu(\mathcal{T}(x,r))$, with $\mathcal{T}$ and $\mu$ as in
Definition~\ref{def:noncollapsed}.

\begin{enumerate}
\item For every $x\in M$ the function $r\mapsto r^{-2n}V_{x}(r)$ is
nonincreasing on $(0,\infty)$: 
\begin{equation*}
V_{x}(r_{1})\ \ge\ \Big(\frac{r_{1}}{r_{2}}\Big)^{2n}V_{x}(r_{2})%
\qquad(0<r_{1}\le r_{2}).
\end{equation*}

\item The limit $\nu_{T}=\lim_{r\to\infty}r^{-2n}V_{x}(r)\in[0,\infty)$
exists and does not depend on $x$, and $V_{x}(r)\ge\nu_{T}\,r^{2n}$ for all $%
x\in M$ and $r>0$. We call $\nu_{T}$ the \emph{transverse asymptotic volume
ratio} of $M$.

\item If $M$ is noncompact, then $V_{x}(2r+3)\ge\frac{r}{4n}\,V_{x}(1)$ for
all $x\in M$ and $r\ge1$. In particular $V_{x}(r)\to\infty$ as $r\to\infty$,
and $\operatorname{vol}_{g}(M)=\infty$.
\end{enumerate}
\end{lemma}

\begin{proof}
By Lemma~\ref{lem:reeb}(1), $M$ is of proper type or of torus type. \emph{%
The proper case.} Here $V_x(r)=\operatorname{vol}_{g_Z}B_Z(\pi(x),r)$, where $Z=M/%
\mathbb{R}$ is a complete K\"ahler manifold with $\mathrm{Ric}_{g_Z}\ge0$,
by Lemmas~\ref{lem:reeb}(1) and~\ref{lem:regular}(2). Thus (1) is the
Bishop--Gromov inequality on $Z$, and (2) and (3) follow from (1) exactly as
in the torus case below, with points of $Z$ in place of the orbit closures $%
P_x$, once we know that $Z$ is noncompact. The principal $\mathbb{R}$-bundle 
$\pi$ is trivial, so there is a function $u$ on $M$ with $%
u\circ\psi_\tau=u+\tau$. Then $\eta-du$ is basic, so that $\eta-du=\pi^*A$
with $dA=2\omega_Z$ by Lemma~\ref{lem:regular}(1),(2). If $Z$ were compact,
then $\int_Z\omega_Z^n=\frac12\int_Zd\big(A\wedge\omega_Z^{n-1}\big)=0$,
which is absurd. Moreover $\operatorname{vol}_g(M)=\infty$, since the fibers of
the Riemannian submersion $\pi$ are geodesic lines. \emph{The torus case:
proof of (1).} Let $H$ be the closure of the Reeb flow, a compact torus, let 
$Q=P_x=H\cdot x$, a compact embedded submanifold, and put $\rho=d_g(Q,\cdot)$%
, so that $\mathcal{T}(x,r)=\{\rho<r\}$ and $V_x(r)=\operatorname{vol}_g\{\rho<r\}$%
. Since $H$ acts by isometries preserving $Q$, $\rho$ is $H$-invariant, in
particular basic. Let $\nu^1Q$ be the unit normal bundle of $Q$ with its
Riemannian measure $\sigma$, let $E(r,v)=\exp(rv)$, and let $%
c(v)\in(0,\infty]$ be the cut distance of $Q$ along the geodesic $r\mapsto
E(r,v)$. By the standard properties of the normal exponential map of a
compact submanifold \cite{Gray,HK78}: $E$ maps $\{(r,v):0<r<c(v)\}$
diffeomorphically onto $M\setminus(Q\cup\operatorname{Cut}(Q))$; the set $Q\cup\operatorname{%
Cut}(Q)$ has measure zero; $\rho$ is smooth on its complement, with $%
\rho(E(r,v))=r$ and $\nabla\rho(E(r,v))=\partial_rE(r,v)$; and $E^*d\operatorname{%
vol}_g=J(r,v)\,dr\,d\sigma(v)$ with $J>0$ and $\partial_r\log
J=(\Delta_g\rho)\circ E$. The geodesics $\gamma(r)=E(r,v)$ are horizontal: $%
g(\dot\gamma,\xi)$ is constant because $\xi$ is a Killing field, and $v\perp
T_qQ\ni\xi(q)$. Fix $v$ and put $\vartheta(r)=\Delta_g\rho(\gamma(r))$ for $%
0<r<c(v)$. As $\rho$ is basic, $\operatorname{Hess}_g\rho(\xi,\xi)=\xi(\xi\rho)-(%
\nabla_\xi\xi)\rho=0$, and $\operatorname{Hess}_g\rho=\operatorname{Hess}^T\rho$ on $%
D\times D$ (Subsection~\ref{subsec:riccimono}); hence $\vartheta=\operatorname{tr}%
\operatorname{Hess}^T\rho$. Since $|\nabla^T\rho|=|\nabla\rho|=1$, we have $%
\operatorname{Hess}^T\rho(\nabla^T\rho,\cdot)=\frac12d|\nabla^T\rho|^2=0$, so $%
\vartheta$ is the trace of the restriction $S$ of $\operatorname{Hess}^T\rho$ to
the $(2n-1)$-dimensional space $D\cap(\nabla\rho)^\perp$, and $|\operatorname{Hess}%
^T\rho|^2=|S|^2\ge \vartheta^2/(2n-1)$. On a foliated chart around $%
\gamma(r) $, $\rho$ is the pull-back of a function $\rho_V$ with $%
|\nabla\rho_V|=1$, and $\gamma$ projects to an integral curve of $%
\nabla\rho_V$. The Bochner formula for $\rho_V$ and $\mathrm{Ric}^{T}\ge0$
give, along $\gamma$, 
\begin{equation*}
0=\tfrac12\Delta_{B}|\nabla^T\rho|^2=|\operatorname{Hess}^T\rho|^2+\big\langle%
\nabla^T\rho,\nabla^T\Delta_{B}\rho\big\rangle +\mathrm{Ric}%
^{T}(\nabla^T\rho,\nabla^T\rho)\ \ge\ \frac{\vartheta^2}{2n-1}%
+\vartheta^{\prime },
\end{equation*}
where $\Delta_{B}$ is the basic Laplacian. Thus $\vartheta^{\prime}\leq
-\vartheta^{2}/(2n-1)$ on $(0,c(v))$; in particular $\vartheta$ is
nonincreasing. We claim that $\vartheta(r)\le(2n-1)/r$. This is clear if $%
\vartheta(r)\le0$. If $\vartheta(r)>0$, then $\vartheta>0$ on $(0,r]$ and $%
(1/\vartheta)^{\prime }\ge1/(2n-1)$ there, so that $1/\vartheta(r)\ge1/%
\vartheta(a)+(r-a)/(2n-1)>(r-a)/(2n-1)$ for $0<a<r$, and $a\downarrow0$
gives the claim; no information on the behavior of $\vartheta$ as $%
r\downarrow0$ is needed. Consequently $\partial_r\log J\le(2n-1)/r$, i.e., $%
r\mapsto r^{1-2n}J(r,v)$ is nonincreasing on $(0,c(v))$. Put $\bar
J(r,v)=J(r,v)$ for $r<c(v)$ and $\bar J(r,v)=0$ for $r\ge c(v)$. Then $%
r^{1-2n}\bar J(r,v)$ is nonincreasing on $(0,\infty)$, and 
\begin{equation*}
\frac{V_x(r)}{r^{2n}}=\frac1{r^{2n}}\int_{\nu^1Q}\int_0^r\bar
J(t,v)\,dt\,d\sigma(v) =\int_{\nu^1Q}\int_0^1\frac{\bar J(ru,v)}{(ru)^{2n-1}}%
\,u^{2n-1}\,du\,d\sigma(v)
\end{equation*}
is nonincreasing in $r$. \emph{Proof of (2).} By (1) the limit exists, and $%
\nu_T\le r^{-2n}V_x(r)<\infty$ for every $r>0$. Let $x,y\in M$ and $%
\delta=d_g(x,y)$. For $h\in H$, $d_g(hx,P_y)=d_g(x,P_y)\le\delta$, since $h$
is an isometry preserving $P_y$; so the triangle inequality gives $\mathcal{T%
}(x,r)\subset\mathcal{T}(y,r+\delta)$, and $V_x(r)\le V_y(r+\delta)$.
Dividing by $r^{2n}$ and letting $r\to\infty$ shows that the limit for $x$
is at most the limit for $y$; by symmetry they agree. The last assertion
follows from (1). \emph{Proof of (3).} Let $P=P_x$ and $\rho_P=d_g(P,\cdot)$%
, which is continuous, $H$-invariant and unbounded on the connected,
complete, noncompact manifold $M$. Choose $y$ with $\rho_P(y)=r+1$, and put $%
Q=P_y$ and $\rho_Q=d_g(Q,\cdot)$. For $h\in H$ we have $%
d_g(hy,P)=d_g(y,P)=r+1$ and $d_g(hx,Q)=d_g(x,Q)=d_g(y,P)=r+1$, so that $%
\rho_P=r+1$ on $Q$ and $\rho_Q=r+1$ on $P$. The triangle inequality gives $%
\{\rho_P<1\}\subset\{r<\rho_Q<r+2\}$ and $\{\rho_Q<r+2\}\subset\{\rho_P<2r+3%
\}$. By (1) for $y$ and Bernoulli's inequality, $V_y(r)\ge\big(1-\frac2{r+2}%
\big)^{2n}V_y(r+2)\ge\big(1-\frac{4n}r\big)V_y(r+2)$, and hence 
\begin{equation*}
V_x(1)\ \le\ V_y(r+2)-V_y(r)\ \le\ \frac{4n}{r}\,V_y(r+2)\ \le\ \frac{4n}{r}%
\,V_x(2r+3).
\end{equation*}
Finally $\operatorname{vol}_g(M)\ge V_x(r)\to\infty$.
\end{proof}

\begin{remark}[On Lemma~\protect\ref{lem:volcomp}]
\label{rem:volcomp} (a) By Lemma~\ref{lem:boundedcurv}, Lemma~\ref%
{lem:volcomp} applies to every Sasakian manifold with $B^{T}\ge0$, in
particular to all solitons considered in this paper. Parts (1) and (3) are
the transverse counterparts of the Bishop--Gromov inequality and of the
linear volume growth theorem of Calabi and Yau \cite{Cal75,Yau76}; the
exponent $2n$ is the real transverse dimension, as in \eqref{eq:noncollapsed}.
For instance $\nu_{T}=\omega_{2n}$ for $\mathbb{H}_{n}$, and $%
\nu_{T}=\ell_{0}\omega_{2n}$ for the quotients
$M_{A_{0},\ell_{0}}=\mathbb{H}_{n}/\langle\sigma_{A_{0},\ell_{0}}\rangle$ of
Example~\ref{thm:unboundedcounter}, whatever the order of $A_{0}$: there $\mu(\mathcal{T}%
(x,r))=\ell _{0}\operatorname{vol}(G\cdot B(z,r))$ with $G=\overline{\{A_{0}^{j}\}}%
\subset U(n)$, and $B(z,r)\subset G\cdot B(z,r)\subset B(z,r+2|z|)$.

(b) If $\mathrm{Ric}^{T}\ge0$, part (1) of the lemma shows that a bound $\mu(%
\mathcal{T}(x,r))\ge\kappa r^{2n}$ at one radius $r$ implies the same bound
at every smaller radius, without any curvature condition there, and that
condition \textup{(LNC)} of Definition~\ref{def:weaknc} does not depend on
the radius $r_{1}$. It does not produce \textup{(LNC)} from \textup{(WSN)}.
Condition \textup{(WSN)} gives a lower bound at a point only below an
admissible radius $r\ge s_{*}$, and along the coordinate axes used in the
proof of Theorem~\ref{thm:satKRS} the curvature does not decay (Proposition~%
\ref{prop:nondecay}); if $s_{*}$ is large, there is no admissible radius $%
r\ge s_{*}$ at the points used in Proposition~\ref{prop:axislimit}.

(c) The ratio $r^{-2n}\mu (\mathcal{T}(x,r))$ need not be bounded as $%
r\downarrow 0$: if $\dim P_{x}=d\geq 2$, it is of order $r^{1-d}$ (Remark~%
\ref{rem:defvol}(5)).
\end{remark}

\subsection{Gradient Steady Sasaki--Ricci Solitons}

We use the transverse K\"ahler--Ricci flow
\begin{equation}
\frac{\partial }{\partial t}g^{T}(t)=-2\,\mathrm{Ric}^{T}\big(g^{T}(t)\big),
\label{eq:srf}
\end{equation}%
on a fixed Reeb foliation and with fixed transverse holomorphic structure.
This is the normalization \cite[(\Iref{eq:marked-flow}{1.3})]{CLQ1}; it
differs from the unnormalized Sasaki--Ricci flow
$\partial _{s}g^{T}=-\mathrm{Ric}^{T}(g^{T})$ of \cite{SWZ} (see also
\cite{He13,Co13}) by the time change $s=2t$
\cite[Remark~\Iref{rem:flow-normal}{1.2}]{CLQ1}. We regard \eqref{eq:srf} as an evolution equation for basic transverse
metrics. It is not, in general, a flow of Sasakian structures with the same
Reeb vector field: if $\eta (t)=\eta +\beta (t)$ with $\beta (t)$ basic,
then $[d\eta (t)]_{B}=[d\eta ]_{B}$, whereas the unnormalized flow changes
that class when the basic first Chern class $c_{1}^{B}\in H_{B}^{2}(\mathcal{F}_{\xi})$ of the Reeb foliation \cite{EK90,FOW09} is nonzero. For steady
solitons, pull-back by the soliton diffeomorphisms does give Sasakian
structures with the same $\xi $. In the regular and proper cases %
\eqref{eq:srf} descends to $\partial _{t}g_{Z}=-2\mathrm{Ric}(g_{Z})$.

\begin{definition}
\label{def:soliton} A \emph{gradient steady Sasaki--Ricci soliton} $%
(M,\xi,\eta,\Phi,g,f)$ is a Sasakian manifold with a smooth basic
function $f$ such that 
\begin{equation}
\mathrm{Ric}^{T}+\operatorname{Hess}^{T}f=0.  \label{eq:soliton}
\end{equation}%
Since $\mathrm{Ric}^{T}$ is $\Phi $-invariant, so is $\operatorname{Hess}^{T}f$,
i.e., $\nabla ^{T}f$ is transversely holomorphic. In the regular and proper
cases $(Z,g_{Z},f_{Z})$ is a gradient steady K\"ahler--Ricci soliton.
\end{definition}

\begin{lemma}[The soliton flow]
\label{lem:solflow} Let $(M,\xi,\eta,\Phi,g,f)$ be a complete gradient
steady Sasaki--Ricci soliton with $B^{T}\ge0$, of arbitrary Reeb type, and
let $V=\nabla f$ be the gradient with respect to $g$. Then $V$ is
horizontal, $[\xi,V]=0$ and $|V|^{2}=|\nabla^{T}f|^{2}\le C_{0}$ (Lemmas~\ref%
{lem:boundedcurv} and~\ref{lem:cons}), so $V$ is complete. Its flow $%
\phi_{t} $, $t\in\mathbb{R}$, commutes with the Reeb flow and preserves the
transverse holomorphic structure, and $g^{T}(t):=\phi_{t}^{*}g^{T}$ solves %
\eqref{eq:srf} for all $t\in\mathbb{R}$. In the regular and proper cases $V$
is the horizontal lift of $\nabla f_{Z}$, $\phi_{t}$ covers the flow $\chi
_{t}$ of $\nabla f_{Z}$, and $g^{T}(t)=\pi^{*}(\chi_{t}^{*}g_{Z})$.
\end{lemma}

\begin{proof}
$g(V,\xi )=\xi f=0$, and $[\xi ,V]=\nabla (\xi f)=0$ because $\xi $ is
Killing. The field $V$ is complete because it is bounded on the complete manifold $M$.
By \eqref{eq:soliton}, $\operatorname{Hess}^{T}f$ is $\Phi $-invariant, so on
every foliated chart $V$ projects to a real holomorphic vector field, and on
the normal bundle $\partial _{t}\phi _{t}^{\ast }g^{T}=\phi _{t}^{\ast }%
\mathcal{L}_{V}g^{T}=2\phi _{t}^{\ast }\operatorname{Hess}^{T}f=-2\mathrm{Ric}%
^{T}(\phi _{t}^{\ast }g^{T})$. In the regular and proper cases the same
computation holds on $Z$.
\end{proof}

\subsection{Evolution of Curvature}

Under \eqref{eq:srf} the transverse scalar curvature evolves by 
\begin{equation}  \label{eq:evolR}
\frac{\partial}{\partial t}R^{T}=\Delta_{B}R^{T}+2|\mathrm{Ric}^{T}|^{2} .
\end{equation}

\begin{lemma}[Monotonicity]
\label{lem:mono} In the situation of Lemma~\ref{lem:solflow}, put $%
R^{T}(x,t):=R_{g^{T}(t)}^{T}(x)$, so that $R^{T}(x,t)=R^{T}(\phi _{t}(x))$.
Then 
\begin{equation*}
\frac{\partial }{\partial t}R^{T}(x,t)=2\mathrm{Ric}^{T}(\nabla ^{T}f,\nabla
^{T}f)\big(\phi _{t}(x)\big)\geq 0
\end{equation*}%
if $\mathrm{Ric}^{T}\geq 0$. In particular $t\mapsto R^{T}(\phi _{t}(x))$ is
nondecreasing when $B^{T}\geq 0$.
\end{lemma}

\begin{proof}
Differentiate $R^T\circ\phi_t$ along $\nabla f$ and use
$\nabla^TR^T=2\mathrm{Ric}^T(\nabla^Tf,\cdot)$ from
Lemma~\ref{lem:cons} to obtain the identity. Nonnegativity follows from
$\mathrm{Ric}^T\geq0$.
\end{proof}

For eternal solutions of the K\"ahler--Ricci flow with bounded nonnegative
bisectional curvature, the same scalar monotonicity follows from the
ancient trace Harnack inequality \cite[Corollary~2.4]{Cao97}, by setting its
vector-field argument equal to zero; see also \cite{Cao92}. This is not
used below.

\begin{lemma}
\label{lem:boundedcurv} If $B^{T}\geq 0$, then 
\begin{equation*}
0\leq \mathrm{Ric}^{T}\leq R^{T}g^{T},\qquad |\mathrm{Rm}^{T}|\leq c(n)R^{T}.
\end{equation*}
\end{lemma}

\begin{proof}
For a real $J^{T}$-adapted orthonormal frame $\{e_{a},J^{T}e_{a}\}_{a=1}^{n}$
and a real vector $X$, 
\begin{equation*}
\mathrm{Ric}^{T}(X,X)=\sum_{a=1}^{n}B^{T}(X,e_{a})\geq 0.
\end{equation*}%
Since $\mathrm{Ric}^{T}\geq0$, its largest eigenvalue, and hence its
operator norm, is at most its trace $R^T$.
For a unit vector $Y$ choose $e_{1}=Y$. Then $0\leq B^{T}(X,Y)\leq \mathrm{%
Ric}^{T}(X,X)\leq R^{T}|X|^{2}$. In particular the holomorphic sectional
curvature $H(X)=B^{T}(X,X)$ satisfies $0\leq H(X)\leq R^{T}|X|^{4}$. A K\"a%
hler curvature tensor is determined by its holomorphic sectional curvature
through an explicit polarization identity \cite[Chapter~IX, Proposition~7.1]{KN}%
; applying that identity to the bound on $H$ controls the full transverse
curvature tensor by $c(n)R^{T}$.
\end{proof}

\begin{lemma}[{Local soliton identities; cf.~\protect\cite[Theorem~2.7]{CTZ}}]

\label{lem:cons} For a gradient steady Sasaki--Ricci soliton, 
\begin{gather}
R^{T}=-\Delta_{B}f,\qquad \nabla ^{T}R^{T}=2\mathrm{Ric}^{T}(\nabla
^{T}f,\cdot ),  \notag \\
R^{T}+|\nabla ^{T}f|^{2}\equiv C_{0}\quad \text{for a constant }C_{0},
\label{eq:cons} \\
L_{f}R^{T}:=\Delta_{B}R^{T}-\langle \nabla ^{T}f,\nabla ^{T}R^{T}\rangle
=-2|\mathrm{Ric}^{T}|^{2}.  \label{eq:LfR}
\end{gather}
\end{lemma}

\begin{proof}
All computations can be made in a transverse K\"ahler chart, where the
soliton equation is $\mathrm{Ric}+\operatorname{Hess}f=0$; a global leaf space is
not needed. Taking its trace gives $\Delta f=-R$. Its divergence, the
contracted Bianchi identity, and the commutation formula for the Hessian
give 
\begin{equation*}
0=\tfrac12\,dR+d\Delta f+\mathrm{Ric}(\nabla f,\cdot), \qquad dR=2\mathrm{Ric%
}(\nabla f,\cdot).
\end{equation*}
Consequently 
\begin{equation*}
d\bigl(R+|\nabla f|^2\bigr) =2\mathrm{Ric}(\nabla f,\cdot) +2\operatorname{Hess}%
f(\nabla f,\cdot)=0.
\end{equation*}
Taking the divergence of $dR=2\mathrm{Ric}(\nabla f,\cdot)$ gives 
\begin{equation*}
\Delta R =\langle\nabla R,\nabla f\rangle +2\langle\mathrm{Ric},\operatorname{Hess}%
f\rangle =\langle\nabla R,\nabla f\rangle-2|\mathrm{Ric}|^2.
\end{equation*}
These identities agree on overlapping transverse charts. Moreover, $%
R^T+|\nabla^Tf|^2$ is basic, so its differential vanishes also in the Reeb
direction. Since $M$ is connected, it is a single global constant.
\end{proof}

\begin{lemma}
\label{lem:equil} Let $(M,\xi,\eta,\Phi,g,f)$ be a complete regular or
proper gradient steady Sasaki--Ricci soliton with $\mathrm{Ric}^{T}>0$, and
assume that $R^{T}$ attains its supremum. Then the critical set of $f$ is a
single leaf $L_{o}=\pi ^{-1}(o)$, $R^{T}$ attains its maximum exactly on $%
L_{o}$, $C_{0}=\max R^{T}$, and $f_{Z}(z)\leq f_{Z}(o)-\delta \,(d(z,o)-1)$
for $d(z,o)\geq 1$, where $\delta >0$ is the minimum of the smallest
eigenvalue of $\mathrm{Ric}_{g_{Z}}$ on $\overline{B_{1}(o)}$.
\end{lemma}

\begin{proof}
At a maximum point of $R^{T},$ we have $0=\nabla ^{T}R^{T}=2\mathrm{Ric}%
^{T}(\nabla ^{T}f)$. Hence $\nabla ^{T}f=0$ there. On $Z$, $\operatorname{Hess}%
f_{Z}=-\mathrm{Ric}<0$, so $f_{Z}$ is strictly concave and has at most one
critical point $o$, its global maximum. By \eqref{eq:cons}, $R^{T}$ is
maximal exactly where $\nabla ^{T}f=0$. Along a unit-speed geodesic $\gamma $
from $o$, $(f_{Z}\circ \gamma )^{\prime \prime }=-\mathrm{Ric}(\dot{\gamma},%
\dot{\gamma})$, so $(f_{Z}\circ \gamma )^{\prime }(s)\leq -\delta $ for $%
s\geq 1$.
\end{proof}

Attainment of the maximum of $R^{T}$ is an assumption in the preceding
lemma. Under $B^{T}\geq 0$ and $\mathrm{Ric}^{T}>0$, Theorem~\ref%
{thm:equilexist} below proves attainment for every Reeb type. For steady K%
\"ahler--Ricci solitons with nonnegative bisectional curvature and
positive Ricci curvature, the existence of an equilibrium point was
established in \cite[Theorem~1.2]{DZ15}; compare the maximum-attainment hypotheses in 
\cite{ChT} and \cite[Section~4]{Bry}. In $M$ the critical set of a basic
function is a union of leaves, and a leaf on which $\nabla ^{T}f$ vanishes
is called an \emph{equilibrium leaf}.

\begin{corollary}
\label{cor:hopf} For a complete gradient steady Sasaki--Ricci soliton with $%
B^{T}\geq 0$, of arbitrary Reeb type, either $R^{T}\equiv 0$ or $R^{T}>0$
everywhere.
\end{corollary}

\begin{proof}
By Lemma~\ref{lem:boundedcurv}, $R^{T}\geq 0$. On a foliated chart, $R^{T}$
is the pull-back of a smooth function $u$ on the local K\"ahler quotient
with $L_{f}u=-2|\mathrm{Ric}|^{2}\leq 0$ by \eqref{eq:LfR}. Hopf's strong
maximum principle \cite[Theorem~3.5]{GT}, applied to the nonnegative
supersolution $u$ of the elliptic operator $L_{f}$, shows that the closed set
$\{R^{T}=0\}$ is open. Since $M$ is connected, the assertion follows.
\end{proof}

\begin{lemma}
\label{lem:flat} If $B^{T}\geq 0$ and $R^{T}\equiv 0$, then $\mathrm{Rm}%
^{T}\equiv 0$ and $\operatorname{Hess}^{T}f\equiv 0$.
\end{lemma}

\begin{proof}
$\mathrm{Ric}^{T}\geq 0$ has trace $R^{T}=0$, so $\mathrm{Ric}^{T}=0$. Then
every bisectional curvature vanishes by the proof of Lemma~\ref%
{lem:boundedcurv}. Hence $\mathrm{Rm}^{T}=0$, and $\operatorname{Hess}^{T}f=-%
\mathrm{Ric}^{T}=0$ by \eqref{eq:soliton}.
\end{proof}

\section{Existence of Equilibrium Leaves and Development}

\label{sec:equilibrium}

\subsection{Ricci Monotonicity and Existence of Equilibrium Leaves}

\label{subsec:riccimono}

Under $B^T\geq0$, we prove in this subsection that positive transverse
Ricci curvature forces an equilibrium leaf, for every Reeb type and without any noncollapsing
assumption (Theorem~\ref{thm:equilexist}). The argument is local in the
transverse direction. A pointwise identity for the transverse covariant
derivative of $\mathrm{Ric}^{T}$ along $\nabla f$ (Lemma~\ref{lem:riccimono}%
) shows that the smallest eigenvalue of $\mathrm{Ric}^{T}$ does not decrease
along forward trajectories of $\nabla f$. The conservation law then forces
these trajectories to have finite length, and the completeness of the total
space $(M,g)$ provides their limit points. No leaf space and no transverse
development are used. For complete steady K\"ahler--Ricci solitons with
nonnegative bisectional curvature and positive Ricci curvature, the
existence of an equilibrium point is established in
\cite[Theorem~1.2]{DZ15} and used in \cite%
{DZ20}; the transverse proof below is included in full.

On a K\"ahler manifold $(V,h,J)$ we put $R(X,Y)=\nabla _{X}\nabla
_{Y}-\nabla _{Y}\nabla _{X}-\nabla _{\lbrack X,Y]}$ and $\mathrm{Rm}%
(X,Y,Z,W)=h(R(X,Y)Z,W)$, so that 
\begin{equation*}
K(X,Y):=\mathrm{Rm}(X,Y,Y,X)
\end{equation*}%
is the sectional curvature of the plane spanned by orthonormal vectors $X$, $%
Y$. For arbitrary vectors, $K(X,Y)$ denotes this unnormalized four-tensor
expression, rather than division by the squared area of the spanned
parallelogram. For real tangent vectors $X$, $Y$ we write 
\begin{equation}
B(X,Y):=K(X,Y)+K(X,JY)=\mathrm{Rm}(X,JX,JY,Y).  \label{eq:bisec}
\end{equation}%
The second equality follows from the first Bianchi identity and the $J$%
-invariance of $\mathrm{Rm}$ in each pair of arguments: 
\begin{align*}
\mathrm{Rm}(X,JX,JY,Y)& =-\mathrm{Rm}(JX,JY,X,Y)-\mathrm{Rm}(JY,X,JX,Y) \\
& =\mathrm{Rm}(X,Y,Y,X)+\mathrm{Rm}(X,JY,JY,X).
\end{align*}%
For unit vectors $X$, $Y$, $B(X,Y)$ is the holomorphic bisectional curvature
of the complex lines spanned by $X$ and $Y$; thus nonnegative bisectional
curvature means $B\geq 0$, and $B>0$ for the Fubini--Study metric. On a
Sasakian manifold, $B^{T}(X,Y)$ and $K^{T}(X,Y)$, $X,Y\in D$, denote the
same expressions for the transverse curvature, computed on local K\"ahler
quotients.

In this subsection we use the transverse Levi-Civita connection only in
horizontal directions,
where it is given by $\nabla _{X}^{T}Y=\pi _{D}(\nabla _{X}Y)$ for $X\in D$
and sections $Y$ of $D$, $\pi _{D}$ being the orthogonal projection onto $D$ 
\cite{BG}; it is a metric connection for $g^{T}$. Let $\pi _{U}\colon
U\rightarrow V$ be a foliated chart, that is, a Riemannian submersion of an
open set $U\subset M$ with connected fibers, which are the plaques of the
Reeb foliation, onto a K\"ahler manifold $(V,h,J)$ with $g^{T}=\pi
_{U}^{\ast }h$ on $D$ and $d\pi _{U}\circ J^{T}=J\circ d\pi _{U}$. If $S=\pi
_{U}^{\ast }S_{V}$ is a basic tensor on $D$, then for $x\in U$ and $X\in
D_{x}$ 
\begin{equation}
\big(\nabla _{X}^{T}S\big)_{x}=\big(\pi _{U}^{\ast }\nabla _{d\pi
_{U}(X)}^{h}S_{V}\big)_{x}.  \label{eq:transcov}
\end{equation}%
Indeed, if $Y$ and $Z$ are the horizontal lifts of vector fields $\bar{Y}$
and $\bar{Z}$ on $V$, then $\pi _{D}(\nabla _{Y}Z)$ is the horizontal lift
of $\nabla _{\bar{Y}}^{h}\bar{Z}$ \cite{ON}, and both sides of %
\eqref{eq:transcov} are tensorial in $X$. Along a smooth curve $c$ in $M$
with horizontal velocity, $\nabla ^{T}$ induces the covariant derivative $%
\frac{D^{T}}{dt}Y=\pi _{D}(\nabla _{\dot{c}}Y)$ of sections $Y(t)\in
D_{c(t)} $, and the corresponding parallel transport $D_{c(s)}\rightarrow
D_{c(t)}$ is a linear isometry for $g^{T}$. If $S$ is a section of $\mathrm{%
Sym}^{2}D^{\ast }$ and $Y(t)$ is $\nabla ^{T}$-parallel along $c$, then 
\begin{equation}
\frac{d}{dt}\,S\big(Y(t),Y(t)\big)=\big(\nabla _{\dot{c}(t)}^{T}S\big)\big(%
Y(t),Y(t)\big).  \label{eq:paralleldiff}
\end{equation}%
Finally, the ambient and transverse Hessians of a basic function agree on
horizontal vectors: 
\begin{equation*}
\operatorname{Hess}_{g}u(X,X)=\operatorname{Hess}^{T}u(X,X),\qquad X\in D.
\end{equation*}
Indeed, $\nabla_XY-\nabla_X^TY$ is vertical for horizontal $X,Y$, and $%
du(\xi)=0$.

We now prove the transverse Ricci monotonicity.

\begin{lemma}
\label{lem:riccimono}

\begin{enumerate}
\item Let $(V,h,J)$ be a K\"ahler manifold, not necessarily complete, and
let $u$ be a smooth real function whose Hessian is $J$-invariant, i.e.,
whose gradient is a real holomorphic vector field. Then for every tangent
vector $X$ 
\begin{equation}
\big(\nabla _{\nabla u}\operatorname{Hess}u\big)(X,X)=-B(X,\nabla u)=-K(X,\nabla
u)-K(X,J\nabla u).  \label{eq:hessmono}
\end{equation}

\item Let $(M,\xi,\eta,\Phi,g,f)$ be a gradient steady Sasaki--Ricci
soliton, of arbitrary Reeb type and not necessarily complete. Then for every 
$x\in M$ and every $X\in D_{x}$ 
\begin{equation}
\big(\nabla _{\nabla f}^{T}\mathrm{Ric}^{T}\big)(X,X)=B^{T}(X,\nabla
^{T}f)=K^{T}(X,\nabla ^{T}f)+K^{T}(X,J^{T}\nabla ^{T}f).
\label{eq:riccimono}
\end{equation}%
In particular, if $B^{T}\geq 0$, then $\nabla _{\nabla f}^{T}\mathrm{Ric}%
^{T} $ is positive semidefinite on $D$.
\end{enumerate}
\end{lemma}

\begin{proof}
(1) Let $A$ be the endomorphism $A(Y)=\nabla _{Y}\nabla u$, so that $\operatorname{%
Hess}u(Y,Z)=h(AY,Z)$ and $A$ is symmetric. The $J$-invariance $\operatorname{Hess}%
u(JY,JZ)=\operatorname{Hess}u(Y,Z)$ means $-JAJ=A$, that is, $AJ=JA$. Since $%
\nabla J=0$ and $\nabla h=0$, every covariant derivative $\nabla _{Y}A$ is
again symmetric and commutes with $J$. Put 
\begin{equation*}
T(Y,Z,W)=h\big((\nabla _{Y}A)Z,W\big)=\big(\nabla _{Y}\operatorname{Hess}u\big)%
(Z,W).
\end{equation*}%
Then 
\begin{equation}
T(Y,Z,W)=T(Y,W,Z),\qquad T(Y,JZ,JW)=T(Y,Z,W),  \label{eq:Tsym}
\end{equation}%
and consequently $T(Y,Z,JZ)=T(Y,JZ,J^{2}Z)=-T(Y,JZ,Z)=-T(Y,Z,JZ)$, that is, 
\begin{equation}
T(Y,Z,JZ)=0.  \label{eq:Tzero}
\end{equation}%
Moreover $(\nabla _{Y}A)Z-(\nabla _{Z}A)Y=\nabla _{Y}\nabla _{Z}\nabla
u-\nabla _{Z}\nabla _{Y}\nabla u-\nabla _{\lbrack Y,Z]}\nabla u=R(Y,Z)\nabla
u$, which gives the Ricci identity 
\begin{equation}
T(Y,Z,W)-T(Z,Y,W)=\mathrm{Rm}(Y,Z,\nabla u,W).  \label{eq:Tricci}
\end{equation}%
Fix $X$ and write $\nu =\nabla u$. Applying \eqref{eq:Tricci}, then %
\eqref{eq:Tsym}, then \eqref{eq:Tricci} once more, and finally %
\eqref{eq:Tzero}, we obtain 
\begin{align*}
T(\nu ,X,X)& =T(X,\nu ,X)+\mathrm{Rm}(\nu ,X,\nu ,X) \\
& =T(X,J\nu ,JX)+\mathrm{Rm}(\nu ,X,\nu ,X) \\
& =T(J\nu ,X,JX)+\mathrm{Rm}(X,J\nu ,\nu ,JX)+\mathrm{Rm}(\nu ,X,\nu ,X) \\
& =\mathrm{Rm}(X,J\nu ,\nu ,JX)+\mathrm{Rm}(\nu ,X,\nu ,X).
\end{align*}%
Here $\mathrm{Rm}(\nu ,X,\nu ,X)=-K(X,\nu )$, and $\mathrm{Rm}(X,J\nu ,\nu
,JX)=\mathrm{Rm}(X,J\nu ,J\nu ,J^{2}X)=-K(X,J\nu )$ by the $J$-invariance of 
$\mathrm{Rm}$ in its last two arguments. Hence $T(\nu ,X,X)=-K(X,\nu
)-K(X,J\nu )=-B(X,\nu )$, which is \eqref{eq:hessmono}.

(2) Let $x\in M$ and let $\pi _{U}\colon U\rightarrow V$ be a foliated chart
around $x$. On $U$ we have $f=u\circ \pi _{U}$ for a function $u$ on $V$, $%
\mathrm{Ric}^{T}=\pi _{U}^{\ast }\mathrm{Ric}_{h}$ and $\operatorname{Hess}%
^{T}f=\pi _{U}^{\ast }\operatorname{Hess}_{h}u$, so \eqref{eq:soliton} says that $%
\operatorname{Hess}_{h}u=-\mathrm{Ric}_{h}$, which is $J$-invariant. Since $f$ is
basic, $\nabla f$ is horizontal and is the horizontal lift of $\nabla ^{h}u$%
. By \eqref{eq:transcov} and (1), with $\bar{X}=d\pi _{U}(X)$, 
\begin{equation*}
\big(\nabla _{\nabla f}^{T}\mathrm{Ric}^{T}\big)(X,X)=-\big(\nabla _{\nabla
^{h}u}^{h}\operatorname{Hess}_{h}u\big)(\bar{X},\bar{X})=B_{h}(\bar{X},\nabla
^{h}u)=B^{T}(X,\nabla ^{T}f).
\end{equation*}%
The last assertion is immediate.
\end{proof}

\begin{remark}
\label{rem:riccimono}

\begin{enumerate}
\item Taking the trace of \eqref{eq:riccimono} over an orthonormal basis $%
e_{1},\dots ,e_{2n}$ of $D$ gives 
\begin{equation*}
\langle \nabla ^{T}R^{T},\nabla ^{T}f\rangle =\sum_{i}B^{T}(e_{i},\nabla
^{T}f)=2\mathrm{Ric}^{T}(\nabla ^{T}f,\nabla ^{T}f),
\end{equation*}%
since $\sum_{i}K^{T}(e_{i},Y)=\mathrm{Ric}^{T}(Y,Y)$ and $\mathrm{Ric}%
^{T}(J^{T}Y,J^{T}Y)=\mathrm{Ric}^{T}(Y,Y)$. Thus Lemma~\ref{lem:riccimono}
refines the monotonicity of $R^{T}$ along the soliton flow to a monotonicity
of the whole transverse Ricci tensor.

\item In complex notation, \eqref{eq:hessmono} is the familiar identity $%
\nabla _{k}u_{i\bar{j}}=-R_{i\bar{j}k\bar{l}}\,u^{\bar{l}}$ for a real
holomorphy potential $u$, where $u^{\bar{l}}=h^{\bar{l}m}\partial _{m}u$ and 
$R_{i\bar{j}k\bar{l}}=\mathrm{Rm}(\partial _{i},\partial _{\bar{j}},\partial
_{k},\partial _{\bar{l}})$, so that $B\geq 0$ means $R_{i\bar{\imath}k\bar{k}%
}\geq 0$. For the soliton potential it reads $\nabla _{k}\mathrm{Ric}_{i\bar{%
j}}^{T}=\mathrm{Rm}_{i\bar{j}k\bar{l}}^{T}\,f^{\bar{l}}$.

\item In the companion paper \cite{CTZ} the same identity is written for
$F=-f$ and $V=\nabla^{T}F$ as $(\nabla_{V}^{T}\mathrm{Ric}^{T})(U,\bar U)=-2\,
\mathrm{Rm}^{T}(U,\bar U,W,\bar W)$, with $U=\frac12(X-\sqrt{-1}J^{T}X)$
and $W=\frac12(V-\sqrt{-1}J^{T}V)$. The two forms agree: $\mathrm{Ric}^{T}%
(U,\bar U)=\frac12\mathrm{Ric}^{T}(X,X)$ and $\mathrm{Rm}^{T}(U,\bar U,W,
\bar W)=\frac14B^{T}(X,V)$, so that identity reads $(\nabla_{V}^{T}\mathrm{%
Ric}^{T})(X,X)=-B^{T}(X,V)$, which is \eqref{eq:riccimono} after
$V=-\nabla^{T}f$, since $B^{T}(X,\cdot)$ is quadratic.

\item On the cigar of Example~\ref{rem:examples}(2), with $f=-\log (1+r^{2})$%
, Gauss curvature $K=2/(1+r^{2})$ and $\nabla f=-2r\partial _{r}$, both
sides of \eqref{eq:riccimono} equal $8r^{2}(1+r^{2})^{-2}|X|^{2}$: the
curvature increases along the forward trajectories, which run into the tip.
\end{enumerate}
\end{remark}

We now show that positive transverse Ricci curvature forces an equilibrium
leaf.

\begin{theorem}
\label{thm:equilexist} Let $(M^{2n+1},\xi,\eta,\Phi,g,f)$ be a complete
gradient steady Sasaki--Ricci soliton with $B^{T}\geq 0$, of arbitrary Reeb
type, and let $\phi _{t}$ be its soliton flow (Lemma~\ref{lem:solflow}). For 
$x\in M$ let $\lambda (x)\geq 0$ be the smallest eigenvalue of $\mathrm{Ric}%
_{x}^{T}$ with respect to $g_{x}^{T}$.

\begin{enumerate}
\item For every $p\in M$ the function $t\mapsto \lambda (\phi _{t}(p))$ is
nondecreasing on $\mathbb{R}$.

\item Let $p\in M$ with $\lambda _{p}:=\lambda (p)>0$, and put $q(t)=\phi
_{t}(p)$. Then for all $t\geq 0$ 
\begin{equation*}
\mathrm{Ric}_{q(t)}^{T}\geq \lambda _{p}\,g^{T},\qquad |\nabla ^{T}f|\big(%
q(t)\big)\leq |\nabla ^{T}f(p)|\,e^{-\lambda _{p}t},
\end{equation*}%
and the curve $q|_{[0,\infty )}$ has length at most $|\nabla
^{T}f(p)|/\lambda _{p}$.

\item In the situation of (2), $q(t)$ converges, as $t\rightarrow \infty $,
to a point $q_{\infty }\in M$ with $\nabla ^{T}f(q_{\infty })=0$, and 
\begin{equation*}
d_{g}\big(q(t),q_{\infty }\big)\leq \frac{|\nabla ^{T}f(p)|}{\lambda _{p}}%
\,e^{-\lambda _{p}t}\quad (t\geq 0),\qquad d_{g}\big(p,\{\nabla ^{T}f=0\}%
\big)\leq \frac{|\nabla ^{T}f(p)|}{\lambda _{p}}.
\end{equation*}
\end{enumerate}

In particular, if $\mathrm{Ric}^{T}>0$, equivalently if $\mathrm{Ric}^{T}$
is positive definite at one point, then $f $ has an equilibrium leaf, every
forward trajectory of $\nabla f$ converges to a critical point of $f$, and $%
R^{T}$ attains its maximum $C_{0}$ exactly on the critical set of $f$.
\end{theorem}

\begin{proof}
By Lemma~\ref{lem:solflow}, $\nabla f$ is horizontal and complete, so $\phi
_{t}(p)$ is defined for all $t\in \mathbb{R}$ and its velocity $\nabla f$
lies in $D$. (1) Let $s<t$, put $c(\tau )=\phi _{\tau }(p)$, and let $%
P\colon D_{c(s)}\rightarrow D_{c(t)}$ be the $\nabla ^{T}$-parallel
transport along $c|_{[s,t]}$. For $Y\in D_{c(s)}$ let $Y(\tau )$ be its
parallel transport to $c(\tau )$. By \eqref{eq:paralleldiff} and Lemma~\ref%
{lem:riccimono}(2), 
\begin{equation*}
\frac{d}{d\tau }\mathrm{Ric}^{T}\big(Y(\tau ),Y(\tau )\big)=\big(\nabla
_{\nabla f}^{T}\mathrm{Ric}^{T}\big)\big(Y(\tau ),Y(\tau )\big)=B^{T}\big(%
Y(\tau ),\nabla ^{T}f\big)\geq 0.
\end{equation*}%
Hence $\mathrm{Ric}_{c(t)}^{T}(PY,PY)\geq \mathrm{Ric}_{c(s)}^{T}(Y,Y)\geq
\lambda (c(s))\,|Y|^{2}=\lambda (c(s))\,|PY|^{2}$. Since $P$ is a linear
isometry onto $D_{c(t)}$, this gives $\lambda (c(t))\geq \lambda (c(s))$.
(2) The first inequality follows from (1), since $\mathrm{Ric}%
_{q(t)}^{T}\geq \lambda (q(t))\,g^{T}\geq \lambda _{p}\,g^{T}$. Put $%
w(t)=|\nabla f|^{2}(q(t))=|\nabla ^{T}f|^{2}(q(t))$. Since $\dot{q}=\nabla f$
is horizontal and $f$ is basic, $\operatorname{Hess}_{g}f(\nabla f,\nabla f)=%
\operatorname{Hess}^{T}f(\nabla f,\nabla f)$, and \eqref{eq:soliton} gives 
\begin{equation*}
w^{\prime }(t)=2\operatorname{Hess}_{g}f(\nabla f,\nabla f)\big(q(t)\big)=-2%
\mathrm{Ric}^{T}(\nabla f,\nabla f)\big(q(t)\big)\leq -2\lambda _{p}\,w(t).
\end{equation*}%
Hence $w(t)\leq w(0)e^{-2\lambda _{p}t}$, that is, $|\dot{q}(t)|=\sqrt{w(t)}%
\leq |\nabla ^{T}f(p)|e^{-\lambda _{p}t}$, and integration gives the length
bound. (3) For $0\leq t_{1}<t_{2}$, 
\begin{equation*}
d_{g}\big(q(t_{1}),q(t_{2})\big)\leq \int_{t_{1}}^{t_{2}}|\dot{q}%
(t)|\,dt\leq \frac{|\nabla ^{T}f(p)|}{\lambda _{p}}\,e^{-\lambda _{p}t_{1}}.
\end{equation*}%
Thus $q(t)$ is Cauchy as $t\rightarrow \infty $, and since $(M,g)$ is
complete it converges to some $q_{\infty }\in M$. By continuity of $\nabla f$
and (2), $\nabla f(q_{\infty })=\lim_{t\rightarrow \infty }\nabla f(q(t))=0$%
. Letting $t_{2}\rightarrow \infty $ gives the first estimate, and $t=0$
gives the second. Finally, suppose that $\mathrm{Ric}^{T}$ is positive
definite at one point. By Lemma~\ref{lem:smp}, applied on foliated charts,
the rank of $\ker \mathrm{Ric}^{T}$ is locally constant, hence zero on the
connected manifold $M$. So $\lambda >0$ everywhere, and (3) applies to every 
$p\in M$. In particular the critical set of $f$ is nonempty. It is a union
of leaves, since $f$ is basic. By \eqref{eq:cons}, $R^{T}=C_{0}-|\nabla
^{T}f|^{2}\leq C_{0}$, with equality exactly on the critical set.
\end{proof}

\begin{remark}
\label{rem:equilexist}

\begin{enumerate}
\item For a complete gradient steady K\"ahler--Ricci soliton with
nonnegative bisectional curvature and positive Ricci curvature, the proof
applies verbatim, with $\nabla ^{T}$ replaced by the Levi-Civita connection;
this recovers the existence of an equilibrium point used in \cite{DZ20} and
proved in \cite[Theorem~1.2]{DZ15}.

\item For gradient \emph{shrinking} Sasaki--Ricci solitons of dimension
five, the corresponding role of positive transverse Ricci curvature is
played by compactness: by \cite[Proposition~\IIref{prop:pos-ricci}{6.2}]{CLQ2}, nonnegative
transverse holomorphic bisectional curvature and positive transverse Ricci curvature
force a complete shrinker to be compact, and by
\cite[Theorem~\IIref{thm:nonneg-op}{6.3}]{CLQ2} a
complete noncompact shrinker with nonnegative transverse holomorphic bisectional
curvature has a transverse Ricci kernel which splits off on the universal
cover. The steady counterparts are Theorem~\ref{thm:equilexist} and
Propositions~\ref{prop:heis} and~\ref{prop:globalsplit}.
\end{enumerate} 
\end{remark}

\subsection{Development at an Equilibrium Leaf}

\label{subsec:develop}

The following theorem globalizes the transverse structure at an equilibrium
leaf for every Reeb type. Compare the global quotient theorem for
positive-Ricci steady orbifold solitons with an equilibrium point and an
essentially compact singular set in \cite[Theorem~4.3]{De25}. The proof
below is intrinsic to the Sasakian total space and does not invoke that
orbifold theorem or impose a condition on an orbifold singular set.

\begin{theorem}
\label{thm:develop} Let $(M^{2n+1},\xi,\eta,\Phi,g,f)$ be a complete
gradient steady Sasaki--Ricci soliton with $B^{T}\geq 0$ and $\mathrm{Ric}%
^{T}>0$ such that $\nabla ^{T}f(o)=0$ for some $o\in M$. Let $\psi _{s}$ be
the Reeb flow, $\phi _{t}$ the flow of $\nabla f$, and $H$ the closure of $%
\{\psi _{s}\}$ (Lemma~\ref{lem:reeb}).

\begin{enumerate}
\item The critical set of $f$ is the Reeb orbit $\gamma _{0}$ through $o$.
It is periodic of length $\ell _{0}$ in the torus case and a properly
embedded line in the proper case. Moreover $f<f(o)$ off $\gamma _{0}$, $%
R^{T}=C_{0}$ exactly on $\gamma _{0}$, and 
\begin{equation*}
f(x)\leq f(o)-c_{0}d(x,\gamma _{0})+c_{0}
\end{equation*}%
for some $c_{0}>0$.

\item For every $p\in M$, $d(\phi _{t}(p),\gamma _{0})\rightarrow 0$ as $%
t\rightarrow +\infty $, and the inclusion $\gamma _{0}\hookrightarrow M$ is
a homotopy equivalence.

\item Let $\varpi \colon \widehat{M}\rightarrow M$ be the universal cover
and $\hat{\psi}_{s}$ the lifted Reeb flow. Then

\begin{enumerate}
\item $\{\hat{\psi}_{s}\}$ is a free proper $\mathbb{R}$-action, and $%
\widehat{Z}=\widehat{M}/\mathbb{R}$ carries a complete steady K\"a%
hler--Ricci soliton $(\hat{h},\hat{J},\hat{f})$ with $B\geq 0$, $\mathrm{Ric}%
>0$ and a unique critical point $\hat{o}$, such that $f\circ \varpi =\hat{f}%
\circ \hat{\pi}$.

\item There is a function $u$ on $\widehat{M}$ with $u\circ \hat{\psi}%
_{s}=u+s$ such that $(u,\hat{\pi})\colon \widehat{M}\rightarrow \mathbb{R}%
\times \widehat{Z}$ is a diffeomorphism and $\varpi ^{\ast }\eta =du+\hat{\pi%
}^{\ast }\hat{A}$ with $d\hat{A}=2\hat{\omega}$. In the proper case $%
\widehat{M}=M$ and $\widehat{Z}=Z$. In the torus case the deck group is
generated by an isometry $\tau $ with $(u,\hat{\pi})\circ \tau =(u+\ell
_{0},P\circ \hat{\pi})$, where $P$ is a holomorphic isometry of $\widehat{Z}$
fixing $\hat{o}$ and preserving $\hat{f}$ and $\hat{A}$.
\end{enumerate}

\item In the torus case $G=\overline{\{P^{j}\}}\subset \operatorname{Isom}(\widehat{Z%
})$ is a compact abelian group fixing $\hat{o}$, and for $x\in M$, $\hat{x}%
\in \varpi ^{-1}(x)$ and $\hat{z}=\hat{\pi}(\hat{x})$, 
\begin{equation*}
\varpi ^{-1}\big(\mathcal{T}(x,r)\big)=\hat{\pi}^{-1}\big(G\cdot B_{\widehat{%
Z}}(\hat{z},r)\big),\qquad \mu \big(\mathcal{T}(x,r)\big)=\ell _{0}\operatorname{%
vol}_{\hat{h}}\big(G\cdot B_{\widehat{Z}}(\hat{z},r)\big).
\end{equation*}

\item In the torus case the Reeb orbit of $x$ is periodic if and only if $%
\hat{z}$ is a periodic point of $P$, and then its length is $m\ell_0$,
where $m$ is the least positive integer such that $P^m(\hat{z})=\hat{z}$.
Moreover, $M$ is quasi-regular if and only if $P$ has finite
order, and regular if and only if $P=\mathrm{id}$.
\end{enumerate}
\end{theorem}

\begin{proof}
(1) A geodesic $\sigma $ with $\dot{\sigma}(0)\in D$ stays horizontal, and
for horizontal $X$ and basic $f$, $\operatorname{Hess}_{g}f(X,X)=\operatorname{Hess}%
^{T}f(X,X)$, since $\nabla _{X}Y-\nabla _{X}^{T}Y$ is vertical for
horizontal $X,Y$; hence $(f\circ \sigma )^{\prime \prime }=-\mathrm{Ric}^{T}(%
\dot{\sigma},\dot{\sigma})<0$. By \eqref{eq:cons} the critical set is $%
\{R^{T}=C_{0}\}$, which is closed and Reeb invariant; on a foliated chart $f$
is the pull-back of a function with negative definite Hessian, so near each
critical point the critical set is a single plaque. It is therefore a closed
embedded one-dimensional submanifold tangent to $\xi $. Each connected
component is a full Reeb orbit and is closed in $M$. In the torus case this
component lies in the compact $H$-orbit through any of its points, so it is
compact and hence periodic. If there were another critical point $p$ outside 
$\gamma _{0}$, a minimizing geodesic from the compact orbit $\gamma _{0}$ to 
$p$ would start horizontally and remain horizontal. Strict concavity would
give a strictly negative derivative of $f$ at its endpoint, contrary to $%
df(p)=0$. In the proper case apply the same argument on the complete leaf
space $Z$. Thus the critical set is $\gamma _{0}$. For $x\notin \gamma _{0}$
a unit-speed minimizing geodesic $\sigma $ from $\gamma _{0}$ to $x$ is
horizontal, $(f\circ \sigma )^{\prime }(0)=0$ and $(f\circ \sigma )^{\prime
} $ is decreasing, so $f(x)<f(o)$; in the torus case, the closed unit tube
about $\gamma _{0}$ is compact, so the smallest eigenvalue of $\mathrm{Ric}%
^{T}$ has a positive minimum $c_{0}$ there. In the proper case, take $%
c_{0}>0 $ to be the minimum of the smallest eigenvalue of $\mathrm{Ric}_{Z}$
on the compact ball $\overline{B_{Z}(z_{0},1)}$. The submersion identifies
distance to $\gamma _{0}=\pi ^{-1}(z_{0})$ with distance to $z_{0}$, and $%
\gamma _{0}$ is a properly embedded line. In either case, integration gives $%
(f\circ \sigma )^{\prime }\leq -c_{0}$ for $1\leq s\leq d(x,\gamma _{0})$
and hence the stated linear bound. For $d(x,\gamma _{0})\leq 1$ the bound
follows directly from $f(x)\leq f(o)$.

(2) Along $\phi _{t}(p)$, $f$ increases and is bounded by $f(o)$, while $%
|\nabla f|^{2}=C_{0}-R^{T}$ is nonincreasing (Lemma~\ref{lem:mono}); hence $%
|\nabla f|^{2}(\phi _{t}(p))\rightarrow 0$. In the torus case the forward
orbit lies in the compact set $\{f\geq f(p)\}$, and its accumulation points
are critical, hence on $\gamma _{0}$; in the proper case argue on $Z$. For
the homotopy equivalence in the torus case, let $\delta $ be smaller than
the normal injectivity radius of $\gamma _{0}$, so that $N_{\delta
}=\{d(\cdot ,\gamma _{0})<\delta \}$ retracts onto $\gamma _{0}$. For $%
c<f(o) $ close to $f(o)$ one has $\{f\geq c\}\subset N_{\delta }$, by the
monotonicity of $f$ along minimizing geodesics from $\gamma _{0}$; the
hitting time $\mathsf{T}(x)=\inf \{t\geq 0:f(\phi _{t}(x))\geq c\}$ is
continuous, because $df(\nabla f)=|\nabla f|^{2}>0$ on $\{f=c\}$, and $%
(x,s)\mapsto \phi _{s\mathsf{T}(x)}(x)$ is a strong deformation retraction
of $M$ onto $\{f\geq c\}$. The normal Hessian of $f$ along $\gamma _{0}$ is $%
-\mathrm{Ric}^{T}<0$; the Morse--Bott lemma identifies this sufficiently
small superlevel set with a disc bundle over $\gamma _{0}$. It therefore
retracts onto $\gamma _{0}$, proving the claimed homotopy equivalence. In
the proper case apply the same hitting-time construction on $Z$ to a
sufficiently small superlevel about its unique critical point. This
superlevel is a ball by the Morse lemma, so $Z$ is contractible. The trivial
principal $\mathbb{R}$-bundle $M\rightarrow Z$ then makes $M$ contractible
as well.

(3) In the proper case $\widehat{M}=M$ by (2), $u$ is the fiber coordinate
determined by a global section of the trivial $\mathbb{R}$-bundle, and $\eta
-du$ is basic. In the torus case put $P_{0}=d\psi _{\ell _{0}}(o)|_{D_{o}}$
and $E_{0}(u,v)=\psi _{u}(\exp _{o}v)$ on $\mathbb{R}\times B_{\delta }$, $%
B_{\delta }\subset D_{o}$. Then $E_{0}$ is the normal exponential map of $%
\gamma _{0}$ composed with the covering $(u,v)\mapsto d\psi _{u}(v)$ of the
normal bundle, hence a covering of $N_{\delta }$ with deck group generated
by $\beta (u,v)=(u+\ell _{0},P_{0}^{-1}v)$. By (2), the inclusions $\gamma
_{0}\hookrightarrow N_{\delta }\hookrightarrow M$ induce isomorphisms on
fundamental groups. Thus $\varpi ^{-1}(N_{\delta })$ is connected, and the
restricted covering is the universal cover of $N_{\delta }$. It may
therefore be identified with $\mathbb{R}\times B_{\delta }$ with $\varpi
=E_{0}$ and $\hat{\psi}_{s}(u,v)=(u+s,v)$; the deck transformation $\tau $
restricting to $\beta $ generates the deck group $\pi _{1}(M)\cong \mathbb{Z}
$. If $\hat{x}_{k}\rightarrow \hat{x}$ and $\hat{\psi}_{s_{k}}(\hat{x}%
_{k})\rightarrow \hat{y}$, choose $t$ by (2) with $\phi _{t}(\varpi \hat{x}),\phi _{t}(\varpi \hat{y})\in N_{\delta /2}$; the lifted soliton flow $%
\hat{\phi}_{t}$ commutes with $\hat{\psi}_{s}$ and maps $\hat{x}_{k}$ and $%
\hat{\psi}_{s_{k}}\hat{x}_{k}$ to convergent sequences $(u_{k},v_{k})$ and 
$(u_{k}+s_{k},v_{k})$ in $\mathbb{R}\times B_{\delta }$, so $(s_{k})$ is
bounded. Thus the lifted Reeb action is proper, and it is free since it is
free on $\mathbb{R}\times B_{\delta }$, into which $\hat{\phi}_{t}$ moves
every point. Hence $\widehat{Z}$ is a smooth manifold covered by transverse
charts, the transverse K\"ahler structure and $f\circ \varpi $ descend to
it, and $\widehat{Z}$ is complete since $\hat{\pi}$ is a Riemannian
submersion. The critical set of $f\circ \varpi $ is $\varpi ^{-1}(\gamma
_{0})=\mathbb{R}\times \{0\}$, so $\hat{f}$ has the unique critical point $%
\hat{o}$. The bundle $\hat{\pi}$ is a principal $\mathbb{R}$-bundle, hence
trivial. The isometry $\tau $ commutes with $\hat{\psi}_{s}$ and preserves
all the data, so it induces $P$. Put $\sigma =\hat{\psi}_{-\ell _{0}}\circ
\tau $; it fixes $\mathbb{R}\times \{0\}$ pointwise, so the closure $%
\mathcal{K}$ of $\{\sigma ^{j}\}$ lies in the isotropy group of a point and
is compact \cite{MS}. Averaging over $\mathcal{K}$ a function $u_{1}$ with $%
u_{1}\circ \hat{\psi}_{s}=u_{1}+s$ gives $u$ with $u\circ \hat{\psi}_{s}=u+s$
and $u\circ \sigma =u$, hence $u\circ \tau =u+\ell _{0}$. Then $\varpi
^{\ast }\eta -du$ is basic and equals $\hat{\pi}^{\ast }\hat{A}$ with $d\hat{%
A}=2\hat{\omega}$, and $P^{\ast }\hat{A}=\hat{A}$ because $\tau ^{\ast
}\varpi ^{\ast }\eta =\varpi ^{\ast }\eta $.

(4) The image of $\mathcal{K}$ in $\operatorname{Isom}(\widehat{Z})$ is compact,
contains $P$ and lies in $\overline{\{P^{j}\}}$, so it equals $G$, which is
therefore compact, abelian and fixes $\hat{o}$. The preimage of the Reeb
orbit of $x$ is $\hat{\pi}^{-1}(\{P^{j}\hat{z}\})$, so the preimage of its
closure $P_{x}$ is $\hat{\pi}^{-1}(G\hat{z})$. For a Riemannian covering the
distance to a set equals the distance to its preimage, and for the
Riemannian submersion $\hat{\pi}$, whose fibers are the orbits of an
isometric flow, the distance to a saturated set is the distance of the
projections; this gives the first formula. Since $[0,\ell _{0})\times 
\widehat{Z}$ is a fundamental domain for $\langle \tau \rangle $ and the
volume form of $\varpi ^{\ast }g=\hat{\pi}^{\ast }\hat{h}+(du+\hat{\pi}%
^{\ast }\hat{A})^{2}$ is $du\wedge \hat{\pi}^{\ast }d\operatorname{vol}_{\hat{h}}$%
, the second formula follows.

(5) $\psi _{s}(x)=x$ if and only if $\hat{\psi}_{s}(\hat{x})=\tau ^{m}(%
\hat{x})$ for some $m$, i.e., $s=m\ell _{0}$ and $P^{m}\hat{z}=\hat{z}$.
If every point is periodic, then by Baire's theorem some $\mathrm{Fix}%
(P^{m}) $ has interior points, so $P^{m}=\mathrm{id}$; conversely $P^{m}=%
\mathrm{id}$ makes all orbits periodic. All Reeb orbits have the same length
if and only if $P=\mathrm{id}$,
since $P$ fixes $\hat{o}$ and the corresponding Reeb orbit has length
$\ell_0$.
\end{proof}

\begin{corollary}[The positive-Ricci case]
\label{cor:posricci} Let $(M^{2n+1},\xi,\eta,\Phi,g,f)$ be a complete
gradient steady Sasaki--Ricci soliton with $B^{T}\geq 0$ and $\mathrm{Ric}%
^{T}>0$, of arbitrary Reeb type. Then all conclusions of Theorem~\ref%
{thm:develop} hold. In particular:

\begin{enumerate}
\item the critical set of $f$ is a single Reeb orbit $\gamma _{0}$, which is
periodic in the torus case and a properly embedded line in the proper case,
and $f<\max_{M}f$ and $R^{T}<C_{0}$ off $\gamma _{0}$;

\item every forward trajectory of $\nabla f$ converges to a point of $\gamma
_{0}$, and the inclusion $\gamma _{0}\hookrightarrow M$ is a homotopy
equivalence. Thus $\pi _{1}(M)\cong \mathbb{Z}$ in the torus case, and $M$
is contractible in the proper case;

\item the lift of the Reeb flow to the universal cover $\widehat{M}$ is a
free proper $\mathbb{R}$-action, and $\widehat{M}\cong \mathbb{R}\times 
\widehat{Z}$ for a complete steady K\"ahler--Ricci soliton $\widehat{Z}$
with $B\geq 0$, $\mathrm{Ric}>0$ and a unique critical point, as in Theorem~%
\ref{thm:develop}(3). In the torus case the orbit rank of $M$ (Proposition~%
\ref{prop:orbitclass}) is one;

\item there is no complete simply connected gradient steady Sasaki--Ricci
soliton of torus type with $B^{T}\geq 0$ and $\mathrm{Ric}^{T}>0$. In
particular, a quasi-regular or irregular soliton as above is never simply
connected.
\end{enumerate}
\end{corollary}

\begin{proof}
Theorem~\ref{thm:equilexist} provides $o\in M$ with $\nabla ^{T}f(o)=0$,
which is the remaining hypothesis of Theorem~\ref{thm:develop}. Parts
(1)--(3) restate Theorem~\ref{thm:develop}(1)--(3), together with Theorem~%
\ref{thm:equilexist}(3) for the convergence of forward trajectories, and
with Proposition~\ref{prop:orbitclass}(2) for the orbit rank: the lifted
Reeb flow is proper, so the orbit rank is at least one, and it is at most
one because $\pi _{1}(M)\cong \mathbb{Z}$. For (4), a soliton of torus type
with these properties has $\pi _{1}(M)\cong \mathbb{Z}$ by (2).
\end{proof}

\section{Compactness}

\label{sec:compact}

This section contains local transverse compactness for steady solitons of
every Reeb type and a compactness theorem for quasi-regular solitons.
Equivariant compactness for structures of torus type is treated in
Subsection~\ref{subsec:compact}.

Hamilton's compactness theorem requires a Riemannian metric with an
injectivity radius bound. However, $g^{T}$ is degenerate on $M$, and
a lower volume bound for balls in a transverse quotient alone does not
control the injectivity radius of $g$: the manifolds
$\mathbb{H}_{n}/\langle e^{c\xi }\rangle $, $c\rightarrow 0$,
have the same leaf space while their Reeb circles collapse. Moreover, a
plain rescaling $\tau g$, $\tau \neq 1$, of a Sasakian metric is not
Sasakian, since $|\xi |_{\tau g}=\sqrt{\tau }$; the appropriate operation is
the transverse $D$-homothety
\cite[Remark~\Iref{rem:Dhom}{2.1}, (\Iref{eq:pre-Dhom}{2.13})]{CLQ1}
\begin{equation*}
g_{\tau }=\tau g^{T}+\tau ^{2}\eta \otimes \eta ,\qquad \xi _{\tau }=\tau
^{-1}\xi ,\qquad \eta _{\tau }=\tau \eta ,\qquad \Phi _{\tau }=\Phi ,
\end{equation*}
which is again Sasakian and rescales the leaf space metric by $\tau $.

For irregular foliations there need not be a smooth Hausdorff leaf space,
and compactness is formulated through the following local statement, the
steady counterpart of the developed local limits of
\cite[Definition~\Iref{def:developed}{5.2} and
Proposition~\Iref{prop:unwrap}{5.3}]{CLQ1}.

\begin{proposition}
\label{prop:texp} Let $(M,\xi,\eta,\Phi,g,f)$ be a complete gradient
steady Sasaki--Ricci soliton with $B^{T}\geq 0$ and $C_{0}>0$, of arbitrary
Reeb type, and put $\rho :=\pi /(4\sqrt{c(n)C_{0}})$ with $c(n)$ as in Lemma~%
\ref{lem:boundedcurv}. For $x\in M$ let $\exp _{x}^{T}=\exp _{x}|_{D_{x}}$,
and on the ball $B_{\rho }\subset D_{x}\cong \mathbb{C}^{n}$ let 
\begin{equation*}
h_{x}=(\exp _{x}^{T})^{\ast }g^{T},\qquad J_{x}=(\exp _{x}^{T})^{\ast }\Phi
,\qquad f_{x}=f\circ \exp _{x}^{T}-f(x),
\end{equation*}%
the pull-backs being taken through the normal bundle $TM/\mathbb{R}\xi $.

\begin{enumerate}
\item $(B_{\rho },h_{x},J_{x})$ is a K\"ahler manifold on which $f_{x}$ is
a steady soliton potential with $B\geq 0$. Near every point of $B_{\rho }$, $%
\exp _{x}^{T}$ followed by the projection of a foliated chart onto its local
K\"ahler quotient is a holomorphic isometry carrying $f_{x}+f(x)$ to the
local potential, so that $\nabla f_{x}$ corresponds to $\nabla ^{T}f$. Rays
from $0$ are $h_{x}$-geodesics and $d_{h_{x}}(0,v)=|v|$.

\item If $c$ is an integral curve of $\nabla f_{x}$, then $\exp
_{x}^{T}(c(s))$ lies on the Reeb orbit of $\phi _{s}(\exp _{x}^{T}(c(0)))$;
in particular $R(h_{x})(c(s))=R^{T}(\phi _{s}(\exp _{x}^{T}c(0)))$.

\item For every sequence $x_{k}\in M$ there is a subsequence such that,
after identifying $D_{x_{k}}$ with $\mathbb{C}^{n}$ by unitary frames, $%
(h_{x_{k}},J_{x_{k}},f_{x_{k}})$ converges in $C^{\infty }(B_{\rho /2})$ to
a K\"ahler steady soliton germ $(h_{\infty },J_{\infty },f_{\infty })$
with $B\geq 0$ and $R(h_{\infty })+|\nabla f_{\infty }|^{2}=C_{0}$, and the
local flows of $\nabla f_{x_{k}}$ converge to that of $\nabla f_{\infty }$
on $B_{\rho /4}$ for $|s|\leq \rho /(4\sqrt{C_{0}})$. Closed conditions on
the transverse curvature, such as $\mathrm{Ric}^{T}\geq \varepsilon
R^{T}g^{T}$, pass to the limit.
\end{enumerate}

No injectivity radius bound on $M$ or on a leaf space is used. The
construction of $h_{x}$ and $J_{x}$, and the assertions of (1) other than
those on $f_{x}$, use only the bound $|\mathrm{Rm}^{T}|\le c(n)C_{0}$; they
hold for every complete Sasakian manifold with $|\mathrm{Rm}^{T}|\le K$,
with $\rho=\pi/(4\sqrt K)$.
\end{proposition}

\begin{proof}
(1) Since $\xi$ is Killing, $g(\dot\gamma,\xi)$ is constant along geodesics,
so a geodesic which is horizontal at one point is horizontal everywhere; on
a foliated chart, which is a Riemannian submersion with totally geodesic
fibers, horizontal geodesics project to geodesics of the local quotient \cite%
{ON}. For $v\in B_\rho$ and $w\in D_x$, the projections of the variation $%
(s,t)\mapsto\exp_x(t(v+sw))$ to local quotients are variations through
geodesics; they define a transverse Jacobi field $\mathcal{J}_w$ along $%
t\mapsto\exp_x(tv)$ with $\mathcal{J}_w(0)=0$ and $\mathcal{J}_w^{\prime
}(0)=w$, for a curvature tensor with sectional curvatures at most $c(n)C_0$
(Lemma~\ref{lem:boundedcurv}). The Rauch comparison theorem only uses the
Jacobi equation along the curve, so $\mathcal{J}_w(t)\ne0$ for $0<t|v|<\pi/%
\sqrt{c(n)C_0}$. Hence $d\exp^T_x$ followed by the projection $TM\to TM/%
\mathbb{R}\xi$ is injective on $B_\rho$, and near every point the
composition of $\exp^T_x$ with a local projection is a local diffeomorphism,
which is a holomorphic isometry by construction. The remaining assertions
follow, the last one from the Gauss lemma. (2) If $y(s)=\exp^T_x(c(s))$,
then $\dot y$ and $\nabla f(y)$ have the same image in $TM/\mathbb{R}\xi$,
so $\dot y=\nabla f(y)+a(s)\xi(y)$ with $a$ continuous. Since $[\xi,\nabla
f]=0$, the curve $s\mapsto\psi_{b(s)}(\phi_s(y(0)))$, with $b(s)=\int_0^sa$,
solves the same equation with the same initial value. (3) The metrics $%
h_x(t)=(\exp^T_x)^*\phi_t^*g^{T}$, $t\in[-1,0]$, form a solution of the
Ricci flow on $B_\rho$ with $|\mathrm{Rm}|\le c(n)C_0$ (Lemma~\ref%
{lem:solflow}); they are uniformly equivalent, and every point of $%
B_{\rho/2} $ has $h_x$-distance at least $\rho/2$ from $\partial B_\rho$.
Shi's local estimates \cite{Sh} bound all derivatives of $\mathrm{Rm}(h_x)$
on $B_{\rho/2}$ in terms of $n$ and $C_0$, and in the normal coordinates
given by $B_\rho$ these give uniform $C^m$ bounds and uniform nondegeneracy
of $h_x $ \cite{Ha95}. Moreover $J_x$ is parallel, $f_x(0)=0$, $|\nabla
f_x|\le\sqrt{C_0}$ and $\nabla^2f_x=-\mathrm{Ric}(h_x)$. The
Arzel\`a--Ascoli theorem gives the convergence; the limiting equations and
closed curvature conditions pass to the limit, and the flows converge by
continuous dependence of solutions of ordinary differential equations.
\end{proof}

For quasi-regular structures, volume $\kappa$-noncollapsing below a fixed
scale bounds the injectivity radius of $M$ itself, which gives a compactness
theorem within the class of quasi-regular solitons.

\begin{theorem}
\label{thm:qrcompact} Let $(M^{2n+1},\xi,\eta,\Phi,g,f)$ be a complete
gradient steady Sasaki--Ricci soliton with $B^{T}\geq 0$ whose Reeb flow
satisfies $\psi _{L}=\mathrm{id}$ for some $L>0$, and assume that $M$ is
volume $\kappa $-noncollapsed below a scale $r_{0}\in (0,\infty ]$
(Definition~\ref{def:noncollapsed}). Then $M$ has bounded geometry with 
\begin{equation*}
\sup_{M}|\nabla ^{m}\mathrm{Rm}_{g}|<\infty
\end{equation*}%
for every $m$, and 
\begin{equation*}
\operatorname{inj}(M,g)\geq i_{0}(n,C_{0},\kappa ,L,r_{0})>0.
\end{equation*}%
Consequently, for every sequence $x_{k}\in M$ a subsequence of $(M,g,x_{k})$%
, together with $\xi $, $\eta $, $\Phi $, the normalized potentials $%
f-f(x_{k})$ and the flows $\phi _{t}$ and $\psi _{s}$, converges in the
pointed $C^{\infty }$ Cheeger--Gromov sense to a complete gradient steady
Sasaki--Ricci soliton $(M_{\infty },\xi_{\infty},\eta_{\infty},\Phi_{\infty},g_{\infty},f_{\infty},x_{\infty})$ with $B^{T}\geq 0$ and the same
constant $C_{0}$, whose Reeb flow satisfies $\psi _{L}^{\infty }=\mathrm{id}$%
, so that $M_{\infty }$ is quasi-regular, and which is volume $\kappa $%
-noncollapsed below the scale $r_{0}$.
\end{theorem}

\begin{proof}
By Lemma~\ref{lem:boundedcurv} and \eqref{eq:cons}, $|\mathrm{Rm}^{T}|\le
c(n)C_0$, and by Proposition~\ref{prop:texp}(3) all transverse covariant
derivatives of $\mathrm{Rm}^{T}$ are bounded when $C_0>0$; if $C_0=0$, then $%
\mathrm{Rm}^{T}=0$ and this is immediate. The structure equations
$\nabla\xi=\Phi$, $(\nabla_X\Phi)Y=\eta(Y)X-g(X,Y)\xi$ and O'Neill's
formulas \cite{ON} for the local Riemannian submersions onto the quotients
of foliated charts express $\mathrm{Rm}_g$ and its covariant derivatives
through these quantities and bounded algebraic expressions in $g$, $\eta$
and $\Phi$, as in \cite[(\Iref{eq:pre-Rmg}{2.8})]{CLQ1} and the proof of
\cite[Proposition~\Iref{prop:unwrap}{5.3}]{CLQ1}; hence all $%
|\nabla^m\mathrm{Rm}_g|$ are bounded. Let $r_2=\min%
\{r_0/2,(1+c(n)C_0)^{-1/2}\}$, so that the curvature condition of Definition~%
\ref{def:noncollapsed} holds for all tubes of radius $r\le r_2$ and %
\eqref{eq:noncollapsed} applies to them. Since all Reeb orbits are periodic,
of length at most $L$, the tube $\mathcal{T}(x,r)$ is the $r$-neighborhood
of the orbit $\gamma_x$. Covering $\gamma_x$ by at most $L/r+1$ arcs of
length at most $r$, and using that the Reeb flow acts by isometries, we get $%
\mathcal{T}(x,r)\subset\bigcup_jB(\psi_{s_j}x,2r)$, hence 
\begin{equation*}
\operatorname{vol} B(x,2r)\ \ge\ \frac{\mu(\mathcal{T}(x,r))}{L/r+1}\ \ge\ \frac{%
\kappa\,r^{2n+1}}{L+r} \qquad(0<r\le r_2).
\end{equation*}
By the Cheeger--Gromov--Taylor estimate \cite{CGT}, $\operatorname{inj}(M,g)$ is
bounded below by a positive constant depending on $n$, $C_0$, $\kappa$, $L$
and $r_2$, and hence on $n$, $C_0$, $\kappa$, $L$ and $r_0$. Hamilton's compactness theorem 
\cite{Ha95} gives a pointed $C^\infty$ limit $(M_\infty,g_\infty,x_\infty)$.
The fields $\xi$ are unit Killing fields whose covariant derivatives are
bounded in terms of the curvature, and $\eta=g(\xi,\cdot)$, $\Phi=\nabla\xi$;
so these tensors subconverge, and the Sasakian identities, which are
closed conditions, pass to the limit. The functions $f-f(x_k)$ vanish at $%
x_k $, satisfy $|\nabla f|\le\sqrt{C_0}$, and have Hessians determined by
the curvature and the structure tensors; so they subconverge, and the
soliton equation, $B^{T}\ge0$ and \eqref{eq:cons} pass to the limit. The
flows converge since their generators do. As $\psi_L=\mathrm{id}$ on $M$,
also $\psi^\infty_L=\mathrm{id}$, so all Reeb orbits of $M_\infty$ are
periodic, and $M_\infty$ is quasi-regular by Lemma~\ref{lem:reeb}(2).
Finally let $x\in M_\infty$ and $r\in(0,r_0)$ with $|\mathrm{Rm}^{T}|\le
r^{-2}$ on $\mathcal{T}(x,r)$, which is the $r$-neighborhood of a periodic
orbit of length at most $L$, hence bounded. Let $r_1<r$. For large $k$ the
Cheeger--Gromov diffeomorphisms carry the orbit of $x$ to within a distance
tending to zero of an orbit $\gamma_k$ of $M$, so the $r_1$-neighborhood of $%
\gamma_k$ lies in the image of $\mathcal{T}(x,r)$, and $|\mathrm{Rm}^{T}|\le
r_1^{-2}$ there. By \eqref{eq:noncollapsed} for $M$ its volume is at least $%
\kappa r_1^{2n}$, so $\operatorname{vol}(\mathcal{T}(x,r))\ge\kappa r_1^{2n}$, and 
$r_1\to r$ gives \eqref{eq:noncollapsed} for $M_\infty$.
\end{proof}

\begin{remark}
\label{rem:qrcompact} If $r_0=\infty$, the solitons in Theorem~\ref%
{thm:qrcompact} are transversely flat by Theorem~\ref{TB}, and the theorem
concerns quotients of $\mathbb{H}_{n}$. For $r_0<\infty$ nonflat examples
are allowed. Let $Z=\Sigma\times\mathbb{C}^{n-1}$, where $\Sigma$ is
Hamilton's cigar, and take its regular contactization with Reeb period one.
The cigar metric $d\rho^2+\tanh^2\rho\,d\theta^2$ has bounded curvature and
a uniformly positive injectivity radius: outside a compact set it converges
smoothly to a cylinder, and on the remaining compact set the injectivity
radius has a positive minimum. Hence, for each fixed $r_0<\infty$, the
product has $\operatorname{vol}B_Z(z,r)\geq c(r_0)r^{2n}$ for all $z$ and $0<r<r_0$%
; the same inequality holds for the saturated tube volumes of the
contactization. On the other hand, center the cigar component at distance $%
\rho$ from its tip and set $r=\rho/2$. The curvature on the product ball is
at most $Ce^{-\rho}\leq r^{-2}$ for $\rho$ large, whereas the cigar annulus
estimate in Example~\ref{rem:examples}(2) gives $\operatorname{vol}B_Z(z,r)\leq
C\rho^{2n-1}$. Thus these examples fail volume noncollapsing at large scales.
\end{remark}

\section{The Transverse Ricci Kernel}

\label{sec:split}

This section contains an elliptic strong maximum principle for the
transverse Ricci tensor and the global realization of its kernel on simply
connected solitons; both hold for every Reeb type. The strong maximum
principle is the elliptic counterpart, for steady solitons, of Hamilton's
strong maximum principle for the Ricci flow \cite{Ha86} and of its use for
the K\"ahler--Ricci flow by Cao \cite{Cao04}. It is local, so it applies on
transverse charts and on the germs of Proposition~\ref{prop:texp}.

\begin{lemma}[Elliptic strong maximum principle for $\mathrm{Ric}$]
\label{lem:smp} Let $(V,h,J)$ be a connected, not necessarily complete, K%
\"ahler manifold with a function $f$ such that 
\begin{equation*}
\mathrm{Ric}+\operatorname{Hess}f=0\qquad \text{and}\qquad B\geq 0.
\end{equation*}%
Then $\ker \mathrm{Ric}$ has constant rank and is a $J$-invariant parallel
distribution. If its complex rank $k$ is positive, every point has a
neighborhood holomorphically isometric to a product 
\begin{equation*}
(U,g_{\mathrm{E}})\times (W,h_{W})
\end{equation*}%
with $U\subset \mathbb{C}^{k}$ a ball, $\mathrm{Ric}(h_{W})>0$ and $%
B(h_{W})\geq 0$, on which $f(z,w)=\operatorname{Re}\langle a,z\rangle +f_{W}(w)$
and $\mathrm{Ric}(h_{W})+\operatorname{Hess}f_{W}=0$. If $k=n$, then $h$ is flat.
\end{lemma}

\begin{proof}
Use the convention of Subsection~\ref{subsec:riccimono}. For symmetric $S$
put 
\begin{equation*}
\mathcal{R}(S)(X,Y)=\sum_{p,q}\mathrm{Rm}(X,e_{p},e_{q},Y)S(e_{p},e_{q}).
\end{equation*}%
If $S\geq 0$ is $J$-invariant with eigenframe $\{e_{a},Je_{a}\}$ and
eigenvalues $\mu _{a}$, the K\"ahler identity 
\begin{equation*}
\mathrm{Rm}(X,Y,Y,X)+\mathrm{Rm}(X,JY,JY,X)=B(X,Y)
\end{equation*}%
gives $\mathcal{R}(S)(X,X)=\sum_{a}\mu _{a}B(X,e_{a})\geq 0$. The pull-backs
of $h$ by the local flow of $\nabla f$ solve the Ricci flow, along which $%
\mathrm{Ric}$ changes by its Lie derivative; comparing $\partial _{t}\mathrm{%
Ric}=\Delta \mathrm{Ric}+2\mathcal{R}(\mathrm{Ric})-2\mathrm{Ric}\circ 
\mathrm{Ric}$ with $\mathcal{L}_{\nabla f}\mathrm{Ric}=\nabla _{\nabla f}%
\mathrm{Ric}-2\mathrm{Ric}\circ \mathrm{Ric}$ gives $L_{f}\mathrm{Ric}=-2%
\mathcal{R}(\mathrm{Ric})$, where $L_{f}=\Delta -\nabla _{\nabla f}$.

(i) \emph{An upper support for the sum of the smallest eigenvalues.} By the
proof of Lemma~\ref{lem:boundedcurv}, $\mathrm{Ric}\geq 0$. For $1\leq j\leq
2n$ let $u_{j}(y)$ be the sum of the $j$ smallest eigenvalues of $\mathrm{Ric%
}_{y}$, counted with multiplicity, where $\mathrm{Ric}_{y}$ is regarded as a
symmetric endomorphism of $(T_{y}V,h)$. By Ky Fan's minimum principle \cite%
{Fan49}, $u_{j}(y)$ is the minimum of $\sum_{i\leq j}\mathrm{Ric}%
(w_{i},w_{i})$ over orthonormal $j$-tuples $(w_{i})$ in $T_{y}V$, and $%
u_{j}(y)=0$ if and only if $\dim \ker \mathrm{Ric}_{y}\geq j$, since $%
\mathrm{Ric}\geq 0$. Fix $y$, choose orthonormal eigenvectors $v_{1},\dots
,v_{j}$ of $\mathrm{Ric}_{y}$ for its $j$ smallest eigenvalues, and extend
them to vector fields $V_{i}$ on a normal ball about $y$ by parallel
transport along the radial geodesics. The $V_{i}$ are orthonormal, $\nabla
V_{i}(y)=0$, and $\Delta V_{i}(y)=\sum_{k}\nabla
_{e_{k},e_{k}}^{2}V_{i}(y)=0 $, because $\nabla _{\dot{\gamma}}V_{i}=0$
along every radial geodesic $\gamma $, so that $\nabla _{e,e}^{2}V_{i}(y)=0$
for every unit vector $e$. Put $\varphi =\sum_{i}\mathrm{Ric}(V_{i},V_{i})$.
Then $\varphi \geq u_{j}$ near $y$, with equality at $y$, and at $y$ 
\begin{align*}
L_{f}\varphi & =\sum_{i}\Big((L_{f}\mathrm{Ric})(V_{i},V_{i})+4\sum_{k}(%
\nabla _{e_{k}}\mathrm{Ric})(\nabla _{e_{k}}V_{i},V_{i})+2\sum_{k}\mathrm{Ric%
}(\nabla _{e_{k}}V_{i},\nabla _{e_{k}}V_{i}) \\
& \qquad \qquad +2\mathrm{Ric}\big(\Delta V_{i}-\nabla _{\nabla f}V_{i},V_{i}%
\big)\Big)=-2\sum_{i}\mathcal{R}(\mathrm{Ric})(v_{i},v_{i})\ \leq \ 0.
\end{align*}%
Thus $\varphi $ is a smooth upper support function for $u_{j}$ at $y$ with $%
L_{f}\varphi (y)\leq 0$.

(ii) \emph{Constant rank: a scalar strong minimum principle.} Let $x_{0}\in
V $ and $j=\dim \ker \mathrm{Ric}_{x_{0}}$, and assume $j\geq 1$. Let $%
\varepsilon $ be the smallest positive eigenvalue of $\mathrm{Ric}_{x_{0}}$,
or $\varepsilon =1$ if $\mathrm{Ric}_{x_{0}}=0$. By continuity of the
eigenvalues there is a connected neighborhood $U$ of $x_{0}$ on which $%
\mathrm{Ric}$ has exactly $j$ eigenvalues in $[0,\varepsilon /3)$ and all
other eigenvalues in $(2\varepsilon /3,\infty )$. On $U$ the spectral
projection 
\begin{equation*}
\Pi _{y}=\frac{1}{2\pi \sqrt{-1}}\oint_{|\zeta |=\varepsilon /2}(\zeta -%
\mathrm{Ric}_{y})^{-1}\,d\zeta
\end{equation*}%
onto the sum of the eigenspaces for the $j$ smallest eigenvalues depends
smoothly on $y$, and so does $u_{j}=\operatorname{tr}(\mathrm{Ric}\circ \Pi )$. At
every $y\in U$ the support function $\varphi $ of the previous step
satisfies $\varphi -u_{j}\geq 0$ near $y$, with equality at $y$; as both
functions are smooth, $\nabla \varphi (y)=\nabla u_{j}(y)$ and $\operatorname{Hess}%
\varphi (y)\geq \operatorname{Hess}u_{j}(y)$, hence $L_{f}u_{j}(y)\leq
L_{f}\varphi (y)\leq 0$. Thus $u_{j}$ is a smooth function on $U$ with $%
L_{f}u_{j}\leq 0$, $u_{j}\geq 0$ and $u_{j}(x_{0})=0$. Hopf's strong maximum
principle for the elliptic operator $L_{f}=\Delta -\nabla _{\nabla f}$,
which has smooth coefficients and no zeroth order term \cite[Theorem~3.5]{GT}%
, applied to the supersolution $u_{j}$ attaining its minimum at the interior
point $x_{0}$, gives $u_{j}\equiv 0$ on $U$. Hence $\dim \ker \mathrm{Ric}%
\geq j$ on $U$, while $\dim \ker \mathrm{Ric}\leq j$ on $U$ by the choice of 
$U$. Near points with $j=0$ the kernel vanishes by continuity. So $\dim \ker 
\mathrm{Ric}$ is locally constant, hence constant on the connected manifold $%
V$. The same conclusion follows from the barrier inequality of the previous
step and Calabi's strong maximum principle \cite{Cal}; the scalar argument
above, which only involves smooth functions, is the one used for the least
transverse Ricci eigenvalue of shrinking solitons in the proof of
\cite[Theorem~\IIref{thm:nonneg-op}{6.3}]{CLQ2}.

(iii) \emph{Parallelism.} By the previous step, near every point $\ker 
\mathrm{Ric}$ is the range of the smooth projection $\Pi $, so it is a
smooth subbundle; it is $J$-invariant because $\mathrm{Ric}$ is. Let $v$ be
a smooth local section of $\ker \mathrm{Ric}$. Differentiating $\mathrm{Ric}%
(v,\cdot )=0$ gives 
\begin{equation}
(\nabla _{Y}\mathrm{Ric})(v,w)=-\mathrm{Ric}(\nabla _{Y}v,w)\qquad \text{for
all }Y,w.  \label{eq:kernelderiv}
\end{equation}%
Taking two covariant derivatives of the function $\mathrm{Ric}(v,v)\equiv 0$
along an orthonormal frame $(e_{i})$ and summing, and using %
\eqref{eq:kernelderiv} and $\mathrm{Ric}(\cdot ,v)=0$, we obtain 
\begin{align*}
0& =(\Delta \mathrm{Ric})(v,v)+4\sum_{i}(\nabla _{e_{i}}\mathrm{Ric})(\nabla
_{e_{i}}v,v)+2\sum_{i}\mathrm{Ric}(\nabla _{e_{i}}v,\nabla _{e_{i}}v)+2%
\mathrm{Ric}(\Delta v,v) \\
& =(\Delta \mathrm{Ric})(v,v)-2\sum_{i}\mathrm{Ric}(\nabla _{e_{i}}v,\nabla
_{e_{i}}v),
\end{align*}%
while $(\nabla _{\nabla f}\mathrm{Ric})(v,v)=-\mathrm{Ric}(\nabla _{\nabla
f}v,v)=0$. Hence 
\begin{equation*}
2\sum_{i}\mathrm{Ric}(\nabla _{e_{i}}v,\nabla _{e_{i}}v)=(L_{f}\mathrm{Ric}%
)(v,v)=-2\mathcal{R}(\mathrm{Ric})(v,v).
\end{equation*}%
The left-hand side is nonnegative and the right-hand side is nonpositive, so
both vanish. As $\mathrm{Ric}\geq 0$, $\mathrm{Ric}(w,w)=0$ implies $w\in
\ker \mathrm{Ric}$; hence $\nabla _{e_{i}}v\in \ker \mathrm{Ric}$ for all $i$%
, and $\ker \mathrm{Ric}$ is parallel. So is its orthogonal complement, on
which $\mathrm{Ric}>0$.

(iv) \emph{Splitting.} By the local de~Rham theorem
\cite[Chapter~IV, Section~6]{KN1}, every
point has a neighborhood which is a Riemannian product of integral manifolds
of $\ker \mathrm{Ric}$ and of its orthogonal complement; both distributions
are $J$-invariant, so the factors are K\"ahler and the product is
holomorphic. The first factor has vanishing Ricci tensor and $B\geq 0$,
hence is flat (proof of Lemma~\ref{lem:flat}), and the second has $\mathrm{%
Ric}>0$. In product coordinates $\operatorname{Hess}f=-\mathrm{Ric}$ has no mixed
terms and vanishes on $U$, which gives the form of $f$.
\end{proof}

If the transverse Ricci tensor is degenerate, then by Lemma~\ref{lem:smp}
its kernel is a flat transverse factor. On a simply connected manifold this
factor is realized globally by isometric actions of Heisenberg groups, which
replaces the de~Rham decomposition of a leaf space. The passage from the
local factors of Lemma~\ref{lem:smp} to global parallel sections uses Lemma~%
\ref{lem:fullconn}. For gradient shrinking Sasaki--Ricci solitons of
dimension five the corresponding global splitting is
\cite[Lemma~\IIref{lem:split-affine}{B.1} and
Theorem~\IIref{thm:split-structure}{6.1}]{CLQ2}; there the Hamiltonians of the Heisenberg action are
obtained from the potential, whereas here the derivatives $X_{v}f$ of the
potential are constant and the Hamiltonians $h_{v}$ are obtained from the
contact form.

For a basic section $v$ of the normal bundle we write $v^{h}$ for its
horizontal lift to $D$.

\begin{proposition}
\label{prop:heis} Let $(M^{2n+1},\xi,\eta,\Phi,g,f)$ be a complete simply
connected gradient steady Sasaki--Ricci soliton with $B^{T}\ge0$ which is
not transversely flat, and suppose that $\mathrm{Ric}^{T}$ is degenerate at
some point.

\begin{enumerate}
\item $N=\ker\mathrm{Ric}^{T}$ is a basic, $\Phi$-invariant, transversely
parallel subbundle of $D$ of constant complex rank $k$ with $1\le k\le n-1$,
and it is trivialized by global transversely parallel basic sections. For
every such section $v$ there is a basic function $h_{v}$ with $%
dh_{v}=\iota_{v^{h}}d\eta$, and $X_{v}=v^{h}-h_{v}\xi$ is a complete Killing
field preserving $\xi$, $\eta$ and $\Phi$, with $[X_{v},\xi]=0$, $%
[X_{v},X_{w}]=d\eta(v^{h},w^{h})\,\xi$ and $X_{v}f$ constant.

\item The distribution 
\begin{equation*}
N^{\perp }\oplus \mathbb{R}\xi ,
\end{equation*}%
with $N^{\perp }$ the orthogonal complement of $N$ in $D$, is integrable,
and its leaves are complete, totally geodesic, and invariant under $\Phi $
and the Reeb flow. Each leaf $\mathcal{B}$, with the induced structure and
the potential $f|_{\mathcal{B}}$, is a complete gradient steady
Sasaki--Ricci soliton of transverse dimension $n-k$ with 
\begin{equation*}
B^{T}\geq 0\qquad \text{and}\qquad \mathrm{Ric}^{T}>0.
\end{equation*}
\end{enumerate}

The corresponding noncollapsing statement for $\mathcal{B}$, valid for
every Reeb type, is Proposition~\ref{prop:globalsplit}(5).
\end{proposition}

\begin{proof}
(1) By Corollary~\ref{cor:hopf}, $R^{T}>0$. Lemma~\ref{lem:smp}, applied on
the local K\"ahler quotients of foliated charts, shows that $N$ has
locally constant, hence constant, rank $k$, that it is $\Phi $-invariant and 
$\nabla _{X}^{T}$-parallel for $X\in D$, and that $\mathrm{Rm}^{T}(X,Y)v=0$
for $X,Y\in D$ and $v\in N$, because in the local products of Lemma~\ref%
{lem:smp} the bundle $N$ is tangent to the flat factor. Moreover $k\leq n-1$
because $R^{T}>0$, and $N$ is basic because $\mathrm{Ric}^{T}$ is invariant
under the Reeb flow. By Lemma~\ref{lem:fullconn}(3), $\nabla ^{T}$ restricts
to a flat metric connection on $N$, in all directions including that of $\xi 
$; since $M$ is simply connected, Lemma~\ref{lem:fullconn}(4) trivializes $N$
by global orthonormal $\nabla ^{T}$-parallel sections, which are basic. For
such a section $v$, $\iota _{v^{h}}d\eta =2\iota _{v}\omega ^{T}$ is a
transversely parallel, hence closed, basic $1$-form; as $M$ is simply
connected it equals $dh_{v}$, and $h_{v}$ is basic because $\xi h_{v}=d\eta
(v^{h},\xi )=0$. Since $v$ is basic, $[\xi ,v^{h}]=0$, so $[X_{v},\xi ]=0$,
and 
\begin{equation*}
\mathcal{L}_{X_{v}}\eta =d\big(\eta (X_{v})\big)+\iota _{X_{v}}d\eta
=-dh_{v}+\iota _{v^{h}}d\eta =0.
\end{equation*}%
Transversely $X_{v}$ is the parallel field $v$, a holomorphic Killing field
of the transverse K\"ahler structure; so $X_{v}$ preserves $g^{T}$, $\Phi $
and $\eta $, hence $g=g^{T}+\eta \otimes \eta $, and it is complete because $%
M$ is. For parallel $v,w$ the horizontal part of $[v^{h},w^{h}]$ is $\nabla
_{v}^{T}w-\nabla _{w}^{T}v=0$ and its vertical part is $-d\eta
(v^{h},w^{h})\,\xi $, while $-[v^{h},h_{w}\xi ]-[h_{v}\xi ,w^{h}]=2d\eta
(v^{h},w^{h})\,\xi $; hence $[X_{v},X_{w}]=d\eta (v^{h},w^{h})\,\xi $, which
is a constant multiple of $\xi $. Finally $X_{v}f=\langle \nabla
^{T}f,v\rangle $, and 
\begin{equation*}
Y\langle \nabla ^{T}f,v\rangle =\operatorname{Hess}^{T}f(Y,v)=-\mathrm{Ric}%
^{T}(Y,v)=0
\end{equation*}%
for every horizontal $Y$; the Reeb derivative also vanishes because
$\langle\nabla^Tf,v\rangle$ is basic.

(2) For sections $X,Y$ of $N^{\perp }$, the horizontal part of $[X,Y]$ is $%
\nabla _{X}^{T}Y-\nabla _{Y}^{T}X\in N^{\perp }$ and its vertical part is a
multiple of $\xi $, and the Reeb flow preserves $N^{\perp }$; so $N^{\perp
}\oplus \mathbb{R}\xi $ is integrable. It is totally geodesic: for
horizontal $X,Y$ in $N^{\perp }$, $\nabla _{X}Y$ differs from $\nabla
_{X}^{T}Y$ by a multiple of $\xi $, $\nabla _{X}\xi =\Phi X\in N^{\perp }$, 
$\nabla _{\xi }X=[\xi ,X]+\nabla _{X}\xi $ and $\nabla _{\xi }\xi =0$. The
leaves are complete: a geodesic of a leaf is a geodesic of $M$, defined for
all times. The tangent bundle of the distribution is invariant under the
ambient geodesic vector field by total geodesy. Consequently an ambient
geodesic initially tangent to a leaf remains tangent to the distribution, by
uniqueness for the geodesic equation. Its extension is a curve in the same
maximal integral leaf. Thus every intrinsic leaf geodesic extends for all
times, proving completeness. A $\Phi $-invariant submanifold tangent to $\xi 
$ is a Sasakian submanifold \cite{Bl}; the transverse K\"ahler structure
of $\mathcal{B}$ is the factor $(W,h_{W})$ of Lemma~\ref{lem:smp}, so $%
\mathcal{B}$ has $B^{T}\geq 0$ and $\mathrm{Ric}^{T}=\mathrm{Ric}%
^{T}|_{N^{\perp }}>0$, and $f|_{\mathcal{B}}$ satisfies the soliton
equation, because $\operatorname{Hess}^{T}f=-\mathrm{Ric}^{T}$ on $N^{\perp }$ and 
$\mathcal{B}$ is transversely totally geodesic.
\end{proof}

\section{Rigidity Theorems for Proper and Quasi-Regular Reeb Foliations}

\label{sec:proof}

\subsection{Regular or Proper Reeb Foliation}

For a regular or proper Reeb foliation, the conclusion follows by applying
Theorem~DZ to the complete smooth leaf space.

\begin{proof}[Proof of Theorem~\protect\ref{thm:main}]
(i) Lemma~\ref{lem:regular} and Definition~\ref{def:soliton} give a complete
K\"ahler leaf space $Z$ of complex dimension $n$. Its induced metric and
potential satisfy the steady soliton equation, with nonnegative bisectional
curvature. By Remark~\ref{rem:defvol}(2), $Z$ is $\kappa/L$-noncollapsed in
the circle case and $\kappa$-noncollapsed in the proper case, at all scales.

(ii) By Corollary~\ref{cor:hopf}, either $R^{T}\equiv 0$ or $R^{T}>0$
everywhere. For every $n\geq 1$, Theorem~DZ applied to $(Z,g_{Z},f_{Z})$
shows that $Z$ is flat, contradicting $R^{T}>0$. Hence $R^{T}\equiv 0$.

(iii) Lemma~\ref{lem:flat} gives $\mathrm{Rm}^{T}\equiv 0$ and $\operatorname{Hess}%
^{T}f\equiv 0$. By Proposition~\ref{prop:flat}(2),(3), $M$ is isomorphic to $%
\mathbb{H}_{n}$ in the proper case and to $\mathbb{H}_{n}/\langle
\sigma _{I,L}\rangle =\mathbb{H}_{n}/\langle e^{L\xi }\rangle $ in the circle case, and $f$ lifts to an affine
function $\operatorname{Re}\langle a,z\rangle +b$ on the leaf space $\mathbb{C}%
^{n} $. In both cases the universal cover is $\mathbb{H}_{n}$.
\end{proof}

\begin{proof}[Proof of Corollary~\protect\ref{cor:main}]
This is immediate from Theorem~\ref{thm:main} and Corollary~\ref{cor:hopf}.
\end{proof}

\subsection{Quasi-Regular Reeb Foliation}

We now turn to quasi-regular Reeb foliations.

\begin{proposition}[Unwrapping the Reeb class]
\label{prop:qrdev} Let $(M,\xi,\eta,\Phi,g)$ be a complete quasi-regular
Sasakian manifold with minimal common period $L$ such that $c_{\xi }$ has infinite
order, let $\varpi \colon \widehat{M}\rightarrow M$ be the universal
cover, and let $\hat{\psi}_{s}$ be the lift of the Reeb flow with $\hat{\psi}_{0}=\mathrm{id}$. Then

\begin{enumerate}
\item $\{\hat{\psi}_{s}\}$ is a free proper $\mathbb{R}$-action, $\widehat{Z}%
=\widehat{M}/\mathbb{R}$ is a complete simply connected K\"ahler
manifold;

\item $M_{1}=\widehat{M}/\langle \hat{\psi}_{L}\rangle $ is a regular
Sasakian manifold with $G=\mathbb{R}/L\mathbb{Z}$ and leaf space $\widehat{Z}
$, and $q\colon M_{1}\rightarrow M$ is a Riemannian covering. For $x_{1}\in
M_{1}$ with leaf $\hat{z}$ and $x=q(x_{1})$, 
\begin{equation*}
\mu \big(\mathcal{T}(x,r)\big)\leq L\operatorname{vol}_{\hat{h}}\big(B_{\widehat{Z}%
}(\hat{z},r)\big),\qquad \sup_{\mathcal{T}(x,r)}|\mathrm{Rm}^{T}|=\sup_{B_{%
\widehat{Z}}(\hat{z},r)}|\mathrm{Rm}_{\hat{h}}|.
\end{equation*}%
In particular, if $M$ is volume $\kappa $-noncollapsed, then $\widehat{Z}$
is $\kappa /L$-noncollapsed at all scales.

\item If $M$ is a gradient steady Sasaki--Ricci soliton with $B^{T}\geq 0$,
then $\widehat{Z}$ carries a steady K\"ahler--Ricci soliton potential $%
\hat{f}$, the pull-back of $f$, and has nonnegative bisectional curvature.
\end{enumerate}
\end{proposition}

\begin{proof}
(1) The lift $\hat{\psi}_{L}$ covers $\psi _{L}=\mathrm{id}$, so it is the
deck transformation represented by $c_{\xi }$. It commutes with all deck
transformations and with $\hat{\psi}_{s}$. If the closure of $\{\hat{\psi}%
_{s}\}$ in $\operatorname{Isom}(\widehat{M})$ were compact, the pairwise distinct
powers $\hat{\psi}_{L}^{j}$ would have a convergent subsequence, which is
impossible because the deck group is a closed discrete subgroup of $\operatorname{%
Isom}(\widehat{M})$. By Lemma~\ref{lem:reeb}(1), $\{\hat{\psi}_{s}\}$ is a
free proper $\mathbb{R}$-action and $\widehat{Z}$ is a smooth complete K\"a%
hler manifold. It is simply connected because $\widehat{M}\rightarrow 
\widehat{Z}$ is a principal $\mathbb{R}$-bundle and hence trivial.

(2) The induced action of $\mathbb{R}/L\mathbb{Z}$ on $M_{1}$ is free: if $%
\hat{\psi}_{s}(y)=\hat{\psi}_{L}^{j}(y)$, then $\hat{\psi}_{s-jL}$ has a
fixed point, so $s=jL$. Hence $M_{1}$ is regular with leaf space $\widehat{Z}
$, and $q$ is the covering with deck group $\pi _{1}(M)/\langle c_{\xi
}\rangle $. The displayed relations follow from Lemmas~\ref{lem:tubecover}
and~\ref{lem:regular}(4), applied to $q$ and to $M_{1}$, and every $\hat{z}$
is the leaf of some $x_{1}$.

(3) The last assertion follows from Lemma~\ref{lem:regular}(2), since the
soliton equation and $B^{T}\geq 0$ are local transverse conditions.
\end{proof}

\begin{proposition}
\label{prop:qrinf} Let $(M,\xi,\eta,\Phi,g,f)$ be a complete
quasi-regular gradient steady Sasaki--Ricci soliton with $B^{T}\geq 0$ which
is volume $\kappa $-noncollapsed, and assume that $c_{\xi }$ has infinite
order. Then $M$ is transversely flat.
\end{proposition}

\begin{proof}
By Proposition~\ref{prop:qrdev}, $(\widehat{Z},\hat{h},\hat{f})$ is a
complete steady K\"ahler--Ricci soliton with $B\geq 0$ which is $\kappa /L$%
-noncollapsed at all scales. Hence it is flat by Theorem~DZ. Since $\widehat{%
Z}$ is locally isometric to the transverse geometry of $M$, $M$ is
transversely flat.
\end{proof}

\begin{proposition}
\label{prop:finiteorder} Let $(M,\xi,\eta,\Phi,g)$ be a complete
quasi-regular Sasakian manifold with minimal common period $L$ such that $c_{\xi }$
has finite order $k$. Then the lifted Reeb flow on the universal cover $%
\widehat{M}$ is periodic with minimal common period $kL$, and the class of $d%
\hat{\eta}$ in the basic cohomology $H_{B}^{2}(\widehat{M})$ is nonzero.
In particular $M$ is not transversely flat.
\end{proposition}

\begin{proof}
The lift $\hat{\psi}_{L}$ is the deck transformation represented by $c_{\xi }
$, so $\hat{\psi}_{kL}=\mathrm{id}$. But $\hat{\psi}_{s}=\mathrm{id}$ forces 
$\psi _{s}=\mathrm{id}$, i.e., $s\in L\mathbb{Z}$, and then $s\in kL\mathbb{Z%
}$. Let $\hat{x}$ have trivial isotropy. Its orbit $\hat{\gamma}$ is a
loop of length $kL$, which is contractible in $\widehat{M}$, so $\hat{\gamma}=\partial F$ for a map $F$ of a disc. If $d\hat{\eta}=d\beta $ with 
$\beta $ basic, then $kL=\int_{\hat{\gamma}}\hat{\eta}=\int_{F}F^{\ast }d%
\hat{\eta}=\int_{\hat{\gamma}}\beta =0$, because $\beta (\hat{\xi})=0$%
, a contradiction. If $M$ were transversely flat, Proposition~\ref%
{prop:flat}(3) would give $c_{\xi }$ of infinite order.
\end{proof}

In the transversely flat models of Theorems~\ref{thm:main} and~\ref{thm:qr}%
, by contrast, $\hat{\eta}-du$ is basic on the universal cover $\mathbb{H}_{n}$, so $[d\hat{\eta}]_{B}=0$.

Combining these results with Theorem~\ref{thm:simplyconn} of the next
section, which holds for every Reeb type, we now prove Theorem~\ref{thm:qr}.

\begin{proof}[Proof of Theorem~\protect\ref{thm:qr}]
By Theorem~\ref{thm:simplyconn} below, the lifted Reeb flow on the universal
cover is a free proper $\mathbb{R}$-action. If the Reeb class $c_{\xi }$
had finite order $k$, its corresponding deck transformation would satisfy $%
\hat{\psi}_{kL}=\mathrm{id}$, contradicting freeness. Thus $c_{\xi }$ has
infinite order. Proposition~\ref{prop:qrinf}, which applies
Theorem~DZ to the regular covering development, makes $M$ transversely
flat. Proposition~\ref{prop:flat}(3) now gives 
\begin{equation*}
M\cong M_{A_{0},\ell _{0}}=\mathbb{H}_{n}/\langle \sigma _{A_{0},\ell _{0}}\rangle ,\qquad
A_{0}^{m}=I,\quad m\ell _{0}=L,
\end{equation*}%
where $m$ is the order of $A_{0}$ and $c_{\xi }$ has infinite order. The
lifted potential has zero Euclidean Hessian, so it is $\operatorname{Re}\langle
a,z\rangle +b$. Invariance under the generator is equivalent to $A_{0}a=a$.
The leaf orbifold is $\mathbb{C}^{n}/\langle A_{0}\rangle $. The orbit over $%
z$ has length $j\ell _{0}$, where $j$ is the least positive integer with $%
A_{0}^{j}z=z$. The action is regular exactly when $A_{0}=I$. The volume
estimate and converse are Proposition~\ref{prop:flat}(3). The final
exclusions follow from flatness and the infinite order of $c_{\xi }$.
\end{proof}

\section{Rigidity Theorem for Irregular Reeb Foliations}

\label{sec:open}

In this section we prove Theorems~\ref{TB} and~\ref{thmB}. The proof is
completed in Theorem~\ref{thm:finalreduction}. We first separate compactness
of saturated geometry from the existence of a complete development. Smooth
pointed compactness requires a bound on orbit-closure diameters. In
contrast, the development needed for rigidity exists for every soliton
considered here without a noncollapsing assumption (Theorem~\ref%
{thm:simplyconn}). The proof therefore does not require compactness along
arbitrary sequences with unbounded orbit closures.

\subsection{Transverse Tubes of Orbit Spaces and Equivariant Compactness}

\label{subsec:compact}

Condition \eqref{eq:noncollapsed} is a condition on the orbit space of the
closure of the Reeb flow, endowed with the push-forward of the Riemannian
measure.

\begin{lemma}
\label{lem:orbitspace} Let $(M,\xi,\eta,\Phi,g)$ be a complete Sasakian
manifold of torus type, let $X=M/H$ carry the quotient metric $%
d_{X}(Hx,Hy)=\min_{h\in H}d_{g}(hx,y)$, let $\varpi _{X}\colon M\rightarrow X
$ be the projection, and let $m=(\varpi _{X})_{\ast }\operatorname{vol}_{g}$. Then

\begin{enumerate}
\item for all $x\in M$ and $r>0$ 
\begin{equation*}
\mathcal{T}(x,r)=\varpi _{X}^{-1}\big(B_{X}(\varpi _{X}(x),r)\big),\qquad
\mu \big(\mathcal{T}(x,r)\big)=m\big(B_{X}(\varpi _{X}(x),r)\big).
\end{equation*}

\item $M$ is volume $\kappa $-noncollapsed if and only if 
\begin{equation*}
m(B_{X}(\bar{x},r))\geq \kappa r^{2n}
\end{equation*}%
whenever $|\mathrm{Rm}^{T}|\leq r^{-2}$ on $\varpi _{X}^{-1}(B_{X}(\bar{x}%
,r))$.
\end{enumerate}
\end{lemma}

\begin{proof}
Since $H$ is a compact group of isometries, $d_{X}$ is a metric which
induces the quotient topology. As $P_{x}=H\cdot x$, we have $d_{X}(\varpi
_{X}(x),\varpi _{X}(y))=d_{g}(P_{x},y)$, which gives the first identity; the
second is the definition of $m$. Finally $|\mathrm{Rm}^{T}|$ is invariant
under the Reeb flow, hence under $H$.
\end{proof}

\begin{remark}
\label{rem:orbitdev} (a) In the proper case the same statement holds with $%
X=Z$ and $m=\operatorname{vol}_{g_{Z}}$, by Definition~\ref{def:noncollapsed}. (b)
If $\mathrm{Ric}^{T}>0$ and $f$ has a critical point, then in the torus case
Theorem~\ref{thm:develop}(4) shows that the map which sends $G\hat{z}$ to
the $H$-orbit of the image in $M$ of a point over $\hat{z}$ is an isometry $%
\widehat{Z}/G\rightarrow X$, carrying the push-forward of $\ell _{0}\operatorname{%
vol}_{\hat{h}}$ to $m$ on balls. Volume $\kappa $-noncollapsing of $M$ is
therefore the noncollapsing of the metric measure space $\widehat{Z}/G$ at
the curvature scale of $\widehat{Z}$, and Theorem~\ref{thm:satKRS} below
shows that this cannot happen for a nonflat $\widehat{Z}$.
\end{remark}

For orbit closures of bounded diameter we have the following estimates.

\begin{lemma}
\label{lem:boundedorbit} Let $(M^{2n+1},\xi,\eta,\Phi,g,f)$ be a complete
gradient steady Sasaki--Ricci soliton of torus type with $B^{T}\geq 0$ and $%
C_{0}\leq K_{0}$ which is volume $\kappa $-noncollapsed below a scale $%
r_{0}\in (0,\infty ]$, and let $x\in M$ with $\operatorname{diam}_{g}(P_{x})\leq D$.
Then $\operatorname{vol}_{g}B(x,s)\geq v\,s^{2n+1}$ for $0<s\leq 1$, and $\operatorname{inj%
}_{g}(x)\geq i_{0}$, where $v,i_{0}>0$ depend only on $n$, $K_{0}$, $\kappa $%
, $r_{0}$ and $D$.
\end{lemma}

\begin{proof}
By Lemma~\ref{lem:boundedcurv} and \eqref{eq:cons}, $|\mathrm{Rm}^{T}|\leq
c(n)K_{0}$. As in the proof of Theorem~\ref{thm:qrcompact}, the structure
equations of a Sasakian manifold and O'Neill's formulas \cite{ON} for the
local Riemannian submersions onto the quotients of foliated charts express $%
\mathrm{Rm}_{g}$ through $\mathrm{Rm}^{T}$ and bounded algebraic expressions
in $g$, $\eta $ and $\Phi $. Hence $|\sec _{g}|\leq K_{1}(n,K_{0})$. By %
\eqref{eq:riccirel} and $\mathrm{Ric}^{T}\geq 0$, $\mathrm{Ric}_{g}\geq -2g$%
. Put $r_{2}=\min \{r_{0}/2,(1+c(n)K_{0})^{-1/2}\}$, so that %
\eqref{eq:noncollapsed} applies to every tube of radius $r_{2}$. Since $%
P_{x}\subset \overline{B(x,D)}$, we have $\mathcal{T}(x,r_{2})\subset
B(x,D+r_{2})$. Hence 
\begin{equation*}
\operatorname{vol}B(x,D+r_{2})\geq \kappa r_{2}^{2n}.
\end{equation*}%
Let $V(s)$ be the volume of a ball of radius $s$ in the simply connected $%
(2n+1)$-dimensional space form of curvature $-1/n$, so that $\mathrm{Ric}%
_{g}\geq 2n\cdot (-1/n)\,g$. The Bishop--Gromov inequality and $V(s)\geq
\omega _{2n+1}s^{2n+1}$ give 
\begin{equation*}
\operatorname{vol}B(x,s)\geq \omega _{2n+1}\kappa r_{2}^{2n}s^{2n+1}/V(D+r_{2})
\end{equation*}%
for $0<s\leq D+r_{2}$, and%
\begin{equation*}
\operatorname{vol}B(x,s)\geq \operatorname{vol}B(x,D+r_{2})\geq \kappa r_{2}^{2n}s^{2n+1}
\end{equation*}%
for $D+r_{2}<s\leq 1$. The injectivity radius bound follows from the
Cheeger--Gromov--Taylor estimate \cite{CGT}.
\end{proof}

We now prove the following equivariant compactness theorem.

\begin{theorem}
\label{thm:eqcompact} Let $(M_{k},\xi_{k},\eta_{k},\Phi_{k},g_{k},f_{k})$
be complete gradient steady Sasaki--Ricci solitons of torus type and
transverse dimension $n$, with $B^{T}\geq 0$ and constants $%
C_{0,k}\leq K_{0}$ in the identity \eqref{eq:cons}, which are volume $\kappa $-noncollapsed below a fixed
scale $r_{0}\in (0,\infty ]$. Let $H_{k}$ be the closure of the Reeb flow of 
$M_{k}$, and let $x_{k}\in M_{k}$ with $\operatorname{diam}(H_{k}\cdot x_{k})\leq D$%
. Then, after passing to a subsequence:

\begin{enumerate}
\item $(M_{k},g_{k},x_{k})$, together with $\xi _{k}$, $\eta _{k}$, $\Phi
_{k}$, $f_{k}-f_{k}(x_{k})$ and the flows $\phi _{t}^{k}$, $\psi _{s}^{k}$,
converges in the pointed $C^{\infty }$ Cheeger--Gromov sense to a complete
gradient steady Sasaki--Ricci soliton $(M_{\infty },\xi_{\infty},\eta_{\infty},\Phi_{\infty},g_{\infty},f_{\infty},x_{\infty})$ of torus
type with $B^{T}\geq 0$ and constant $\lim_{k}C_{0,k}$ in \eqref{eq:cons};

\item the groups $H_{k}$ converge, in the equivariant pointed
Gromov--Hausdorff sense of Fukaya and Yamaguchi \cite[Section~3]{FY92}, to a
compact abelian group $H_{\infty }$ of isometries of $M_{\infty }$ which
preserve $\xi _{\infty }$, $\eta _{\infty }$, $\Phi _{\infty }$ and $%
f_{\infty }$, contain the Reeb flow of $M_{\infty }$, and satisfy $\operatorname{diam%
}(H_{\infty }\cdot x_{\infty })\leq D$;

\item $M_{\infty }$ is \emph{$H_{\infty }$-saturated volume $\kappa $%
-noncollapsed below the scale $r_{0}$}: if $x\in M_{\infty }$, $r\in
(0,r_{0})$ and $|\mathrm{Rm}^{T}|\leq r^{-2}$ on $B^{H_{\infty
}}(x,r):=\{y:d(y,H_{\infty }\cdot x)<r\}$, then%
\begin{equation*}
\operatorname{vol}B^{H_{\infty }}(x,r)\geq \kappa r^{2n}.
\end{equation*}
\end{enumerate}

In particular, if $H_{\infty }$ is the closure of the Reeb flow of $%
M_{\infty }$, then $M_{\infty }$ is volume $\kappa $-noncollapsed below the
scale $r_{0}$.
\end{theorem}

\begin{proof}
(1) For $y\in B(x_{k},\rho )$ and $h\in H_{k}$ we have $d(y,hy)\leq 2\rho +D$%
, so the orbit closures of all points of $B(x_{k},\rho )$ have diameter at
most $D+2\rho $. By Lemma~\ref{lem:boundedorbit}, the injectivity radius of $%
g_{k}$ is bounded below on $B(x_{k},\rho )$ by $i_{0}(n,K_{0},\kappa
,r_{0},D+2\rho )$, and, as in the proof of Theorem~\ref{thm:qrcompact}, all
covariant derivatives of $\mathrm{Rm}_{g_{k}}$ are bounded in terms of $n$
and $K_{0}$. Hamilton's compactness theorem \cite{Ha95} gives a pointed $%
C^{\infty }$ limit; the convergence of the structure tensors, of the
normalized potentials and of the flows, and the limiting equations, are
obtained exactly as in the proof of Theorem~\ref{thm:qrcompact}, where the
hypothesis $\psi _{L}=\mathrm{id}$ was used only for the injectivity radius
and for the quasi-regularity of the limit. The limit is of torus type by (2).

(2) Let $\Psi _{k}\colon U_{k}\rightarrow M_{k}$ be the Cheeger--Gromov
embeddings, with $U_{k}$ exhausting $M_{\infty }$ and $\Psi _{k}(x_{\infty
})=x_{k}$. By \cite[Proposition~3.6]{FY92}, after passing to a subsequence $%
(M_{k},H_{k},x_{k})$ converges in the equivariant pointed Gromov--Hausdorff
sense to $(M_{\infty },H_{\infty },x_{\infty })$, where $H_{\infty }$ is a
closed subgroup of $\operatorname{Isom}(M_{\infty })$: every $h\in H_{\infty }$ is
the limit, uniformly on compact sets, of maps $\Psi _{k}^{-1}\circ
h_{k}\circ \Psi _{k}$ with $h_{k}\in H_{k}$, and every sequence $h_{k}\in
H_{k}$ with $\sup_{k}d(x_{k},h_{k}x_{k})<\infty $ has a subsequence for
which these maps converge to an element of $H_{\infty }$. In the smooth
Cheeger--Gromov charts this convergence is smooth on compact subsets, by the
normal-coordinate description of an isometry in terms of its value and
differential. Limits of commuting maps commute, so $H_{\infty }$ is abelian;
it contains $\psi _{s}^{\infty }=\lim_{k}\psi _{s}^{k}$; and it lies in the
compact set $\{h\in \operatorname{Isom}(M_{\infty }):d(x_{\infty },hx_{\infty })\leq
D\}$ \cite{MS}, so it is compact. Every $h\in H_{\infty }$ commutes with $%
\psi _{s}^{\infty }$, hence preserves $\xi _{\infty }$, and therefore also $%
\eta _{\infty }=g_{\infty }(\xi _{\infty },\cdot )$ and $\Phi _{\infty
}=\nabla \xi _{\infty }$. Since $f_{k}$ is basic, it is $H_{k}$-invariant,
and the locally uniform convergence of $f_{k}-f_{k}(x_{k})$ gives $f_{\infty
}\circ h=f_{\infty }$. The closure of the Reeb flow of $M_{\infty }$ is a
closed subgroup of the compact group $H_{\infty }$, so $M_{\infty }$ is of
torus type.

(3) Let $x\in M_{\infty }$ and $r\in (0,r_{0})$ with $|\mathrm{Rm}^{T}|\leq
r^{-2}$ on $B^{H_{\infty }}(x,r)$, let $r_{1}<r$, and choose $x_{k}^{\prime
}\in M_{k}$ with $\Psi _{k}^{-1}(x_{k}^{\prime })\rightarrow x$. The tubes $%
\mathcal{T}(x_{k}^{\prime },r_{1})$ lie in balls about $x_{k}$ of uniformly
bounded radius. We claim that $\Psi _{k}^{-1}(\mathcal{T}(x_{k}^{\prime
},r_{1}))\subset B^{H_{\infty }}(x,r)$ for large $k$. Otherwise, after
passing to a subsequence, there are $y_{k}\in \mathcal{T}(x_{k}^{\prime
},r_{1})$ and $h_{k}\in H_{k}$ with $d(y_{k},h_{k}x_{k}^{\prime })<r_{1}$
and $\Psi _{k}^{-1}(y_{k})\notin B^{H_{\infty }}(x,r)$; after passing to a
further subsequence, $\Psi _{k}^{-1}(y_{k})\rightarrow y$ and $\Psi
_{k}^{-1}\circ h_{k}\circ \Psi _{k}\rightarrow h\in H_{\infty }$, so that $%
d(y,hx)\leq r_{1}<r$, i.e., $y\in B^{H_{\infty }}(x,r)$, which is open; a
contradiction. The closure of $B^{H_{\infty }}(x,r)$ is compact, and $|%
\mathrm{Rm}^{T}|\leq r^{-2}$ on it by continuity. By the $C^{0}$ convergence
of the transverse curvature on compact sets, $|\mathrm{Rm}_{g_{k}}^{T}|\leq
r_{1}^{-2}$ on $\mathcal{T}(x_{k}^{\prime },r_{1})$ for large $k$, so%
\begin{equation*}
\operatorname{vol}\mathcal{T}(x_{k}^{\prime },r_{1})\geq \kappa r_{1}^{2n}
\end{equation*}%
by \eqref{eq:noncollapsed}. The convergence of the volume forms on compact
sets gives%
\begin{equation*}
\operatorname{vol}B^{H_{\infty }}(x,r)\geq \kappa r_{1}^{2n},
\end{equation*}%
and we let $r_{1}\uparrow r$.
\end{proof}

We conclude this subsection with an example showing that pointed compactness
fails for unbounded orbit closures.

\begin{example}
\label{thm:unboundedcounter} There is a complete transversely flat
irregular gradient steady Sasaki--Ricci soliton with constant potential
which is volume $\pi $-noncollapsed at all scales, but admits a sequence of
basepoints $x_{j}$ such that 
\begin{equation*}
\operatorname{inj}_{g}(x_{j})\longrightarrow 0,\qquad \operatorname{diam}_{g}(P_{x_{j}})%
\longrightarrow \infty .
\end{equation*}%
Its ambient curvature is uniformly bounded. Consequently the orbit-diameter
hypothesis in Theorem~\ref{thm:eqcompact} cannot be omitted, even for one
fixed soliton.

We first record the volume formula for a general screw quotient. In the
Heisenberg group of Proposition~\ref{prop:flat}, let $A\in U(n)$, $\ell >0$,
and, as in the Introduction,
\begin{equation*}
\sigma _{A,\ell }(u,z)=(u+\ell ,Az),\qquad M_{A,\ell }=\mathbb{H}_{n}/\langle
\sigma _{A,\ell }\rangle ,\qquad G=\overline{\{A^{j}:j\in \mathbb{Z}\}}.
\end{equation*}%
The action is free and properly discontinuous because a nonzero power of
$\sigma _{A,\ell }$ translates $u$ by a nonzero multiple of $\ell $. Thus $M_{A,\ell }$
is complete and transversely flat. The closure of its Reeb flow is the
compact abelian group $(\mathbb{R}\times G)/\langle (\ell ,A)\rangle $. The
preimage of the orbit closure through $x=[(u,z)]$ is $\mathbb{R}\times Gz$.
The distance to this saturated set is the Euclidean distance to $Gz$:
projection does not increase length, and a horizontal lift of a Euclidean
minimizing segment to $Gz$, starting at any prescribed point over the
initial point of the segment, ends in $\mathbb{R}\times Gz$. Since the
volume form is $du\wedge d\operatorname{vol}_{\mathbb{C}^{n}}$ and $[0,\ell
)\times \mathbb{C}^{n}$ is a fundamental domain, we obtain 
\begin{equation*}
\mu \bigl(\mathcal{T}(x,r)\bigr)=\ell \,\operatorname{vol}_{\mathbb{C}^{n}}\bigl(%
G\cdot B(z,r)\bigr)\geq \ell \omega _{2n}r^{2n}.
\end{equation*}%
This also gives $\lim_{r\rightarrow \infty }r^{-2n}\mu (\mathcal{T}%
(x,r))=\ell \omega _{2n}$, because $B(z,r)\subset G\cdot B(z,r)\subset
B(z,r+2|z|)$.

For the example, take $n=1$, $\ell =1$, and 
\begin{equation*}
\alpha =\sum_{k=1}^{\infty }10^{-k!},\qquad A=e^{-2\pi \sqrt{-1}\alpha }.
\end{equation*}%
The number $\alpha $ is irrational, so $G=U(1)$ and the Reeb closure is a
two-dimensional torus. Write $z=\rho e^{\sqrt{-1}\theta }$; then 
\begin{equation*}
\eta _{H}=du+\rho ^{2}d\theta ,\qquad g_{H}=d\rho ^{2}+\rho ^{2}d\theta
^{2}+(du+\rho ^{2}d\theta )^{2}.
\end{equation*}%
The orbit closure $P_{x}$ is the torus of constant radius $\rho =|z|$ when $%
\rho >0$, and the preceding volume formula becomes 
\begin{equation*}
\mu \bigl(\mathcal{T}(x,r)\bigr)=\pi \bigl((\rho +r)^{2}-\max \{\rho
-r,0\}^{2}\bigr)\geq \pi r^{2}.
\end{equation*}%
Since $\mathrm{Rm}^{T}=0$, this is the required noncollapsing inequality at
every radius. The ambient metric is locally the homogeneous metric $g_{H}$,
so its curvature is bounded independently of the basepoint.

For $j\geq 2$, put 
\begin{equation*}
q_{j}=10^{j!},\qquad \frac{p_{j}}{q_{j}}=\sum_{k=1}^{j}10^{-k!},\qquad
\varepsilon _{j}=q_{j}\alpha -p_{j}.
\end{equation*}%
Then $p_{j}$ is an integer and $0<\varepsilon _{j}<2q_{j}^{-j}$, whence $%
q_{j}\varepsilon _{j}\rightarrow 0$. Set 
\begin{equation*}
\rho _{j}^{2}=\frac{q_{j}}{2\pi \varepsilon _{j}},\qquad \hat{x}%
_{j}=(0,\rho _{j}),\qquad x_{j}=[\hat{x}_{j}].
\end{equation*}%
The curve 
\begin{equation*}
\widehat{c}_{j}(s)=\bigl(q_{j}s,\rho _{j}e^{-2\pi \sqrt{-1}\varepsilon
_{j}s}\bigr),\qquad 0\leq s\leq 1,
\end{equation*}%
joins $\hat{x}_{j}$ to $\sigma _{A,1}^{q_{j}}\hat{x}_{j}$. It is
horizontal, since $\eta _{H}(\dot{\widehat{c}}_{j})=q_{j}-2\pi \varepsilon
_{j}\rho _{j}^{2}=0$, and has length 
\begin{equation*}
L_{j}=2\pi \varepsilon _{j}\rho _{j}=\sqrt{2\pi q_{j}\varepsilon _{j}}%
\longrightarrow 0.
\end{equation*}%
Its projection is a noncontractible loop because its lift has distinct
endpoints. Therefore $\operatorname{inj}_{g}(x_{j})\leq L_{j}/2\rightarrow 0$.

Finally, the orbit diameters diverge in the ambient distance, not merely in
the induced torus metric. Indeed, an arclength parametrized
path of length at most $R$ in $\mathbb{H}_{1}$ starting at $(0,0)$ satisfies 
$|z|\leq R$ and 
\begin{equation*}
|u|\leq \int |\eta _{H}(\dot{c})|+\int |\operatorname{Im}(\bar{z}\dot{z})|\leq
R+R^{2}.
\end{equation*}%
Consequently $\operatorname{vol}B_{\mathbb{H}_{1}}((0,0),R)\leq 2\pi R^{2}(R+R^{2})
$. Homogeneity gives the same bound at every center, and a ball in the
quotient is the image of a ball in its Riemannian covering, so its volume
satisfies the same upper bound. If $D_{j}=\operatorname{diam}_{g}(P_{x_{j}})$, then $%
\mathcal{T}(x_{j},1)\subset B(x_{j},D_{j}+1)$ and, for $j$ large, 
\begin{equation*}
4\pi \rho _{j}=\mu \bigl(\mathcal{T}(x_{j},1)\bigr)\leq 2\pi
(D_{j}+1)^{3}(D_{j}+2)\leq 4\pi (D_{j}+1)^{4}.
\end{equation*}%
Thus $D_{j}\geq \rho _{j}^{1/4}-1\rightarrow \infty $. The vanishing
injectivity radii preclude smooth pointed Cheeger--Gromov convergence to a
complete three-dimensional manifold.
\end{example}

\subsection{Degenerate Transverse Ricci Curvature}

\label{subsec:degenerate}

The following global splitting holds for every Reeb type; its part (5)
gives the noncollapsing of the complementary leaf.

\begin{proposition}
\label{prop:globalsplit} Let $(M^{2n+1},\xi,\eta,\Phi,g,f)$ be a complete
simply connected gradient steady Sasaki--Ricci soliton with $B^{T}\geq 0$
which is not transversely flat, and suppose that $\mathrm{Ric}^{T}$ is
degenerate at some point. Let $N$, $k$, $h_{v}$ and $X_{v}$ be as in
Proposition~\ref{prop:heis}(1), let $\mathcal{P}$ be the space of
transversely parallel basic sections of $N $, with an orthonormal basis $%
v_{1},\dots ,v_{2k}$ such that $v_{j+k}=\Phi v_{j}$, identify $\mathcal{P}$
with $\mathbb{C}^{k}$, fix $x_{0}\in M$ and normalize $h_{v}(x_{0})=0$.

\begin{enumerate}
\item For $v\in \mathcal{P}$ the basic $1$-form $\alpha _{v}=g(v^{h},\cdot )$
is closed, so $\alpha _{v}=d\varphi _{v}$ for a unique basic function $%
\varphi _{v}$ with $\varphi _{v}(x_{0})=0$, linear in $v$. The map%
\begin{equation*}
\Theta =(\varphi _{v_{1}},\dots ,\varphi _{v_{2k}})\colon M\rightarrow 
\mathbb{R}^{2k}=\mathbb{C}^{k}
\end{equation*}%
is a submersion with 
\begin{equation*}
\ker d\Theta =N^{\perp }\oplus \mathbb{R}\xi ,
\end{equation*}%
and $\Theta \circ \exp (tX_{v})=\Theta +tv$.

\item $\Theta $ is surjective and its fibers are connected. They are exactly
the leaves of $N^{\perp }\oplus \mathbb{R}\xi $. In particular every leaf of 
$N^{\perp }\oplus \mathbb{R}\xi $ is a closed, properly embedded submanifold.

\item Let $\mathcal{B}=\Theta ^{-1}(0)$. The map $F\colon \mathbb{C}%
^{k}\times \mathcal{B}\rightarrow M$, $F(v,z)=\exp (X_{v})(z)$, is a
diffeomorphism with 
\begin{equation*}
\Theta (F(v,z))=v,\quad F^{\ast }\operatorname{vol}_{g}=\operatorname{vol}_{\mathbb{C}%
^{k}}\times \operatorname{vol}_{\mathcal{B}},\quad |\mathrm{Rm}^{T}|(F(v,z))=|%
\mathrm{Rm}_{\mathcal{B}}^{T}|(z).
\end{equation*}%
In particular $\mathcal{B}$ is simply connected.

\item $\psi _{s}(F(v,z))=F(v,\psi _{s}^{\mathcal{B}}(z))$, where $\psi ^{%
\mathcal{B}}$ is the Reeb flow of $\mathcal{B}$, and restriction to $%
\mathcal{B}$ is an isomorphism of topological groups from the closure $H$ of
the Reeb flow of $M$ onto the closure $H_{\mathcal{B}}$ of the Reeb flow of $%
\mathcal{B}$. Hence $M$ and $\mathcal{B}$ have the same Reeb type, with%
\begin{equation*}
\dim H=\dim H_{\mathcal{B}}\qquad \text{and}\qquad P_{F(v,z)}=F(\{v\}\times
P_{z}^{\mathcal{B}}).
\end{equation*}

\item If $M$ is volume $\kappa $-noncollapsed, then $\mathcal{B}$ is volume $%
\kappa /\omega _{2k}$-noncollapsed.
\end{enumerate}
\end{proposition}

\begin{proof}
(1) Clearly $\iota _{\xi }\alpha _{v}=0$, and, since $[\xi ,v^{h}]=0$ and $%
\nabla _{v^{h}}\xi =\Phi v^{h}$, 
\begin{equation*}
(\mathcal{L}_{\xi }\alpha _{v})(Y)=g(\nabla _{\xi }v^{h},Y)+g(v^{h},\nabla
_{Y}\xi )=g(\Phi v^{h},Y)+g(v^{h},\Phi Y)=0;
\end{equation*}%
so $\alpha _{v}$ is basic. On a foliated chart with local quotient $\pi
_{U}\colon U\rightarrow V$, $v^{h}$ is the horizontal lift of a parallel
vector field $\bar{v}$ on $V$, and $\alpha _{v}=\pi _{U}^{\ast }(\bar{v}%
^{\flat })$ is closed because $\nabla \bar{v}=0$. As $M$ is simply
connected, $\alpha _{v}=d\varphi _{v}$, and $\xi \varphi _{v}=\alpha
_{v}(\xi )=0$. Since $g(v_{i}^{h},v_{j}^{h})=g^{T}(v_{i},v_{j})=\delta _{ij}$%
, the differential $d\Theta =(\alpha _{v_{1}},\dots ,\alpha _{v_{2k}})$ has
rank $2k$ and kernel $N^{\perp }\oplus \mathbb{R}\xi $, $N$ being identified
with its horizontal lift, and it reads off the $N$-component of a vector
isometrically. Finally $X_{v}\varphi _{w}=\alpha _{w}(v^{h}-h_{v}\xi
)=g^{T}(v,w)$, which gives the last formula. The flow of $X_{v}$ preserves $%
g $, $\xi $, $\eta $ and $\Phi $, and it preserves $f$ up to an additive
constant, since $X_{v}f$ is constant (Proposition~\ref{prop:heis}(1)). Hence
it preserves $\operatorname{Hess}^{T}f=-\mathrm{Ric}^{T}$, so $N$ and $N^{\perp }$%
, and it maps leaves of $N^{\perp }\oplus \mathbb{R}\xi $ to leaves.
Moreover it fixes $w^{h}$ for every $w\in \mathcal{P}$: $[X_{v},X_{w}]$ is a
constant multiple of $\xi $, so $\exp (tX_{v})_{\ast }X_{w}-X_{w}$ is a
multiple of $\xi $, and $\exp (tX_{v})_{\ast }w^{h}$ is horizontal because
the flow preserves $\eta $.

(2), (3) The connected components of the fibers of $\Theta $ are the leaves
of $N^{\perp }\oplus \mathbb{R}\xi $: a leaf is connected and $\Theta $ is
constant on it, and a connected integral manifold lies in a leaf. Let $%
\mathcal{B}_{0}$ be the leaf through $x_{0}$; it is a component of the
closed submanifold $\Theta ^{-1}(0)$, hence closed in $M$. Define $F$ on $%
\mathbb{C}^{k}\times \mathcal{B}_{0}$. By (1), $\Theta (F(v,z))=v$, so $F$
is injective: $F(v,z)=F(v^{\prime },z^{\prime })$ forces $v=v^{\prime }$,
and then $z=z^{\prime }$. For $w\in \mathbb{C}^{k}$ and $Y\in T_{z}\mathcal{B%
}_{0}$ we have $d\Theta (dF(w,0))=w$, while $dF(0,Y)=d\exp (X_{v})Y$ lies in 
$\ker d\Theta =N^{\perp }\oplus \mathbb{R}\xi $. As $\exp (X_{v})$ is an
isometry, $dF(0,\cdot )$ maps $T_{z}\mathcal{B}_{0}$ isometrically onto $%
N^{\perp }\oplus \mathbb{R}\xi $. With respect to the orthogonal splitting $%
TM=N\oplus (N^{\perp }\oplus \mathbb{R}\xi )$, the matrix of $dF$ is
therefore block lower triangular with the identity of $\mathbb{C}^{k}$ and
an orthogonal map on the diagonal. So $dF$ is invertible with Jacobian $1$, $%
F$ is a local diffeomorphism, and $F^{\ast }\operatorname{vol}_{g}=\operatorname{vol}_{%
\mathbb{C}^{k}}\times \operatorname{vol}_{\mathcal{B}_{0}}$. The image of $F$ is
open. It is also closed: if $F(v_{j},z_{j})\rightarrow y$, then $%
v_{j}=\Theta (F(v_{j},z_{j}))\rightarrow \Theta (y)=:v$. Hence $z_{j}=\exp
(-X_{v_{j}})(F(v_{j},z_{j}))\rightarrow \exp (-X_{v})(y)=:z$ by continuous
dependence of flows on parameters, $z\in \mathcal{B}_{0}$ because $\mathcal{B%
}_{0}$ is closed and $y=F(v,z)$. As $M$ is connected, $F$ is a
diffeomorphism. Consequently $\Theta ^{-1}(v)=\exp (X_{v})(\mathcal{B}_{0})$
is connected for every $v$, which proves (2) and $\mathcal{B}=\mathcal{B}%
_{0} $.

The transverse curvature is invariant under the automorphisms $\exp (X_{v})$%
, and at points of $\mathcal{B}$ the local product structure of Lemma~\ref%
{lem:smp} shows that $\mathrm{Rm}^{T}$ is the transverse curvature of $%
\mathcal{B}$ extended by zero. Finally $\mathcal{B}$ is homotopy equivalent
to $M$.

(4) $[X_{v},\xi ]=0$ gives $\psi _{s}\circ \exp (X_{v})=\exp (X_{v})\circ
\psi _{s}$, and $\psi _{s}$ preserves $\Theta $, hence $\mathcal{B}$. If $%
h\in H$ is the limit, uniformly on compact sets, of maps $\psi _{s_{j}}$,
then $h$ commutes with all $\exp (X_{v})$, preserves $\mathcal{B}$, and $%
h=F\circ (\mathrm{id}\times h|_{\mathcal{B}})\circ F^{-1}$. Conversely, if $%
\psi _{s_{j}}^{\mathcal{B}}$ converges uniformly on compact subsets of $%
\mathcal{B}$, then $\psi _{s_{j}}=F\circ (\mathrm{id}\times \psi _{s_{j}}^{%
\mathcal{B}})\circ F^{-1}$ converges uniformly on compact subsets of $M$.
Hence $h\mapsto h|_{\mathcal{B}}$ is an isomorphism of topological groups $%
H\rightarrow H_{\mathcal{B}}$, and the remaining assertions follow.

(5) In the proper case, the complete simply connected leaf space splits as $%
\mathbb{C}^{k}\times Z_{\mathcal{B}}$ by the de~Rham decomposition theorem
\cite[Chapter~IV, Section~6]{KN1}, \cite{Wu}; the factor $Z_{\mathcal{B}}$ may be identified with
$\pi (\mathcal{B})$, which by (4) is the leaf space of $\mathcal{B}$, and tube
volumes are volumes of balls in the leaf spaces. A ball of radius $r$ about $(v,z)$ lies in the product of the
balls of radius $r$ about $v$ and $z$, and its curvature is that of $Z_{%
\mathcal{B}}$. Hence, if $|\mathrm{Rm}_{Z_{\mathcal{B}}}|\leq r^{-2}$ on $%
B_{Z_{\mathcal{B}}}(z,r)$, then $\kappa r^{2n}\leq \operatorname{vol}%
B((v,z),r)\leq \omega _{2k}r^{2k}\operatorname{vol}B_{Z_{\mathcal{B}}}(z,r)$,
which is the assertion. Thus assume torus type. Then $P_{x}=P_{x}^{\mathcal{B%
}}$ is compact by (4). Let $x\in \mathcal{B}$, $r>0$, $y\in \mathcal{T}(x,r)$%
, and let $\sigma \colon \lbrack 0,T]\rightarrow M$, $T<r$, be a unit-speed
minimizing geodesic from the compact set $P_{x}=P_{x}^{\mathcal{B}}\subset 
\mathcal{B}$ to $y$. It is orthogonal to $P_{x}$, which contains the Reeb
orbit of $\sigma (0)$, so it is horizontal, and its transverse velocity is $%
\nabla ^{T}$-parallel. Hence $g(\dot{\sigma},v_{j}^{h})$ is constant, i.e., $%
\dot{\sigma}=A^{h}+n(t)$ with $A\in \mathbb{C}^{k}$, $|A|\leq 1$ and $%
n(t)\in N^{\perp }$, and $\Theta (\sigma (t))=tA$. Put $\beta (t)=\exp
(-tX_{A})(\sigma (t))$. Then $\Theta (\beta (t))=0$, so $\beta $ lies in $%
\mathcal{B}$, and by the last paragraph of the proof of (1) 
\begin{equation*}
\dot{\beta}(t)=d\exp (-tX_{A})\dot{\sigma}(t)-X_{A}(\beta (t))=d\exp
(-tX_{A})\,n(t)+h_{A}(\beta (t))\,\xi .
\end{equation*}%
Let $b$ solve $b^{\prime }=-h_{A}(\beta )$, $b(0)=0$. The curve $\beta _{1}%
(t)=\psi _{b(t)}(\beta (t))$ lies in $\mathcal{B}$, is horizontal, starts at $%
\sigma (0)\in P_{x}$ and has speed $|n(t)|\leq 1$. Hence $\beta _{1}(T)$,
and therefore $\beta (T)=\psi _{-b(T)}(\beta _{1}(T))$, lies in the tube $%
\mathcal{T}_{\mathcal{B}}(x,r)$ of $\mathcal{B}$, and $y=\exp (TX_{A})(\beta
(T))=F(TA,\beta (T))$ with $|TA|<r$. Therefore by (3), 
\begin{equation*}
\mathcal{T}(x,r)\subset F\big(B^{\mathbb{C}^{k}}(0,r)\times \mathcal{T}_{%
\mathcal{B}}(x,r)\big),\qquad \mu \big(\mathcal{T}(x,r)\big)\leq \omega
_{2k}r^{2k}\mu _{\mathcal{B}}\big(\mathcal{T}_{\mathcal{B}}(x,r)\big).
\end{equation*}%
If $|\mathrm{Rm}_{\mathcal{B}}^{T}|\leq r^{-2}$ on $\mathcal{T}_{\mathcal{B}%
}(x,r)$, then $|\mathrm{Rm}^{T}|\leq r^{-2}$ on $F(\mathbb{C}^{k}\times 
\mathcal{T}_{\mathcal{B}}(x,r))\supset \mathcal{T}(x,r)$ by (3), and %
\eqref{eq:noncollapsed} for $M$ gives 
\begin{equation*}
\mu _{\mathcal{B}}(\mathcal{T}_{\mathcal{B}}(x,r))\geq (\kappa /\omega
_{2k})\,r^{2(n-k)}.
\end{equation*}
\end{proof}

\subsection{Properness of the Lifted Reeb Flow}

\label{subsec:simply}

We can now prove the properness of the lifted Reeb flow; no volume
noncollapsing assumption is needed.

\begin{theorem}
\label{thm:simplyconn}\label{thm:properliftall} Let $(M^{2n+1},\xi,\eta,\Phi,g,f)$ be a complete gradient steady Sasaki--Ricci soliton with $%
B^{T}\geq 0$. Then the Reeb flow on the universal cover $\widehat{M}$
is a free proper $\mathbb{R}$-action. In particular:

\begin{enumerate}
\item a simply connected soliton in this class is of proper type;

\item $\widehat{Z}=\widehat{M}/\mathbb{R}$ is a complete simply connected K%
\"ahler manifold carrying the induced steady soliton;

\item $\widehat{M}\cong \mathbb{R}\times \widehat{Z}$ as a principal
bundle, with $\hat{\eta}=du+\hat{\pi}^{\ast }A$ and $dA=2\hat{\omega}$; in
particular $[d\hat{\eta}]_{B}=0$;

\item if $M$ is of torus type, its orbit rank
(Proposition~\ref{prop:orbitclass}) is positive.
\end{enumerate}
\end{theorem}

\begin{proof}
It suffices first to treat a simply connected $M$. If $\mathrm{Rm}^{T}\equiv
0$, Tanno's theorem identifies $M$ with $\mathbb{H}_{n}$, whose Reeb
translations form a free proper $\mathbb{R}$-action. Otherwise $R^{T}>0$ and
Lemma~\ref{lem:smp} gives a transverse Ricci kernel of constant complex rank 
$k<n$.

(1) If $k=0$, Theorem~\ref{thm:equilexist} supplies an equilibrium leaf.
Were $M$ of torus type, Theorem~\ref{thm:develop}(1),(2) would give $\pi
_{1}(M)\cong \mathbb{Z}$, a contradiction. The Reeb alternatives therefore
make $M$ proper.

If $k>0$, use only parts (1)--(4) of Proposition~\ref{prop:globalsplit}.
They give $M\cong \mathbb{C}^{k}\times \mathcal{B}$, with $\mathcal{B}$
complete and simply connected, $B_{\mathcal{B}}^{T}\geq 0$ and $\mathrm{Ric}%
_{\mathcal{B}}^{T}>0$. The preceding argument makes $\mathcal{B}$ proper.
Under this diffeomorphism the Reeb action is $(v,z)\mapsto (v,\psi _{s}^{%
\mathcal{B}}z)$, so it is proper and free on $M$ as well. This proves (1).

(2), (3) Apply this conclusion to the complete universal cover of the
original soliton. Lemma~\ref{lem:regular} gives the complete smooth K\"ahler
quotient. A principal $\mathbb{R}$-bundle is trivial. The homotopy sequence
makes its base simply connected. In a global fiber coordinate $u$, the form $%
\hat{\eta}-du=\hat{\pi}^{\ast }A$ is basic.

(4) Finally, Proposition~\ref{prop:orbitclass}(2),(3) identifies properness
of the lifted Reeb flow in the torus case with positive orbit rank.
\end{proof}

\begin{remark}
\label{rem:finiteorder} Combined with Proposition~\ref{prop:finiteorder},
part (1) also shows that the Reeb class $c_{\xi }$ of every complete
quasi-regular gradient steady Sasaki--Ricci soliton with $B^{T}\geq 0$ has
infinite order: if $c_{\xi }$ had finite order, the lifted Reeb flow would
be periodic. In particular, the Reeb class in Theorem~\ref{thm:qr}
automatically has infinite order.
\end{remark}

\subsection{Saturated Noncollapsing at an Equilibrium Point}

\label{subsec:satKRS}

In this subsection we prove that a complete steady K\"ahler--Ricci soliton
with nonnegative bisectional curvature, positive Ricci curvature and an
equilibrium point cannot satisfy both saturated volume conditions
\textup{(WSN)} and \textup{(LNC)} for a compact abelian group of holomorphic
isometries preserving the potential (Theorem~\ref{thm:satKRS}). Together
with Theorem~\ref{thm:develop}, this proves Theorem~\ref{TB} when
$B^T\geq0$ and $\mathrm{Ric}^T>0$, for every Reeb type and in every
transverse dimension: Theorem~\ref{thm:equilexist} supplies the required
critical point (compare Remark~\ref{rem:orbitdev}(b)). The argument is an
equivariant version of the proof
of Theorem~DZ in \cite{DZ20}. We use global holomorphic coordinates, chosen $K$-equivariantly in
Lemma~\ref{lem:poincare} (compare the local linearization and the global
Poincar\'e coordinates of Bryant \cite[Proposition~6 and Section~4]{Bry}).
On their coordinate axes the Killing field $J\nabla f$ has periodic orbits
(compare Cao and Hamilton \cite{CH00}). These orbits prevent the curvature
from decaying along the axes, while limits along the axes split off a flat
factor and transmit noncollapsing to a soliton of lower dimension. The
feature used here is that on each coordinate axis the symmetry orbits lie in
periodic orbits of $J\nabla f$ of uniformly bounded length. Saturated volume
bounds therefore give ordinary ball-volume bounds after a controlled
enlargement of the radius, both along the axes and on neighborhoods of
bounded size. These are the bounds needed for the pointed limits.

\medskip \noindent \textbf{Setting.} Throughout this subsection $(Z,h,J,f)$
is a complete gradient steady K\"ahler--Ricci soliton of complex dimension 
$m\geq 1$, i.e., $\mathrm{Ric}+\operatorname{Hess}f=0$, with $\mathrm{Ric}>0$,
nonnegative bisectional curvature and a critical point $o$ of $f$. We
collect the facts that will be used. They are proved as in Lemmas~\ref%
{lem:boundedcurv}, \ref{lem:mono}, \ref{lem:cons} and Theorem~\ref%
{thm:develop}(1),(2), whose proofs apply to $Z$ as well.

\begin{enumerate}
\item[(F1)] $R+|\nabla f|^{2}\equiv C_{0}$ and $\nabla R=2\mathrm{Ric}%
(\nabla f,\cdot )$. Moreover $0\leq \mathrm{Ric}\leq R\,h$, $|\mathrm{Ric}%
|\leq R$, $|\mathrm{Rm}|\leq c(m)R$ and $R>0$. Hence $C_{0}=R(o)=\max R>0$, $%
|\nabla f|\leq \sqrt{C_{0}}$, and 
\begin{equation*}
|\mathrm{Rm}|\leq \Lambda _{0}:=c(m)C_{0},\qquad |\nabla \log R|\leq 2\sqrt{%
C_{0}}.
\end{equation*}

\item[(F2)] $o$ is the unique critical point of $f$, $f<f(o)$ on $Z\setminus
\{o\}$, and $f(x)\leq f(o)-c_{0}d(x,o)+c_{0}$ for some $c_{0}>0$. In
particular the superlevel sets of $f$ are compact.

\item[(F3)] The flow $\phi _{t}$ of $\nabla f$ is complete and consists of
biholomorphisms, $t\mapsto R(\phi _{t}(x))$ is nondecreasing, and $\phi
_{t}(x)\rightarrow o$ as $t\rightarrow +\infty $ for every $x$.

\item[(F4)] $Y:=J\nabla f$ is a holomorphic Killing field with $|Y|=|\nabla
f|$, $\nabla Y=-J\circ \mathrm{Ric}$ and $[Y,\nabla f]=0$. It preserves $f$,
and its flow $\exp (sY)$ fixes $o$.

\item[(F5)] The eternal flow $h(t)=\phi _{t}^{\ast }h$ has the same global
curvature bound for every $t\in \mathbb{R}$. Shi's estimates \cite{Sh} on $%
[-1,0]$ therefore bound every covariant derivative of $\mathrm{Rm}$ on $Z$
at time zero.
\end{enumerate}

For (F4): $\mathcal{L}_{Y}h=0$ because $\operatorname{Hess}f$ is $J$-invariant,
and $Yf=\langle J\nabla f,\nabla f\rangle =0$. Since $\nabla f$ is real
holomorphic, $[Y,\nabla f]=-J[\nabla f,\nabla f]=0$.

We now define saturated noncollapsing.

\begin{definition}
\label{def:SN} Let $(Z,h)$ be a complete K\"ahler manifold of complex
dimension $m$, and let $G$ be a compact group of isometries of $Z$.
Then $G\cdot B(z,r)=B(G\cdot z,r)$.

\begin{enumerate}
\item $(Z,G)$ is \emph{saturated $\kappa $-noncollapsed}, \textup{(SN$%
_{\kappa }$)}, if 
\begin{equation*}
\operatorname{vol}(G\cdot B(z,r))\geq \kappa r^{2m}
\end{equation*}%
for every $z\in Z$ and every $r>0$ such that
$|\mathrm{Rm}|\leq r^{-2}$ on $B(z,r)$.

\item $(Z,G)$ is \emph{saturated noncollapsed at large scales}, \textup{(WSN)%
}, if there are $\kappa >0$ and $s_{\ast }\geq 0$ such that 
\begin{equation*}
\operatorname{vol}(G\cdot B(z,r))\geq \kappa r^{2m}
\end{equation*}%
for every $z\in Z$ and every $r>0$ with $r\geq s_\ast$ such that
$|\mathrm{Rm}|\leq r^{-2}$ on $B(z,r)$.

\item $(Z,G)$ is \emph{saturated noncollapsed at a fixed scale}, \textup{%
(LNC)}, if there are $r_{1},v_{1}>0$ such that 
\begin{equation*}
\operatorname{vol}(G\cdot B(z,r_{1}))\geq v_{1}
\end{equation*}%
for every $z\in Z$.
\end{enumerate}
\end{definition}

By (F1) above, $|\mathrm{Rm}|\leq r_{0}^{-2}$ on $Z$ for $r_{0}=\Lambda
_{0}^{-1/2}$, so \textup{(SN$_{\kappa }$)} implies \textup{(WSN)} with $%
s_{\ast }=0$ and \textup{(LNC)} with $r_{1}=r_{0}$, $v_{1}=\kappa r_{0}^{2m}$%
. If $G\subset G^{\prime }$, each of the three conditions for $G$ implies
the same condition for $G^{\prime }$, with the same constants.

The main result of this subsection is the following theorem.

\begin{theorem}
\label{thm:satKRS} Let $(Z,h,J,f)$ be as in the Setting, and let $G$ be a
compact abelian group of holomorphic isometries of $Z$ which fix $o$ and
preserve $f$. Then $(Z,G)$ does not satisfy both \textup{(WSN)} and \textup{%
(LNC)}. In particular $(Z,G)$ is not saturated $\kappa $-noncollapsed for
any $\kappa >0$.
\end{theorem}

The particular case $G=\{1\}$ is the case of Theorem~DZ in which $f$ has a
critical point. The proof, by induction on $m$, occupies the rest of this
subsection.

We first introduce the equivariant Poincar\'e coordinates.

\begin{lemma}
\label{lem:poincare} Let $K$ be a compact abelian group of holomorphic
isometries of $Z$ which fix $o$, preserve $f$ and contain the flow of $Y$.
Let $0<\lambda _{1}\leq \dots \leq \lambda _{m}$ be the eigenvalues of $%
\mathrm{Ric}_{o}$, regarded as a Hermitian endomorphism of $(T_{o}Z,J)$.
Then there are a biholomorphism $\Psi \colon Z\rightarrow \mathbb{C}^{m}$
with $\Psi (o)=0$ and characters $\chi _{1},\dots ,\chi _{m}\colon
K\rightarrow U(1)$ such that for all $w\in \mathbb{C}^{m}$, $t,s\in \mathbb{R%
}$ and $k\in K$ 
\begin{gather*}
\Psi \circ \phi _{t}\circ \Psi ^{-1}(w)=\big(e^{-\lambda _{1}t}w_{1},\dots
,e^{-\lambda _{m}t}w_{m}\big), \\
\Psi \circ \exp (sY)\circ \Psi ^{-1}(w)=\big(e^{-\sqrt{-1}\lambda
_{1}s}w_{1},\dots ,e^{-\sqrt{-1}\lambda _{m}s}w_{m}\big), \\
\Psi \circ k\circ \Psi ^{-1}(w)=\big(\chi _{1}(k)w_{1},\dots ,\chi
_{m}(k)w_{m}\big).
\end{gather*}
\end{lemma}

\begin{proof}
An isometry fixing $o$ is determined by its differential at $o$, so the
isotropy representation $\rho \colon K\rightarrow U(T_{o}Z)$ is faithful.
Its image $\rho (K)$ commutes with $\mathrm{Ric}_{o}$, since $K$ preserves $h
$ and fixes $o$. As $\mathrm{Ric}$ is $J$-invariant, $\mathrm{Ric}_{o}$ is
Hermitian, so there is a unitary basis $e_{1},\dots ,e_{m}$ of $T_{o}Z$ with 
\begin{equation*}
\mathrm{Ric}_{o}e_{j}=\lambda _{j}e_{j}\qquad \text{and}\qquad \rho
(k)e_{j}=\chi _{j}(k)e_{j}
\end{equation*}%
for characters $\chi _{j}$. We identify $T_{o}Z$ with $\mathbb{C}^{m}$ by
this basis.

(i) \emph{Local linearization.} Let $E$ be a holomorphic chart on a ball $%
B(o,\delta _{1})$, which is $K$-invariant, with $E(o)=0$ and $dE(o)=\mathrm{%
id}$, and put%
\begin{equation*}
\Psi _{0}(z)=\int_{K}\rho (k)^{-1}E(kz)\,dk
\end{equation*}%
with Haar measure of mass one. Then $\Psi _{0}$ is holomorphic, $\Psi
_{0}(kz)=\rho (k)\Psi _{0}(z)$, and $d\Psi _{0}(o)=\mathrm{id}$ (Bochner 
\cite{Bo45}). Hence $\Psi _{0}$ is injective on some ball $B(o,\delta _{0})$%
. By (F2) and the concavity of $f$ along geodesics from $o$, the set $%
U=\{f>f(o)-\varepsilon \}$ lies in $B(o,\delta _{0})$ for small $\varepsilon
>0$; moreover $U$ is $K$-invariant, and it is forward invariant under $\phi
_{t}$ by (F3). Since the flow of $Y$ lies in $K$, $\Psi _{0}$ conjugates it
on $U$ to the linear flow $\exp (sA)$ with $A=\nabla Y(o)=-J\mathrm{Ric}_{o}$
by (F4). As $\Psi _{0}$ is holomorphic and $\nabla f=-JY$, it conjugates $%
\nabla f$ on $U$ to the linear field 
\begin{equation*}
v\mapsto -J(-J\mathrm{Ric}_{o}v)=-\mathrm{Ric}_{o}v.
\end{equation*}%
Hence 
\begin{equation*}
\Psi _{0}(\phi _{\tau }y)=e^{-\tau \mathrm{Ric}_{o}}\Psi _{0}(y)\qquad (y\in
U,\ \tau \geq 0).
\end{equation*}

(ii) \emph{Globalization.} For $z\in Z$ choose $t\geq 0$ with $\phi
_{t}(z)\in U$, which is possible by (F3), and put 
\begin{equation*}
\Psi (z)=e^{t\mathrm{Ric}_{o}}\Psi _{0}(\phi _{t}(z)).
\end{equation*}%
By the last identity this does not depend on $t$. The map $\Psi $ is holomorphic,
since the $\phi _{t}$ are biholomorphisms. It is injective: if $\Psi
(z)=\Psi (z^{\prime })$, choose $t$ with $\phi _{t}(z),\phi _{t}(z^{\prime
})\in U$, then $\Psi _{0}(\phi _{t}z)=\Psi _{0}(\phi _{t}z^{\prime })$, so $%
z=z^{\prime }$. It is surjective: given $v$, choose $t$ with $e^{-t\mathrm{%
Ric}_{o}}v\in \Psi _{0}(U)$ and $y\in U$ with $\Psi _{0}(y)=e^{-t\mathrm{Ric}%
_{o}}v$; then $\Psi (\phi _{-t}y)=v$. By construction $\Psi \circ \phi
_{\tau }=e^{-\tau \mathrm{Ric}_{o}}\circ \Psi $, and since $K$ commutes with 
$\phi _{t}$ and $\rho (k)$ commutes with $\mathrm{Ric}_{o}$, $\Psi \circ
k=\rho (k)\circ \Psi $. Since $Y=J\nabla f$ and $\Psi $ is holomorphic, $%
\Psi $ conjugates the flow of $Y$ to $\exp (-sJ\mathrm{Ric}_{o})$, which
acts on the $j$-th coordinate by $e^{-\sqrt{-1}\lambda _{j}s}$.
\end{proof}

We next study the curvature along the coordinate axes.

\begin{lemma}
\label{lem:axes} In the situation of Lemma~\ref{lem:poincare}, let $%
E_{j}=\Psi ^{-1}(\mathbb{C}e_{j})$, $T_{j}=2\pi /\lambda _{j}$ and $\ell
_{j}=T_{j}\sqrt{C_{0}}$.

\begin{enumerate}
\item $E_{j}$ is a closed complex curve invariant under $\phi _{t}$, $\exp
(sY)$ and $K$. For $p\in E_{j}$ the curve $s\mapsto \exp (sY)p$, $0\leq
s\leq T_{j}$, is closed, has length at most $\ell _{j}$, and contains $%
K\cdot p$. Consequently%
\begin{equation*}
d(kq,q)\leq \ell _{j}+2d(q,E_{j})
\end{equation*}%
for all $k\in K$ and $q\in Z$.

\item For $p\in E_{j}\setminus \{o\},$ the limit 
\begin{equation*}
C_{j}:=\lim_{t\rightarrow -\infty }R(\phi _{t}(p))
\end{equation*}%
exists, does not depend on $p$, and satisfies 
\begin{equation*}
0\leq C_{j}\leq R(p)<C_{0}.
\end{equation*}
\end{enumerate}
\end{lemma}

\begin{proof}
(1) Invariance is clear from Lemma~\ref{lem:poincare}. On $E_{j}$ the flow
of $Y$ acts by $w_{j}\mapsto e^{-\sqrt{-1}\lambda _{j}s}w_{j}$, which has
period $T_{j}$ and runs through all of $U(1)$; an element $k\in K$ acts by $%
\chi _{j}(k)\in U(1)$, so $kp=\exp (sY)p$ for a suitable $s\in \lbrack
0,T_{j})$. The length bound follows from $|Y|\leq \sqrt{C_{0}}$. If $p\in
E_{j}$ is a point nearest to $q$, then $d(kq,q)\leq
d(kq,kp)+d(kp,p)+d(p,q)\leq 2d(q,E_{j})+\ell _{j}$.

(2) By (F3) the limit exists and $C_{j}\leq R(p)$, and $R(p)=C_{0}-|\nabla
f|^{2}(p)<C_{0}$ by (F1), (F2). The set $E_{j}\setminus \{o\}$ is a single
orbit of the commuting flows $\phi _{\tau }$ and $\exp (sY)$; the latter are
isometries commuting with $\phi _{t}$, and replacing $p$ by $\phi _{\tau
}(p) $ shifts $t$, so the limit does not depend on $p$.
\end{proof}

\begin{proposition}
\label{prop:nondecay} Let $G$ be as in Theorem~\ref{thm:satKRS}, let $K$ be
the closure in $\operatorname{Isom}(Z)$ of the group generated by $G$ and the flow
of $Y$, and let $\Psi $, $E_{j}$ and $C_{j}$ be as in Lemmas~\ref%
{lem:poincare} and~\ref{lem:axes}. If $(Z,G)$ satisfies \textup{(WSN)}, then 
$C_{j}>0$ for every $j$.
\end{proposition}

\begin{proof}
Here $K$ is a compact abelian group of holomorphic isometries fixing $o$ and
preserving $f$, because $G$ commutes with the flow of $Y$ and the isotropy
group of $o$ is compact \cite{MS}; it contains the flow of $Y$, and \textup{%
(WSN)} holds for $K$ with the same constants. Suppose that $C_{j}=0$, fix $%
p\in E_{j}\setminus \{o\}$, and let $p_{k}=\phi _{t_{k}}(p)$ with $%
t_{k}\rightarrow -\infty $, so that $\varepsilon _{k}:=R(p_{k})\rightarrow 0$
and $p_{k}\in E_{j}$.

(i) \emph{Curvature scale.} Put $s_{k}=\log (1/\varepsilon _{k})/(4\sqrt{%
C_{0}})$. By (F1), $R\leq \varepsilon _{k}e^{2\sqrt{C_{0}}d(\cdot
,p_{k})}\leq \varepsilon _{k}^{1/2}$ on $B(p_{k},s_{k})$, so $|\mathrm{Ric}%
|\leq \varepsilon _{k}^{1/2}$ and $|\mathrm{Rm}|\leq c(m)\varepsilon
_{k}^{1/2}\leq s_{k}^{-2}$ for $k$ large.

(ii) \emph{Noncollapsing at $p_{k}$.} For $k$ large, $s_{k}\geq \max
\{s_{\ast },\ell _{j}\}$, and \textup{(WSN)} gives 
\begin{equation*}
\operatorname{vol}(K\cdot B(p_{k},s_{k}))\geq \kappa s_{k}^{2m}.
\end{equation*}%
By Lemma~\ref{lem:axes}(1), $K\cdot B(p_{k},s_{k})=B(K\cdot
p_{k},s_{k})\subset B(p_{k},s_{k}+\ell _{j})\subset B(p_{k},2s_{k})$, so the
Bishop--Gromov inequality gives%
\begin{equation*}
\operatorname{vol}B(p_{k},s_{k}/2)\geq 4^{-2m}\kappa s_{k}^{2m}.
\end{equation*}%
The metrics $s_{k}^{-2}h$ satisfy $|\sec |\leq 1$ on the unit ball about $%
p_{k}$ and give the ball of radius $\frac{1}{2}$ volume at least $%
4^{-2m}\kappa $. By Cheeger--Gromov--Taylor \cite{CGT},%
\begin{equation*}
\operatorname{inj}(p_{k})\geq i_{0}s_{k}
\end{equation*}%
with $i_{0}=i_{0}(m,\kappa )>0$. Decrease $i_{0}$ if necessary so that $%
i_{0}\leq \tfrac{1}{2}$; the normal-coordinate ball used below is then
contained in the region of the curvature estimate.

(iii) \emph{A closed almost straight curve.} Let $c_{k}(s)=\exp (sY)p_{k}$, $%
0\leq s\leq T_{j}$. By Lemma~\ref{lem:axes}(1) it is closed and lies in $%
B(p_{k},\ell _{j})$, and $i_{0}s_{k}>\ell _{j}$ for $k$ large. Let $x=\exp
_{p_{k}}^{-1}$ on $B(p_{k},i_{0}s_{k})$, $V=Y(p_{k})$, so that $%
|V|^{2}=C_{0}-\varepsilon _{k}$, and $u=\langle x,V\rangle $. For $q\in
B(p_{k},\ell _{j})$ let $P_{q}$ be parallel transport along the radial
geodesic from $p_{k}$ to $q$. Since $|\nabla Y|=|\mathrm{Ric}|\leq
\varepsilon _{k}^{1/2}$ on $B(p_{k},s_{k})$, we have $|Y(q)-P_{q}V|\leq \ell
_{j}\varepsilon _{k}^{1/2}$. Since $|\sec |\leq \Lambda
_{k}:=c(m)\varepsilon _{k}^{1/2}$, the Jacobi equation and its integral form
give $\Vert d(\exp _{p_{k}})_{v}-P_{\exp v}\Vert \leq C_{m}\Lambda
_{k}|v|^{2}$ when $\Lambda _{k}|v|^{2}$ is sufficiently small. Inverting
this estimate gives $\Vert (dx)_{q}\circ P_{q}-\mathrm{id}\Vert \leq
C_{m}\Lambda _{k}\ell _{j}^{2}$ and $\Vert (dx)_{q}\Vert \leq 2$, after
increasing $C_{m}$. Therefore, for $k$ large, 
\begin{equation*}
\frac{d}{ds}\,u(c_{k}(s))=\big\langle(dx)_{c_{k}(s)}Y(c_{k}(s)),V\big\rangle%
\geq |V|^{2}\big(1-C_{m}\Lambda _{k}\ell _{j}^{2}\big)-2\ell _{j}\varepsilon
_{k}^{1/2}|V|>0.
\end{equation*}%
Integrating over $[0,T_{j}]$ gives $u(c_{k}(T_{j}))>u(c_{k}(0))$,
contradicting $c_{k}(T_{j})=c_{k}(0)$.
\end{proof}

Limits along the axes have the following properties.

\begin{proposition}
\label{prop:axislimit} Let $G$ and $K$ be as in Proposition~\ref%
{prop:nondecay}, and assume that $(Z,G)$ satisfies \textup{(WSN)} with
constants $\kappa ,s_{\ast }$ and \textup{(LNC)} with constants $r_{1},v_{1}$%
. Fix $j$, $p\in E_{j}\setminus \{o\}$ and $t_{k}\rightarrow -\infty $, and
put $p_{k}=\phi _{t_{k}}(p)$. After passing to a subsequence:

\begin{enumerate}
\item $(Z,h,J,f-f(p_{k}),p_{k})$ converges in the pointed $C^{\infty }$
Cheeger--Gromov sense to a complete gradient steady K\"ahler--Ricci
soliton $(Z_{\infty },h_{\infty },J_{\infty },f_{\infty },p_{\infty })$ with
nonnegative bisectional curvature and $R_{\infty }+|\nabla f_{\infty
}|^{2}\equiv C_{0}$. The flows $\phi _{t}$ converge to the flow $\phi
_{t}^{\infty }$ of $\nabla f_{\infty }$, and 
\begin{equation*}
R_{\infty }(\phi _{t}^{\infty }(p_{\infty }))=C_{j}
\end{equation*}%
for all $t\in \mathbb{R}$;

\item $K$ converges, in the equivariant pointed sense of \cite[Section~3]%
{FY92}, to a compact abelian group $K_{\infty }$ of holomorphic isometries
of $Z_{\infty }$ which preserve $f_{\infty }$;

\item $(Z_{\infty },K_{\infty })$ satisfies \textup{(WSN)} with constants $%
\kappa $, $s_{\ast }+1$, and \textup{(LNC)} with constants $2r_{1}$, $v_{1}$.
\end{enumerate}
\end{proposition}

\begin{proof}
(1) Fix $D>0$ and let $q\in B(p_{k},D)$; recall that $p_{k}\in E_{j}$. By \textup{(LNC)} and Lemma~%
\ref{lem:axes}(1), $\operatorname{vol}B(p_{k},r_{1}+\ell _{j})\geq \operatorname{vol}%
(K\cdot B(p_{k},r_{1}))\geq v_{1}$, so%
\begin{equation*}
\operatorname{vol}B(q,r_{1}+\ell _{j}+D)\geq v_{1}
\end{equation*}%
and by Bishop--Gromov, 
\begin{equation*}
\operatorname{vol}B(q,\rho )\geq v_{1}\rho ^{2m}(r_{1}+\ell _{j}+D)^{-2m}
\end{equation*}%
for $\rho \leq r_{1}+\ell _{j}+D$. With $|\mathrm{Rm}|\leq \Lambda _{0}$ and 
\cite{CGT}, the injectivity radius is bounded below on $B(p_{k},D)$
uniformly in $k$, for every $D$. By the Arzel\`a--Ascoli theorem together
with (F5), Hamilton's compactness theorem \cite{Ha95} gives the pointed
limit. The parallel complex structures, the functions $f-f(p_{k})$ (with $%
|\nabla f|\leq \sqrt{C_{0}}$ and $\operatorname{Hess}f=-\mathrm{Ric}$), the flows,
the soliton equation, $B\geq 0$ and the identity \eqref{eq:cons} pass to the limit.
Finally%
\begin{equation*}
R_{\infty }(\phi _{t}^{\infty }(p_{\infty }))=\lim_{k}R(\phi
_{t+t_{k}}(p))=C_{j}.
\end{equation*}

(2) Every $k\in K$ moves $p_{k}$ by at most $\ell _{j}$. By \cite[%
Proposition~3.6]{FY92}, after passing to a subsequence, $K$ converges
equivariantly to a closed subgroup $K_{\infty }$ of $\operatorname{Isom}(Z_{\infty
}) $: each element of $K_{\infty }$ is a limit, uniformly on compact sets,
of the maps $\Psi _{k}^{-1}\circ k_{k}\circ \Psi _{k}$, where $\Psi _{k}$
are the Cheeger--Gromov embeddings and $k_{k}\in K$, and every sequence $%
k_{k}\in K$ has a subsequence for which these maps converge to an element of 
$K_{\infty }$. These convergences are smooth on compact subsets in the
Cheeger--Gromov charts. Indeed, an isometry is determined in normal
coordinates by its value and differential, and the smoothly converging
metrics give uniform bounds for all derivatives. Consequently, the limits of
commuting holomorphic isometries preserving $f-f(p_{k})$ commute, are
holomorphic and preserve $f_{\infty }$. All elements of $K_{\infty }$ move $%
p_{\infty }$ by at most $\ell _{j}$, so $K_{\infty }$ is compact \cite{MS}.

(3) Let $z\in Z_{\infty }$, $r\geq s_{\ast }+1$, $|\mathrm{Rm}_{\infty
}|\leq r^{-2}$ on $B(z,r)$, and choose $0<r^{\prime }<r$ with $r^{\prime
}\geq s_{\ast }$. Choose $z_{k}\in Z$ with $\Psi _{k}^{-1}(z_{k})\rightarrow
z$, and let $D=d(z,p_{\infty })+1$. By smooth convergence, $|\mathrm{Rm}%
|\leq r^{\prime -2}$ on $B(z_{k},r^{\prime })$ for $k$ large, so%
\begin{equation*}
\operatorname{vol}B(K\cdot z_{k},r^{\prime })\geq \kappa r^{\prime 2m}
\end{equation*}%
by \textup{(WSN)}. By Lemma~\ref{lem:axes}(1), $K\cdot z_{k}\subset
B(z_{k},\ell _{j}+2D)$, so these saturated balls lie in $B(p_{k},r+\ell
_{j}+3D)$, a region of bounded size. Arguing exactly as in the proof of
Theorem~\ref{thm:eqcompact}(3), $\Psi _{k}^{-1}(B(K\cdot z_{k},r^{\prime
}))\subset B(K_{\infty }\cdot z,r)$ for $k$ large. Indeed, otherwise there
are $y_{k}\in B(K\cdot z_{k},r^{\prime })$ and $k_{k}\in K$ with $%
d(y_{k},k_{k}z_{k})<r^{\prime }$ and $\Psi _{k}^{-1}(y_{k})\notin
B(K_{\infty }\cdot z,r)$, and passing to limits of $\Psi _{k}^{-1}(y_{k})$
and of $\Psi _{k}^{-1}\circ k_{k}\circ \Psi _{k}$ gives a point at distance
at most $r^{\prime }<r$ from $K_{\infty }\cdot z$, which is impossible. The
convergence of the volume forms gives%
\begin{equation*}
\operatorname{vol}(K_{\infty }\cdot B(z,r))\geq \kappa r^{\prime 2m},
\end{equation*}%
and $r^{\prime }\uparrow r$ gives \textup{(WSN)}. The same argument with $%
r^{\prime }=r_{1}$ and $r=2r_{1}$ gives \textup{(LNC)}.
\end{proof}

The transfer of saturated noncollapsing to the positively curved factor of a
splitting is isolated in the following lemma. It does not require the
basepoint to be a regular point of the potential, and it is used again in
Subsection~\ref{subsec:beyond}.

\begin{lemma}
\label{lem:transfer} Let $(Z,h,J,f)$ be a complete gradient steady K\"a%
hler--Ricci soliton of complex dimension $m$ with $B\geq 0$. Let $K$ be a
compact abelian group of holomorphic isometries preserving $f$, and assume
that $(Z,K)$ satisfies \textup{(WSN)} with constants $\kappa ,s_{\ast }$ and 
\textup{(LNC)} with constants $r_{1},v_{1}$. Suppose $R(p)>0$ and $\nabla
f(p)\in \ker \mathrm{Ric}_{p}\neq \{0\}$. Then the universal cover of $Z$
is holomorphically isometric to 
\begin{equation*}
\mathbb{C}^{k}\times W,
\end{equation*}%
$1\leq k\leq m-1$, where $W$ is complete and simply connected, has 
\begin{equation*}
B\geq 0\qquad \text{and}\qquad \mathrm{Ric}_{W}>0,
\end{equation*}%
and carries a steady potential $f_{W}$ with a critical point $w_{0}$ and $%
R_{W}(w_{0})=R(p)$. The lift of $f$ is $\ell +f_{W}$ with $\ell $ affine on $%
\mathbb{C}^{k}$. There is a compact connected abelian group $H_{W}$ of
holomorphic isometries of $W$ fixing $w_{0}$ and preserving $f_{W}$ such
that $(W,H_{W})$ satisfies \textup{(WSN)} and \textup{(LNC)}.
\end{lemma}

\begin{proof}
The parallel Ricci kernel given by Lemma~\ref{lem:smp} has constant complex
rank $k\ge1$, and $k<m$ since $R(p)>0$. Its factor on the universal cover
is a complete simply connected flat K\"ahler manifold, hence $\mathbb{C}^k$,
while the orthogonal factor $W$ has $\mathrm{Ric}_W>0$. The mixed Hessian
equations give $\hat f(v,w)=\ell(v)+f_W(w)$ with $\ell$ affine. At a lift $%
(v_0,w_0)$ of $p$, the kernel condition forces $\nabla f_W(w_0)=0$. Hence $%
R_W(w_0)=R(p)>0$, and $w_0$ is the unique critical point of $f_W$ by strict
concavity and completeness.

Let $K_0$ be the identity component of $K$ and $\nu=[K:K_0]$. The group $%
\mathfrak{L}$ of all lifts of elements of $K_0$ to the universal cover is a
Lie group with discrete kernel over $K_0$. Its identity component $\mathfrak{%
L}_0$ is abelian and maps onto $K_0$ by a covering homomorphism. Choose a
compact set $Q\subset\mathfrak{L}_0$ mapping onto $K_0$, using finitely many
relatively compact local sections. Every lift preserves the Ricci kernel, so
it is a product $\lambda=(\lambda_E,\lambda_W)$ on $\mathbb{C}^k\times W$.
Invariance of $\hat f$ implies that $f_W\circ\lambda_W-f_W$ is constant.
Since $w_0$ is its unique critical point, $\lambda_Ww_0=w_0$ and that
constant is zero. The closure $H_W$ of the image of $\mathfrak{L}_0$ in $%
\operatorname{Isom}(W)$ is therefore a compact connected abelian subgroup of the
isotropy of $w_0$, preserving $f_W$.

Put $D=\max_{\lambda\in Q}|\lambda_Ev_0-v_0|$. For $w\in W$ and $s>0$, let $%
\hat z=(v_0,w)$ and let $z$ be its image in $Z$. A covering maps $B(\hat z,s)$ onto $B(z,s)$ by path lifting. The union of the $Q$-translates of this
lifted ball projects onto $K_0\cdot B(z,s)$ and is contained in 
\begin{equation*}
B_{\mathbb{C}^k}(v_0,s+D)\times H_W\cdot B_W(w,s).
\end{equation*}
Only this set of representatives is needed; the full covering preimage need
not have finite volume. The covering is a local isometry and $K\cdot B(z,s)$
is the union of at most $\nu$ isometric translates of $K_0\cdot B(z,s)$.
Thus 
\begin{equation}  \label{eq:generaltransfer}
\operatorname{vol}(K\cdot B(z,s)) \le\nu\,\omega_{2k}(s+D)^{2k} \operatorname{vol}%
_W(H_W\cdot B_W(w,s)).
\end{equation}
If $|\mathrm{Rm}_W|\le s^{-2}$ on $B_W(w,s)$, product curvature and the
surjectivity of that lifted ball give the same bound on $B(z,s)$. For $%
s\ge\max\{s_*,D\}$, \textup{(WSN)} and \eqref{eq:generaltransfer} give 
\begin{equation*}
\operatorname{vol}_W(H_W\cdot B_W(w,s)) \ge\frac{\kappa}{4^k\nu\,\omega_{2k}}%
s^{2(m-k)}.
\end{equation*}
At $s=r_1$, with no curvature condition, \textup{(LNC)} gives a uniform
lower bound $v_1/[\nu\,\omega_{2k}(r_1+D)^{2k}]$ for the corresponding
saturated ball in $W$. This is \textup{(LNC)}.
\end{proof}

\begin{proposition}
\label{prop:transfer} In the situation of Proposition~\ref{prop:axislimit},
assume that $C_{j}>0$. Then the universal cover $\widehat{Z}_{\infty }$
of $Z_{\infty }$ is holomorphically isometric to a product $\mathbb{C}%
^{k}\times W$, $k\geq 1$. Here $(W,h_{W},J_{W},f_{W})$ is a complete simply
connected gradient steady K\"ahler--Ricci soliton of complex dimension $%
m-k\geq 1$ with nonnegative bisectional curvature, $\mathrm{Ric}_{W}>0$ and
a critical point $w_{0}$ with $R_{W}(w_{0})=C_{j}$. The lift of $f_{\infty }$
is $\ell +f_{W}$ with $\ell $ affine and $|\nabla \ell |^{2}=C_{0}-C_{j}$.
Moreover there is a compact connected abelian group $H_{W}$ of holomorphic
isometries of $W$ fixing $w_{0}$ and preserving $f_{W}$ such that $(W,H_{W})$
satisfies \textup{(WSN)} and \textup{(LNC)}.
\end{proposition}

\begin{proof}
By Proposition~\ref{prop:axislimit}(1) and Lemma~\ref{lem:mono} on $%
Z_{\infty }$, 
\begin{equation*}
0=\frac{d}{dt}R_{\infty }\big(\phi _{t}^{\infty }(p_{\infty })\big)=2\mathrm{%
Ric}_{\infty }(\nabla f_{\infty },\nabla f_{\infty })(p_{\infty }),
\end{equation*}%
and $\mathrm{Ric}_{\infty }\geq 0$ gives $\nabla f_{\infty }(p_{\infty })\in
\ker \mathrm{Ric}_{\infty }$, while $|\nabla f_{\infty }|^{2}(p_{\infty
})=C_{0}-C_{j}>0$ and $R_{\infty }(p_{\infty })=C_{j}>0$. By Proposition~\ref%
{prop:axislimit}(2),(3), $K_{\infty }$ is a compact abelian group of
holomorphic isometries preserving $f_{\infty }$, and $(Z_{\infty },K_{\infty
})$ satisfies \textup{(WSN)} and \textup{(LNC)}. Lemma~\ref{lem:transfer},
applied at $p=p_{\infty }$, therefore gives the splitting $\widehat{Z}%
_{\infty }=\mathbb{C}^{k}\times W$, $1\leq k\leq m-1$, with the critical
point $w_{0}$ and $R_{W}(w_{0})=C_{j}$, the decomposition $\ell +f_{W}$ of
the lifted potential, and the group $H_{W}$. Finally, if $(v_{0},w_{0})$
lies over $p_{\infty }$, then $\nabla f_{W}(w_{0})=0$, so 
\begin{equation*}
|\nabla \ell |^{2}=|\nabla f_{\infty }|^{2}(p_{\infty })=C_{0}-C_{j}.
\end{equation*}
\end{proof}

\begin{proof}[Proof of Theorem~\protect\ref{thm:satKRS}]
We argue by induction on $m$. Suppose that $(Z,G)$ satisfies \textup{(WSN)}
and \textup{(LNC)}, and let $K$, $\Psi $ and $E_{1}$ be as in Proposition~%
\ref{prop:nondecay}. That proposition gives $C_{1}>0$. Fix $p\in
E_{1}\setminus \{o\}$ and $t_{k}\rightarrow -\infty $, and take the limit $%
Z_{\infty }$, $K_{\infty }$ of Proposition~\ref{prop:axislimit}. The scalar
curvature along the limiting gradient trajectory is constant, whereas $%
|\nabla f_{\infty }|^{2}(p_{\infty })=C_{0}-C_{1}>0$. Lemma~\ref{lem:mono}
therefore gives a nonzero vector in $\ker \mathrm{Ric}_{\infty }(p_{\infty
}) $, while $R_{\infty }(p_{\infty })=C_{1}>0$.

(i) If $m=1$, the Ricci tensor of a K\"ahler metric is a scalar multiple
of the metric, so the positive scalar curvature at $p_{\infty }$ excludes a
nonzero kernel vector; this proves the base case.

(ii) If $m\geq 2$, assume the theorem in every smaller positive complex
dimension. Proposition~\ref{prop:transfer} produces a complete steady K\"a%
hler--Ricci soliton $W$ of complex dimension $m-k$, $1\leq m-k\leq m-1$,
with $B_{W}\geq 0$, $\mathrm{Ric}_{W}>0$ and a critical point $w_{0}$,
together with a compact abelian group $H_{W}$ fixing $w_{0}$ and preserving $%
f_{W}$, such that $(W,H_{W})$ satisfies \textup{(WSN)} and \textup{(LNC)}.
This contradicts the induction hypothesis and completes the proof.
\end{proof}

\subsection{Lattice Quotients and the Rigidity Theorem}

\label{subsec:beyond}

This subsection completes the proof of Theorem~\ref{TB}.
Theorem~\ref{thm:satDZ} removes the assumption of a critical point from
saturated K\"ahler rigidity, by splitting off the Ricci kernel and applying
the equilibrium-point theorem. The remaining argument is
geometric: unwrapping the lifted compact symmetry group
(Proposition~\ref{prop:orbitclass} and Lemma~\ref{lem:properA}) and
quotienting its noncompact directions by a lattice produces a complete
K\"ahler manifold with a compact torus symmetry
(Lemma~\ref{lem:latticequot}), and an unfolding identity
(Lemma~\ref{lem:unfold}) relates its saturated volumes to the Sasakian tube
volumes.

The following lemma replaces Lemma~\ref{lem:tubecover} for structures of
torus type.

\begin{lemma}
\label{lem:orbitcover} Let $q\colon M^{\prime }\rightarrow M$ be a
Riemannian covering of complete Sasakian manifolds of torus type which
intertwines the Sasakian structures, and assume that $q(P_{x^{\prime
}})=P_{q(x^{\prime })}$ for every $x^{\prime }\in M^{\prime }$. Then 
\begin{equation*}
q(\mathcal{T}(x^{\prime },r))=\mathcal{T}(q(x^{\prime }),r),\qquad \mu (%
\mathcal{T}(q(x^{\prime }),r))\leq \mu (\mathcal{T}(x^{\prime },r))
\end{equation*}%
and 
\begin{equation*}
\sup_{\mathcal{T}(q(x^{\prime }),r)}|\mathrm{Rm}^{T}|=\sup_{\mathcal{T}%
(x^{\prime },r)}|\mathrm{Rm}^{T}|.
\end{equation*}%
In particular, if $M$ is volume $\kappa $-noncollapsed, possibly below a
scale $r_{0}$, or satisfies \textup{(WSN)} or \textup{(LNC)} of Definition~%
\ref{def:weaknc}, then so does $M^{\prime }$, with the same constants.
\end{lemma}

\begin{proof}
The proof is that of Lemma~\ref{lem:tubecover}, with the periodic orbits $%
\gamma ^{\prime },\gamma $ replaced by $P_{x^{\prime }}$ and $P_{x}$. The
inclusion $q(\mathcal{T}(x^{\prime },r))\subset \mathcal{T}(x,r)$ holds
because $q$ is $1$-Lipschitz and $q(P_{x^{\prime }})\subset P_{x}$. For the
reverse inclusion, a curve of length less than $r$ from a point $a\in P_{x}$
is lifted from a point of $P_{x^{\prime }}$ over $a$, which exists because $%
q(P_{x^{\prime }})=P_{x}$.
\end{proof}

Let $(M,\xi,\eta,\Phi,g,f)$ be a complete gradient steady Sasaki--Ricci
soliton of torus type, and let $\varpi \colon \widehat{M}\rightarrow M$ be
its universal cover, with deck group $\Gamma \cong \pi _{1}(M)$. Let $%
\mathfrak{L}\subset \operatorname{Isom}(\widehat{M})$ be the group of all lifts of
elements of $H$, with identity component $\mathfrak{L}_{0}$.

The following proposition introduces the orbit rank and describes the
unwrapping covering.

\begin{proposition}
\label{prop:orbitclass}

\begin{enumerate}
\item $\mathfrak{L}$ is a closed subgroup of $\operatorname{Isom}(\widehat{M})$,
every element of $\mathfrak{L}$ preserves the lifted structure $(\hat{\xi},%
\hat{\eta},\hat{\Phi},f\circ \varpi )$, the lifted Reeb flow lies in $%
\mathfrak{L}_{0}$, and $\mathfrak{L}_{0}\rightarrow H$ is a surjective
covering homomorphism with kernel $\Gamma _{0}:=\mathfrak{L}_{0}\cap \Gamma $%
. The group $\mathfrak{L}_{0}$ is abelian and commutes with $\Gamma $. Thus $%
\Gamma _{0}$ is a central subgroup of $\Gamma $, and 
\begin{equation*}
\mathfrak{L}_{0}\cong \mathbb{R}^{c}\times T^{d},\qquad c+d=\dim H,
\end{equation*}%
where $c$ is the rank of the finitely generated abelian group $\Gamma _{0}$.
We call $c$ the \emph{orbit rank} of $M$.

\item $c=0$ if and only if the lifted Reeb flow has compact closure in $%
\operatorname{Isom}(\widehat M)$. In this case $\varpi$ maps orbit closures onto
orbit closures, and $\widehat M$ is volume $\kappa$-noncollapsed, or
satisfies \textup{(WSN)} or \textup{(LNC)}, whenever $M$ does.

\item If $c\geq 1$, the lifted Reeb flow is a free proper $\mathbb{R}$%
-action. The manifold $M_{1}=\widehat{M}/\Gamma _{0}$ is of torus type,
the closure $H_{1}$ of its Reeb flow is the image of $\mathfrak{L}_{0}$ and
is isomorphic to $H$, and the covering $M_{1}\rightarrow M$ maps orbit
closures onto orbit closures. Hence $M_{1}$ is volume $\kappa $%
-noncollapsed, or satisfies \textup{(WSN)} or \textup{(LNC)}, whenever $M$
does, with the same constants.

\item If $c=1$, there are a complete steady K\"ahler--Ricci soliton $%
(Z_{1},h_{1},J_{1},f_{1})$, a $1$-form $A$ on $Z_{1}$ with $dA=2\omega _{1}$%
, a number $\ell >0$, and a holomorphic isometry $P$ preserving $f_{1}$ and $%
A$. The bisectional curvature of $h_{1}$ is nonnegative when $B^{T}\geq 0$.
The manifold $M_{1}$ is isomorphic to the suspension%
\begin{equation*}
(\mathbb{R}\times Z_{1})/\langle \tau \rangle ,\qquad \tau (u,z)=(u+\ell
,Pz),
\end{equation*}%
with $\eta =du+A$, $\xi =\partial _{u}$ and $f=f_{1}\circ \mathrm{pr}%
_{Z_{1}} $. The group $G=\overline{\{P^{j}\}}\subset \operatorname{Isom}(Z_{1})$ is
compact and abelian, and for $x=[(u,z)]\in M_{1}$ and $r>0$ 
\begin{equation}
\mu \big(\mathcal{T}(x,r)\big)=\ell \,\operatorname{vol}_{h_{1}}\big(G\cdot B(z,r)%
\big),\qquad \sup_{\mathcal{T}(x,r)}|\mathrm{Rm}^{T}|=\sup_{B(z,r)}|\mathrm{%
Rm}_{h_{1}}|.  \label{eq:rankonevolume}
\end{equation}
\end{enumerate}
\end{proposition}

\begin{proof}
(1) If $\lambda _{j}\in \mathfrak{L}$ converge to $\lambda $ and $\lambda
_{j}$ covers $h_{j}\in H$, then after passing to a subsequence $%
h_{j}\rightarrow h\in H$, and $\varpi \circ \lambda =h\circ \varpi $. Hence $%
\mathfrak{L}$ is closed, hence a Lie group \cite{MS}. A lift of an
automorphism preserving $\xi ,\eta ,\Phi ,f$ preserves the lifted tensors,
since $\varpi $ is a local isometry intertwining them. Every path $h_{t}$ in 
$H$ starting at the identity lifts, by the covering homotopy property,
applied to $(x,t)\mapsto h_{t}(\varpi x)$, to a continuous path $\lambda
_{t} $ in $\mathfrak{L}$ starting at the identity. Hence $\mathfrak{L}%
_{0}\rightarrow H$ is onto, and the lifted Reeb flow lies in $\mathfrak{L}%
_{0}$. The kernel of $\mathfrak{L}\rightarrow H$ is $\Gamma $, which is
discrete. So $\mathfrak{L}_{0}\rightarrow H$ is a covering homomorphism of
connected Lie groups, and $\mathfrak{L}_{0}$ is abelian because its Lie
algebra is isomorphic to that of the torus $H$. For $\gamma \in \Gamma $ and 
$\lambda \in \mathfrak{L}_{0}$, $\lambda \gamma \lambda ^{-1}$ lies in $%
\Gamma $ and depends continuously on $\lambda $, so it equals $\gamma $. A
connected abelian Lie group is isomorphic to $\mathbb{R}^{c}\times T^{d}$.
The projection of $\Gamma _{0}$ to $\mathfrak{L}_{0}/T^{d}\cong \mathbb{R}%
^{c}$ is discrete because $T^{d}$ is compact, and it is cocompact because $%
\mathfrak{L}_{0}/\Gamma _{0}\cong H$ is compact. Hence it is a lattice in $%
\mathbb{R}^{c}$. As $\Gamma _{0}\cap T^{d}$ is finite, $\Gamma _{0}\cong 
\mathbb{Z}^{c}\times (\Gamma _{0}\cap T^{d})$ and $c=\operatorname{rank}\,\Gamma _{0}
$.

(2) If $c=0$, $\mathfrak{L}_{0}$ is a compact torus containing the lifted
Reeb flow. Conversely, let the closure $\widehat{H}$ of the lifted Reeb
flow be compact. It is connected and contained in $\mathfrak{L}_{0}$. Its
image in $H$ is compact and contains the dense Reeb flow, so $\widehat{H}%
\rightarrow H$ is onto, $\dim \widehat{H}\geq \dim H=\dim \mathfrak{L}_{0}$%
, and $\widehat{H}=\mathfrak{L}_{0}$ is compact, so $c=0$. Then $\varpi (%
\widehat{H}\cdot \hat{x})=H\cdot \varpi (\hat{x})$, and Lemma~\ref%
{lem:orbitcover} applies.

(3) If $c\geq 1$, the closure of the lifted Reeb flow is not compact by (2),
so by Lemma~\ref{lem:reeb}(1), applied to $\widehat{M}$, the lifted Reeb
flow is a closed subgroup isomorphic to $\mathbb{R}$ which acts freely and
properly. Since $\mathfrak{L}_{0}$ commutes with $\Gamma _{0}$, it acts on $%
M_{1}$. An element acts trivially if and only if it lies in $\Gamma _{0}$,
so $H_{1}:=\mathfrak{L}_{0}/\Gamma _{0}\cong H$ acts effectively. The Reeb
flow of $M_{1}$ is the image of the lifted Reeb flow, which is dense in $%
H_{1}$ because its image in $H$ is dense. Hence $H_{1}$ is the closure of
the Reeb flow of $M_{1}$, and the covering maps $H_{1}\cdot x_{1}$ onto $%
H\cdot x$. Lemma~\ref{lem:orbitcover} gives the last assertion.

(4) Let $c=1$ and let $K\cong T^{d}$ be the maximal compact subgroup of $%
\mathfrak{L}_{0}$. The lifted Reeb flow $R_{\xi }=\{\hat{\psi}_{s}\}$ is
closed and isomorphic to $\mathbb{R}$ by (3), so $R_{\xi }\cap K$, a compact
subgroup of $R_{\xi }$, is trivial. The product map $R_{\xi }\times
K\rightarrow \mathfrak{L}_{0}$ is then an injective homomorphism of
connected abelian Lie groups of the same dimension $1+d$, hence an
isomorphism, and $\mathfrak{L}_{0}=R_{\xi }\times K$. The finite group $%
F=\Gamma _{0}\cap K$ acts freely on $\widehat{M}$, and $\Gamma _{0}/F\cong 
\mathbb{Z}$. Choose $\tau \in \Gamma _{0}$ whose class generates $\Gamma
_{0}/F$, and write $\tau =\hat{\psi}_{\ell }\,\sigma $ with $\sigma \in K$%
. Then $\ell \neq 0$, since otherwise the infinite discrete group $\langle
\tau \rangle $ would lie in the compact group $K$. Replacing $\tau $ by $%
\tau ^{-1}$, we may assume $\ell >0$. The quotient $\widehat{Z}=\widehat{M}%
/R_{\xi }$ is a smooth complete K\"ahler manifold (Lemma~\ref{lem:reeb}(1))
carrying the steady soliton potential induced by $f\circ \varpi $, with
$B\geq 0$ when $B^{T}\geq 0$, and the
principal $\mathbb{R}$-bundle $\widehat{M}\rightarrow \widehat{Z}$ is
trivial. Let $u_{1}$ be a function with $u_{1}\circ \hat{\psi}_{s}=u_{1}+s$%
, and put $u=\int_{K}u_{1}\circ k\,dk$ (Haar probability measure). Then $%
u\circ \hat{\psi}_{s}=u+s$ and $u\circ k=u$ for $k\in K$, so $u\circ \tau
=u+\ell $ and $F$ preserves $u$. If $\gamma \in F$ fixes a point of $%
\widehat{Z}$, it preserves the corresponding Reeb line and the function $u$
on it; hence it fixes this line pointwise, and $\gamma =1$ because $F$ acts
freely on $\widehat{M}$. Thus $F$ acts freely on $\widehat{Z}$, and $%
Z_{1}:=\widehat{Z}/F$ is a complete steady K\"ahler--Ricci soliton, with
$B\geq 0$ when $B^{T}\geq 0$, and $\widehat{M}/F\cong \mathbb{R}\times Z_{1}$
via $u$. The form 
$\hat{\eta}-du$ is basic, being $\hat{\psi}$-invariant with $\iota _{%
\hat{\xi}}(\hat{\eta}-du)=0$, so it is the pull-back of a form $A$ with $%
dA=2\omega _{1}$. The element $\tau $ commutes with $F$ and induces $%
(u,z)\mapsto (u+\ell ,Pz)$, where $P$ is induced by $\sigma $. Since $\tau $
preserves $\hat{\eta}$ and $u\circ \tau =u+\ell $, $P$ preserves $A$, and
it preserves $f_{1}$ because $\tau $ preserves $f\circ \varpi $. Thus $%
M_{1}=(\widehat{M}/F)/\langle \tau \rangle $ has the stated form. The
group $G=\overline{\{P^{j}\}}$ lies in the compact image of $K$. The Reeb
orbit of $x=[(u,z)]$ lifts to $\bigcup_{j}\mathbb{R}\times \{P^{j}z\}$,
whose closure is $\mathbb{R}\times G\cdot z$ because $G$ acts properly. As
in the proof of Theorem~\ref{thm:develop}(4), the distance to this saturated
set is the distance of the projections to $Z_{1}$, the set $[0,\ell )\times
Z_{1}$ is a fundamental domain for $\langle \tau \rangle $, and the volume
form of $h_{1}+(du+A)^{2}$ is $du\wedge d\operatorname{vol}_{h_{1}}$. This gives %
\eqref{eq:rankonevolume}; the curvature statement follows from the $G$%
-invariance of $|\mathrm{Rm}_{h_{1}}|$.
\end{proof}

In higher rank, the induced group acts properly on the development.

\begin{lemma}
\label{lem:properA} In Proposition~\ref{prop:orbitclass}, suppose $c\geq 1$
and set $R_{\xi }=\{\hat{\psi}_{s}\}$ and $\widehat{Z}=\widehat{M}%
/R_{\xi }$. Then 
\begin{equation*}
\mathcal{A}=\mathfrak{L}_{0}/R_{\xi }\cong \mathbb{R}^{c-1}\times T^{d}
\end{equation*}%
acts effectively and properly as a closed abelian group of holomorphic
isometries of $\widehat{Z}$ preserving the potential. If $c\geq 2$, then for
every $\hat{z}\in \widehat{Z}$ and $r>0$ 
\begin{equation*}
\operatorname{vol}_{\hat{h}}\big(\mathcal{A}\cdot B(\hat{z},r)\big)=\infty .
\end{equation*}
\end{lemma}

\begin{proof}
The lifted Reeb group is closed, free and proper by Proposition~\ref%
{prop:orbitclass}(3). Write the trivial principal $\mathbb{R}$-bundle as $(u,%
\hat{\pi})\colon \widehat{M}\rightarrow \mathbb{R}\times \widehat{Z}$, so $%
\hat{\eta}=du+\hat{\pi}^{\ast }\beta _{0}$ for a $1$-form $\beta _{0}$ on $%
\widehat{Z}$. An element of $\mathfrak{L}_{0}$ inducing the identity on $%
\widehat{Z}$ has the form $(u,z)\mapsto (u+s(z),z)$, and preservation of $%
\hat{\eta}$ gives $ds=0$, so it is a constant Reeb translation, and the
induced action of $\mathcal{A}$ is effective. Let $v=(a,b)$ generate the closed Reeb
line in the Lie algebra $\mathbb{R}^{c}\oplus \mathbb{R}^{d}$ of $\mathfrak{L%
}_{0}\cong \mathbb{R}^{c}\times T^{d}$. Then $a\neq 0$, since the line is
not contained in the maximal compact subgroup $T^{d}$, and for a complement $%
W$ of $\mathbb{R}a$ in $\mathbb{R}^{c}$ the product map $R_{\xi }\times
(W\times T^{d})\rightarrow \mathfrak{L}_{0}$ is an isomorphism, as in the
proof of Lemma~\ref{lem:latticequot}. Hence 
\begin{equation*}
\mathcal{A}\cong W\times T^{d}\cong \mathbb{R}^{c-1}\times T^{d}.
\end{equation*}

To check closedness, let induced isometries $a_i$ converge in $\operatorname{Isom}%
(\widehat Z)$ and choose lifts $\lambda_i\in\mathfrak{L}_0$. Fix $x=(0,z_0)$
and write $\lambda_ix=(u_i,a_iz_0)$. The adjusted lifts $\hat\psi_{-u_i}%
\lambda_i$ send $x$ into a compact subset of $\widehat M$, since $a_iz_0$
converges. Properness of the full isometry-group action gives a convergent
subsequence. Its limit lies in the closed group $\mathfrak{L}_0$ and
projects to the prescribed limit of the $a_i$. The same normalization shows
that convergence of the induced isometries gives a convergent subsequence of
their classes in $\mathfrak{L}_0/R_\xi=\mathcal{A}$. Thus the injective homomorphism $%
\mathcal{A}\to\operatorname{Isom}(\widehat Z)$ is proper, and identifies $\mathcal{A}$ topologically
with its closed image. This closed Lie subgroup acts properly on the
complete Riemannian manifold $\widehat Z$. All its elements are holomorphic
and preserve the potential because their lifts preserve the transverse
tensors and the lifted function.

If $c\ge2$, $\mathcal{A}$ is noncompact. Its stabilizers are compact by properness, so
each orbit $\mathcal{A}\hat z$, which is closed by properness, is noncompact and hence
unbounded in the proper metric space $\widehat Z$. Choose an infinite $3r$%
-separated sequence $a_j\hat z$ on that orbit. The balls $B(a_j\hat z,r)$
are disjoint, have the same positive volume, and lie in $\mathcal{A}\cdot B(\hat z,r)$%
, proving infinite volume.
\end{proof}

We are now ready to prove saturated rigidity without a critical point
hypothesis.

\begin{theorem}
\label{thm:satDZ} Let $(Z,h,J,f)$ be a complete gradient steady K\"a%
hler--Ricci soliton of complex dimension $m$ with nonnegative bisectional
curvature, and let $G$ be a compact abelian group of holomorphic isometries
preserving $f$. If $(Z,G)$ satisfies both \textup{(WSN)} and \textup{(LNC)},
then $(Z,h)$ is flat. In particular, $(Z,h)$ is flat if there is $\kappa >0$
such that 
\begin{equation*}
\operatorname{vol}(G\cdot B(z,r))\geq \kappa r^{2m}
\end{equation*}%
whenever $|\mathrm{Rm}|\leq r^{-2}$ on $B(z,r)$.
\end{theorem}

\begin{proof}
Suppose that $Z$ is nonflat. Its Ricci kernel has constant complex rank $k<m$
by Lemma~\ref{lem:smp}.

(i) If $k=0$, the K\"ahler version of Theorem~\ref{thm:equilexist}
supplies a critical point $o$. Strict concavity makes it unique, so every
element of $G$ fixes $o$. Theorem~\ref{thm:satKRS} contradicts the two
volume hypotheses.

(ii) If $k>0$, the universal cover splits as $\mathbb{C}^{k}\times W$,
with $B_{W}\geq 0$, $\mathrm{Ric}_{W}>0$ and lifted potential $\ell +f_{W}$.
The same equilibrium argument supplies the unique critical point $w_{0}$ of $%
f_{W}$. For any $v_{0}\in \mathbb{C}^{k}$, let $p$ be the projection of $%
(v_{0},w_{0})$ to $Z$. Then $R(p)=R_{W}(w_{0})>0$ and $\nabla f(p)\in \ker 
\mathrm{Ric}_{p}$. Lemma~\ref{lem:transfer} gives a compact connected
abelian group on $W$ fixing $w_{0}$ and satisfying both volume conditions.
This contradicts Theorem~\ref{thm:satKRS}.

(iii) For the final assertion, the identity \eqref{eq:cons} and $B\geq 0$ give a
global curvature bound. All-scale saturated noncollapsing therefore implies 
\textup{(LNC)} at a sufficiently small fixed radius and \textup{(WSN)} with
threshold zero.
\end{proof}

\begin{remark}
\label{rem:satDZ}

\begin{enumerate}
\item For $G=\{1\}$ this reproves the flatness conclusion of Theorem~DZ. The
proof of the equilibrium-point statement follows the coordinate-axis and
dimension-reduction strategy of \cite{DZ20}. The compact abelian saturation
and its transfer estimates are made explicit here.

\item For a closed noncompact group acting properly with noncompact orbits,
saturated balls have infinite volume, so the saturated noncollapsing
condition would hold trivially and would carry no information. The lattice
quotient below supplies a finite-volume normalization in the
higher-rank situation. 

\item A lattice quotient relating saturated volumes to the volumes of
Sasakian tubes is the main step toward the rigidity theorem for irregular
Reeb foliations (Theorem~\ref{thm:proper}).
\end{enumerate}
\end{remark}

\subsection{Rigidity for a Proper Lifted Reeb Flow}

\begin{lemma}
\label{lem:unfold} Let $L$ be a connected abelian Lie group acting properly
and isometrically on a Riemannian manifold $Y$, fix a Haar measure on $L$,
and let $\Lambda _{1},\Lambda _{2}\subset L$ be discrete subgroups with
compact quotients which act freely on $Y$; write $\operatorname{covol}(\Lambda _{j})$
for the induced measure of $L/\Lambda _{j}$. If $S=L\cdot K$ for a
relatively compact open set $K\subset Y$, then 
\begin{equation*}
\frac{\operatorname{vol}(S/\Lambda _{1})}{\operatorname{covol}(\Lambda _{1})}=\frac{%
\operatorname{vol}(S/\Lambda _{2})}{\operatorname{covol}(\Lambda _{2})}<\infty ,
\end{equation*}%
where $\operatorname{vol}(S/\Lambda _{j})$ is the Riemannian volume of the image
of $S$ in $Y/\Lambda _{j}$.
\end{lemma}

\begin{proof}
Choose $\chi \in C_{c}(Y)$ with $\chi \geq 0$ and $\chi >0$ on $\overline{K}$%
, and set $I(y)=\int_{L}\chi (\lambda y)\,d\lambda $. By properness, $I$ is
finite and continuous. By the invariance of Haar measure, it is $L$%
-invariant, and it is positive on $L\overline{K}$, hence on $S$. On $S$ put $%
\psi =\chi /I$, so that $\int_{L}\psi (\lambda y)\,d\lambda =1$ for $y\in S$%
. The set $L\overline{K}$ is closed. In fact, if $\lambda _{i}k_{i}$
converges with $k_{i}\in \overline{K}$, properness gives a convergent
subsequence of $(\lambda _{i},k_{i})$. Hence $C=\operatorname{supp}\chi \cap L%
\overline{K}$ is compact, $I$ has a positive minimum on $C$, and $%
\int_{S}\psi <\infty $.

The projection $S\rightarrow S/\Lambda _{j}$ is a Riemannian covering.
Decomposing Haar measure into the quotient measure on $L/\Lambda _{j}$ and
counting measure on $\Lambda _{j}$, and unfolding the covering by Tonelli's
theorem, we obtain 
\begin{align*}
\operatorname{vol}(S/\Lambda _{j})& =\int_{S/\Lambda _{j}}\int_{L}\psi (\lambda
y)\,d\lambda \,dy=\int_{L/\Lambda _{j}}\int_{S/\Lambda _{j}}\sum_{\gamma \in
\Lambda _{j}}\psi (\lambda \gamma y)\,dy\,d\dot{\lambda} \\
& =\int_{L/\Lambda _{j}}\int_{S}\psi (\lambda y)\,dy\,d\dot{\lambda}=\operatorname{%
covol}(\Lambda _{j})\int_{S}\psi (y)\,dy.
\end{align*}%
The inner sum is well defined on $S/\Lambda _{j}$ by reindexing, and the
last equality uses that $S$ is $L$-invariant and the isometric change of
variables $y\mapsto \lambda ^{-1}y$. Dividing by $\operatorname{covol}(\Lambda _{j})$
proves the identity.
\end{proof}

The following lemma supplies the finite-volume normalization needed in
higher rank (Remark~\ref{rem:satDZ}(2)).

\begin{lemma}
\label{lem:latticequot} Let $(M,\xi,\eta,\Phi,g,f)$ be a complete
gradient steady Sasaki--Ricci soliton of torus type with orbit rank $c\geq 1$%
. Let $R_{\xi }=\{\hat{\psi}_{s}\}$, $\widehat{Z}=\widehat{M}/R_{\xi }$
with the potential $\hat{f}$ induced by $f\circ \varpi $, $\mathcal{A}=\mathfrak{L}%
_{0}/R_{\xi }$ and $M_{1}=\widehat{M}/\Gamma _{0}$ be as in Proposition~%
\ref{prop:orbitclass} and Lemma~\ref{lem:properA}. There are a discrete
subgroup $\Lambda \subset \mathcal{A}$ with compact quotient and a constant $\theta >0$
such that

\begin{enumerate}
\item $\Lambda $ acts freely and properly discontinuously on $\widehat{Z}$,
and $Z^{\prime }=\widehat{Z}/\Lambda $ is a complete gradient steady K\"a%
hler--Ricci soliton, with nonnegative bisectional curvature if $B^{T}\geq 0$%
, on which the torus $G^{\prime }=\mathcal{A}/\Lambda $ acts by holomorphic isometries
preserving the potential;

\item if $x_{1}\in M_{1}$, $\hat{z}\in \widehat{Z}$ lies under a lift of $%
x_{1}$ to $\widehat{M}$, $z^{\prime }$ is the image of $\hat{z}$ in $%
Z^{\prime }$, and $r>0$, then 
\begin{equation*}
\mu \big(\mathcal{T}(x_{1},r)\big)=\theta \,\operatorname{vol}_{Z^{\prime }}\big(%
G^{\prime }\cdot B(z^{\prime },r)\big),\qquad \sup_{\mathcal{T}(x_{1},r)}|%
\mathrm{Rm}^{T}|=\sup_{B(z^{\prime },r)}|\mathrm{Rm}_{Z^{\prime }}|.
\end{equation*}
\end{enumerate}
\end{lemma}

\begin{proof}
(i) \emph{The lattice.} Write $\mathfrak{L}_{0}=\mathbb{R}^{c}\times T^{d}$,
with Lie algebra $\mathbb{R}^{c}\oplus \mathbb{R}^{d}$, and let $v=(a,b)$
generate $R_{\xi }$. Then $a\neq 0$, since $R_{\xi }$ is closed and
isomorphic to $\mathbb{R}$ (Proposition~\ref{prop:orbitclass}(3)) and
therefore not contained in the maximal compact subgroup $T^{d}$. Choose a
complement $W$ of $\mathbb{R}a$ in $\mathbb{R}^{c}$ and a lattice $\Lambda
_{W}\subset W$, and put $\mathcal{A}^{\prime }=W\times T^{d}$ and $\Lambda
_{\mathcal{A}}=\Lambda _{W}\times \{1\}$. The product map $R_{\xi }\times \mathcal{A}^{\prime
}\rightarrow \mathfrak{L}_{0}$ is an injective homomorphism, because $\exp
(sv)\in \mathcal{A}^{\prime }$ forces $sa\in W$, i.e., $s=0$. It is onto, because the
Lie algebras add up and $\mathfrak{L}_{0}$ is connected and abelian. Thus $%
\mathfrak{L}_{0}=R_{\xi }\times \mathcal{A}^{\prime }$, the projection $\mathcal{A}^{\prime
}\rightarrow \mathcal{A}$ is an isomorphism, and we let $\Lambda $ be the image of $%
\Lambda _{\mathcal{A}}$. Hence $\mathcal{A}/\Lambda \cong (W/\Lambda _{W})\times T^{d}$ is a
torus. Put $\Lambda _{c}=\{\hat{\psi}_{k}:k\in \mathbb{Z}\}\cdot \Lambda
_{\mathcal{A}}$, a discrete subgroup of $\mathfrak{L}_{0}$ with compact quotient.

(ii) \emph{Freeness.} Every compact subgroup of $\mathfrak{L}_{0}$ lies in $%
T^{d}$, and the isotropy groups of the proper action of $\mathfrak{L}_{0}$
on $\widehat{M}$ are compact. If $\hat{\psi}_{s}\lambda $, with $s\in 
\mathbb{R}$ and $\lambda \in \Lambda _{\mathcal{A}}$, fixes a point of $\widehat{M}$%
, its $\mathbb{R}^{c}$-component $sa+w$, $w\in \Lambda _{W}$, vanishes, so $%
s=0$, $w=0$ and $\hat{\psi}_{s}\lambda =1$. With $s\in \mathbb{Z}$ this
shows that $\Lambda _{c}$ acts freely on $\widehat{M}$. With $s\in \mathbb{%
R}$ it shows that $R_{\xi }$ acts freely on $\widehat{M}/\Lambda _{\mathcal{A}}$ and
that $\Lambda $ acts freely on $\widehat{Z}$. As $\Lambda $ is discrete in $%
\mathcal{A} $, which acts properly on $\widehat{Z}$ (Lemma~\ref{lem:properA}), $%
\Lambda $ acts properly discontinuously. The elements of $\mathfrak{L}_{0}$
preserve the lifted structure and $f\circ \varpi $, so $\Lambda $ acts by
holomorphic isometries preserving $\hat{f}$. The soliton equation and $B\geq
0$ are local conditions, so they descend to $Z^{\prime }$, and $\mathcal{A}$ acts on $%
Z^{\prime }$ through $G^{\prime }$ because it is abelian. This gives (1).

(iii) \emph{Volumes.} Let $x_{1}$ be the image of $\hat{x}\in \widehat{M}
$ and $\hat{z}=\hat{\pi}(\hat{x})$. As in the proof of Proposition~\ref%
{prop:orbitclass}(3), the preimage of $P_{x_{1}}=H_{1}\cdot x_{1}$ in $%
\widehat{M}$ is $\mathfrak{L}_{0}\cdot \hat{x}=\hat{\pi}^{-1}(\mathcal{A}\cdot 
\hat{z})$, and since the distance to an $R_{\xi }$-saturated set is the
distance of the projections, the preimage of $\mathcal{T}(x_{1},r)$ is $S=%
\hat{\pi}^{-1}(\mathcal{A}\cdot B(\hat{z},r))$. Hence $\mu (\mathcal{T}(x_{1},r))=%
\operatorname{vol}(S/\Gamma _{0})$. If $u$ is a function with $u\circ \hat{\psi}%
_{s}=u+s$, then $S=\mathfrak{L}_{0}\cdot K$ with the relatively compact open
set $K=\hat{\pi}^{-1}(B(\hat{z},r))\cap \{|u|<1\}$, so Lemma~\ref{lem:unfold}%
, applied to $L=\mathfrak{L}_{0}$ and the lattices $\Gamma _{0}$ and $%
\Lambda _{c}$, gives%
\begin{equation*}
\operatorname{vol}(S/\Gamma _{0})=\theta \,\operatorname{vol}(S/\Lambda _{c}),\qquad
\theta =\operatorname{covol}(\Gamma _{0})/\operatorname{covol}(\Lambda _{c})>0.
\end{equation*}%
The relative compactness of $K$ follows from the global trivialization $(u,%
\hat{\pi})$ and compactness of $[-1,1]\times \overline{B(\hat{z},r)}$. The
latter uses completeness of $\widehat{Z}$. Both covolumes use the same Haar
measure on $\mathfrak{L}_{0}$, so their ratio is independent of its
normalization. Finally, $\widehat{M}/\Lambda _{c}=(\widehat{M}/\Lambda
_{\mathcal{A}})/\langle \hat{\psi}_{1}\rangle $ is a regular Sasakian manifold whose
Reeb orbits are circles of minimal length one (by the freeness argument
above) and whose leaf space is $\widehat{Z}/\Lambda =Z^{\prime }$, and $%
S/\Lambda _{c}$ is the preimage of the image of $\mathcal{A}\cdot B(\hat{z},r)$ in $%
Z^{\prime }$, which is $G^{\prime }\cdot B(z^{\prime },r)$. By the proof of
Lemma~\ref{lem:regular}(4), 
\begin{equation*}
\operatorname{vol}(S/\Lambda _{c})=\operatorname{vol}_{Z^{\prime }}(G^{\prime }\cdot
B(z^{\prime },r)).
\end{equation*}%
The curvature identity holds because $|\mathrm{Rm}^{T}|$ is $\mathfrak{L}%
_{0} $-invariant and equals $|\mathrm{Rm}_{\widehat{Z}}|\circ \hat{\pi}$,
and $B(\hat{z},r)$ maps onto $B(z^{\prime },r)$.
\end{proof}

We now prove the rigidity theorem for proper lifted Reeb flows. 

\begin{theorem}
\label{thm:proper} Let $(M^{2n+1},\xi,\eta,\Phi,g,f)$ be a complete
gradient steady Sasaki--Ricci soliton with $B^{T}\geq 0$ and a proper lifted
Reeb flow. If $M$ is volume $\kappa $-noncollapsed for some $\kappa >0$,
then $M$ is transversely flat.
\end{theorem}

\begin{proof}
(i) If $M$ is compact, integrating $R^{T}=-\Delta_{B}f=-\Delta _{g}f$ (recall that $f$ is
basic) over $M$ and using $%
R^{T}\geq 0$ gives $R^{T}\equiv 0$, and Lemma~\ref{lem:flat} gives transverse flatness.

(ii) So let $M$ be noncompact, and let $\kappa ,s_{\ast }$ and $r_{1},v_{1}$
be constants for which \textup{(WSN)} and \textup{(LNC)} hold. Such
constants exist because the identity \eqref{eq:cons} and Lemma~\ref%
{lem:boundedcurv} bound the transverse curvature globally: noncollapsing at
one sufficiently small fixed radius gives \textup{(LNC)}, and \textup{(WSN)}
is immediate.

(a) If $M$ is of proper type, then by Definition~\ref{def:noncollapsed}, the
tube volumes are the volumes of balls in the leaf space $Z$ which is a
complete steady K\"ahler--Ricci soliton with $B\geq 0$, and the curvature
conditions on tubes and on balls coincide. Thus $(Z,\{1\})$ satisfies 
\textup{(WSN)} and \textup{(LNC)} of Definition~\ref{def:SN}, and Theorem~%
\ref{thm:satDZ} shows that $Z$ is flat; hence $M$ is transversely flat.

(b) Otherwise $M$ is of torus type, with orbit rank $c\geq 1$ by Proposition~%
\ref{prop:orbitclass}(2), and $M_{1}$ satisfies \textup{(WSN)} and \textup{%
(LNC)} with the same constants by Proposition~\ref{prop:orbitclass}(3).

Let $Z^{\prime }$, $G^{\prime }$ and $\theta $ be as in Lemma~\ref%
{lem:latticequot}. Every $z^{\prime }\in Z^{\prime }$ lies under a point $%
x_{1}\in M_{1}$ as in Lemma~\ref{lem:latticequot}(2), and for every $r>0$ 
\begin{equation*}
\operatorname{vol}_{Z^{\prime }}\big(G^{\prime }\cdot B(z^{\prime },r)\big)=\theta
^{-1}\mu \big(\mathcal{T}(x_{1},r)\big),\qquad \sup_{B(z^{\prime },r)}|%
\mathrm{Rm}_{Z^{\prime }}|=\sup_{\mathcal{T}(x_{1},r)}|\mathrm{Rm}^{T}|.
\end{equation*}%
Hence 
\begin{equation*}
\operatorname{vol}_{Z^{\prime }}(G^{\prime }\cdot B(z^{\prime },r))\geq (\kappa
/\theta )r^{2n}
\end{equation*}%
whenever $r\geq s_{\ast }$ and $|\mathrm{Rm}_{Z^{\prime }}|\leq r^{-2}$ on $%
B(z^{\prime },r)$, and 
\begin{equation*}
\operatorname{vol}(G^{\prime }\cdot B(z^{\prime },r_{1}))\geq v_{1}/\theta
\end{equation*}%
for every $z^{\prime }$. Thus $(Z^{\prime },G^{\prime })$ satisfies \textup{%
(WSN)} and \textup{(LNC)} of Definition~\ref{def:SN}, and Theorem~\ref%
{thm:satDZ} shows that $Z^{\prime }$ is flat.

As the transverse K\"ahler structure of $M$ is locally isometric to $%
Z^{\prime }$, $M$ is transversely flat.

The argument uses the noncollapsing hypothesis only through conditions
\textup{(WSN)} and \textup{(LNC)} of Definition~\ref{def:weaknc}. Hence the
conclusion holds for every complete gradient steady Sasaki--Ricci soliton
with $B^{T}\geq 0$ and a proper lifted Reeb flow which satisfies these two
conditions.
\end{proof}

We can now complete the proof of Theorem~\ref{TB}.

\begin{theorem}
\label{thm:finalreduction} Let $(M^{2n+1},\xi,\eta,\Phi,g,f)$ be a
complete gradient steady Sasaki--Ricci soliton with $B^{T}\geq 0$ which is
volume $\kappa $-noncollapsed for some $\kappa >0$. Then 
\begin{equation*}
\mathrm{Rm}^{T}\equiv 0,\qquad \mathrm{Ric}^{T}\equiv 0,\qquad \operatorname{Hess}%
^{T}f\equiv 0,\qquad |\nabla ^{T}f|^{2}\equiv C_{0}.
\end{equation*}%
The universal cover of $M$ is the standard Heisenberg group, and $M\cong 
\mathbb{H}_{n}/\Lambda $ for a discrete group $\Lambda $ of Sasakian
automorphisms acting freely. The lifted potential is $\operatorname{Re}\langle
a,z\rangle +b$. In particular, Theorem~\ref{TB} holds.
\end{theorem}

\begin{proof}
By Theorem~\ref{thm:simplyconn}, the lifted Reeb flow is proper. Theorem~\ref{thm:proper} now gives transverse flatness. The soliton equation and the identity \eqref{eq:cons} give the other
tensor identities. Tanno's theorem and Proposition~\ref{prop:flat}(1) give
the Heisenberg quotient. On its transverse Euclidean space, a function with
vanishing Hessian is affine.
\end{proof}

\begin{corollary}
\label{thm:allcritical} Under the hypotheses of Theorem~\ref%
{thm:finalreduction}, if $df(p)=0$ at one point, then $f\equiv f(p)$.
\end{corollary}

\begin{proof}
The constant $|\nabla ^{T}f|^{2}=C_{0}$ vanishes at $p$ and hence
everywhere. Since $f$ is basic and $M$ is connected, it is constant.
\end{proof}

\begin{corollary}
\label{cor:avr} Let $(M^{2n+1},\xi,\eta,\Phi,g,f)$ be a complete gradient
steady Sasaki--Ricci soliton with $B^{T}\geq 0$, of arbitrary Reeb type. If $%
M$ is not transversely flat, then for every $x\in M$, 
\begin{equation*}
\lim_{r\rightarrow \infty }\frac{\mu (\mathcal{T}(x,r))}{r^{2n}}=0.
\end{equation*}
\end{corollary}

\begin{proof}
By Lemma~\ref{lem:volcomp}, the ratio is nonincreasing in $r$, and its limit 
$\nu _{T}\geq 0$ is independent of $x$. If $\nu _{T}>0$, then $\mu (\mathcal{%
T}(x,r))\geq \nu _{T}r^{2n}$ for every $x$ and $r>0$. In particular, $M$ is
volume $\nu _{T}$-noncollapsed. Theorem~\ref{thm:finalreduction} then
implies transverse flatness, a contradiction.
\end{proof}

\vskip12pt

\noindent{\bf Declaration of AI use.} The authors used ChatGPT (OpenAI) 
during the
preparation of the manuscript for language editing and exploratory calculations.
All mathematical arguments and computations were independently checked by the
authors.

\end{document}